\documentclass[11pt]{article}
\usepackage{amsfonts}

\usepackage{graphics}
\usepackage{indentfirst}
\usepackage{cite}
\usepackage{latexsym}
\usepackage{amsmath,amsthm}
\usepackage{amssymb}
\usepackage[dvips]{epsfig}
\usepackage{amscd}
\usepackage{mathrsfs}

\usepackage[a4paper,
  left=2.0cm,
  right=2.0cm,
  top=2.4cm,
  bottom=2.6cm,
  footskip=0.9cm
]{geometry}

\usepackage{color}

\newtheorem{theorem}{Theorem}[section]
\newtheorem{remark}{Remark}[section]

\newtheorem{definition}{Definition}[section]
\newtheorem{lemma}[theorem]{Lemma}

\newtheorem{proposition}[theorem]{Proposition}

\newcommand{\n}{\rho}

\newcommand{\mr}{\mathbb{R}}
\newcommand{\lm}{\lambda}

\renewcommand{\div}{ {\rm div }  }

\newcommand{\na}{\nabla }

\newcommand{\pa}{\partial}

\newcommand{\bt}{\begin{theorem}}
\newcommand{\bl}{\begin{lemma}}
\newcommand{\el}{\end{lemma}}
\newcommand{\et}{\end{theorem}}

\newcommand{\OM}{\Omega}

\newcommand{\curl}{{\rm curl} }

\newcommand{\de}{\delta}

\newcommand{\la}{\label}

\newcommand{\ol}{\overline}

\newcommand{\bn}{\begin{eqnarray}}
\newcommand{\en}{\end{eqnarray}}
\newcommand{\bnn}{\begin{eqnarray*}}
\newcommand{\enn}{\end{eqnarray*}}

\newcommand{\bnnn}{\begin{eqnarray*}}
\newcommand{\ennn}{\end{eqnarray*}}
\newcommand{\ben}{\begin{enumerate}}
\newcommand{\een}{\end{enumerate}}

\newcommand{\T}{\mathbb{T}}

\newcommand{\du}{\dot{u}}

\newcommand{\ba}{\begin{aligned}}
\newcommand{\ea}{\end{aligned}}
\newcommand{\be}{\begin{equation}}
\newcommand{\ee}{\end{equation}}

\def\p{\partial}
\def\norm[#1]#2{\|#2\|_{#1}}

\def\lam{\lambda}
\def\ep{\varepsilon}

\def\o{\omega}

\def\rr{\mathbb{R}^2}

\makeatletter      
\@addtoreset{equation}{section}
\makeatother       

\title{Global Existence and Incompressible Limit of Strong Solutions for Two-Dimensional Full Compressible Navier-Stokes Equations with Large Bulk Viscosity and Large Initial Data}

\date{}

\author{Qinghao L{\small EI}$^{a,b}$, Xin S{\small{ONG}}$^{c}$ \thanks{Email addresses: leiqinghao22@mails.ucas.ac.cn (Q. H. Lei), songxin2357@email.ncu.edu.cn (X. Song)} \\
{\normalsize a. School of Mathematical Sciences,}\\
{\normalsize University of Chinese Academy of Sciences, Beijing 100049, P. R. China;} \\
{\normalsize b. Institute of Applied Mathematics,} \\
{\normalsize Academy of Mathematics and Systems Science,} \\
{\normalsize Chinese Academy of Sciences, Beijing 100190, P. R. China;} \\
{\normalsize c. School of Mathematics and Computer Sciences,}\\
{\normalsize  Nanchang University, Nanchang 330031, P. R. China.}
}

\begin{document}
\maketitle

\begin{abstract}
In this paper, we study the two-dimensional full compressible Navier-Stokes equations in the periodic domain, a general bounded simply connected domain, and the whole space with non-vacuum far-field density.
Allowing the initial density to vanish, we establish the global existence and large-time behavior of strong solutions without any size restrictions on the initial data, provided that the bulk viscosity coefficient is sufficiently large.
With the shear viscosity and initial data fixed, we also investigate the incompressible limit as the bulk viscosity tends to infinity.
Without assuming that the initial velocity is divergence-free, we prove that strong solutions of the compressible system converge along a subsequence to a global strong solution of the inhomogeneous incompressible Navier–Stokes-Fourier equations; when the initial velocity is divergence-free, the whole family converges to the unique global strong solution. \\
\par\textbf{Keywords:} Full Compressible Navier-Stokes equations; Global existence; Large-time behavior; Incompressible limit; Large initial data; Vacuum
\par\textbf{2020 Mathematics Subject Classification:} 35Q30, 35B40, 35B65, 76N10.
\end{abstract}

\section{Introduction and main results}
The motion of a compressible viscous, heat-conductive, and Newtonian polytropic fluid occupying a spatial domain $\OM \subset \rr$ is governed by the following full compressible Navier-Stokes system:
\be\ba\la{fns}
\begin{cases}
\rho_t + \div(\rho u) = 0, \\
\n(u_t+u \cdot \na u) = \mu \Delta u + (\mu+\lm) \na \div u - \na P, \\
c_v\n(\theta_t + u \cdot \na \theta) - \kappa \Delta \theta = 2\mu |D(u)|^2 + \lambda(\div u)^2 - P \div u.
\end{cases}
\ea\ee
where $t \ge 0$ is time, $x \in \OM \subset \rr$ is the spatial coordinate,
$\n$, $u=(u^1,u^2)$, $P$, and $\theta$ represent the fluid density, velocity, pressure, and absolute temperature, respectively.
Here
\be\la{}\ba
P = R \rho \theta, \quad D(u) = \frac{1}{2} \left[ \na u + (\na u)^{T} \right].
\ea\ee
The shear viscosity coefficient $\mu$, bulk viscosity coefficient $\lam$, and the heat-conductivity coefficient satisfy the physical restrictions:
\be\la{i2}
\mu>0,\quad \mu+\lam\geq 0,\quad \kappa>0.
\ee
For later use, we define
\be\la{nu}
\nu \triangleq 2\mu + \lam,
\ee
which, together with (\ref{i2}), implies that
\be\la{numu}\nu\geq\mu.
\ee
Without loss of generality, we assume that $c_v=\kappa=1$.
The system is supplemented with the initial data
\be\la{cztj}
\n(x,0)=\n_0(x),\quad u(x,0)= u_0(x), \quad \theta(x,0) = \theta_0(x),\quad x\in \OM.
\ee
In this paper, we mainly investigate the following three settings:

(1) Periodic boundary conditions.
In this case,
\be\la{zqbjtj}\ba
\OM=\T^2 \triangleq \mr^2/\mathbb{Z}^2, \ \text{and} \  (\n,u,\theta) \ \text{is 1-periodic in each spatial direction};
\ea\ee

(2) Navier-slip and Neumann boundary conditions.
In this case, $\OM$ is a simply connected bounded smooth domain in $\rr$, and
\be\la{yjybjtj}\ba
u \cdot n = 0,\quad \curl u = -A u \cdot n^\bot, \quad \frac{\p \theta}{\p n}=0 \ \text{ on } \ \p \OM,
\ea\ee
where $\curl u = \p_1 u^2 - \p_2 u^1$ is the vorticity, $n=(n_1,n_2)$ is the unit outer normal vector of the boundary $\partial \Omega$, $\tau = (-n_2,n_1) = n^\bot$ is the unit tangential vector on $\partial \Omega$, $\chi = (\p_\tau n) \cdot \tau$ denotes the boundary curvature, and $A$ is a non-negative smooth function on $\p \OM$.
In addition, we extend $n$, $n^\bot$, and $A$ smoothly to $\overline\Omega$.

(3) Cauchy problem.
In this case, $\OM=\rr$, and $(\n,u,\theta)$ satisfies the far-field condition
\be\la{qkjbjtj}\ba
(\n,u,\theta)(x,t) \to (\tilde{\n},0,\tilde{\theta}) \ \text{ as } |x| \to \infty, \  t>0,
\ea\ee
where $\tilde{\n} > 0$ and $\tilde{\theta} > 0$ are fixed constant.
Here and throughout the paper, the far-field condition is understood in the sense of the function spaces specified in the corresponding theorems.
Without loss of generality, we assume that $\tilde{\n}=\tilde{\theta}=1$.

There is a vast literature on the well-posedness of the full compressible Navier--Stokes equations.
The one-dimensional problem has been extensively studied; see~\cite{H4,KS,S1,S2} and the references therein.
For the multi-dimensional problem, Nash~\cite{N} and Serrin~\cite{S} proved the local existence and uniqueness of classical solutions when the initial density is bounded away from vacuum.
When vacuum is permitted, Cho and Kim~\cite{ChoKim2006} constructed local strong solutions subject to compatibility conditions on the initial data for the momentum and thermal energy equations.
For small perturbations of a constant state with positive density and temperature, Matsumura and Nishida~\cite{MatsumuraNishida1980} established the global existence and uniqueness of classical solutions in $\mathbb{R}^3$ for $H^3$ data, whereas Hoff~\cite{Hoff1997} constructed global weak solutions admitting discontinuities in two and three dimensions.
For large initial data, Feireisl~\cite{Feireisl2004} proved the existence of global variational solutions for a class of pressure laws excluding the ideal polytropic gas, while Bresch and Desjardins~\cite{BreschDesjardins2007} established the stability of weak solutions under a structural relation between density-dependent shear and bulk viscosities.
Turning to global strong and classical solutions allowing vacuum and large oscillations, Huang and Li~\cite{HuangLi2018} established global classical solutions in $\mathbb{R}^3$ for smooth data with small initial energy and positive far-field density and temperature; this result was later extended to bounded domains by Li, L\"u, and Wang~\cite{LLW} and to exterior domains by Li, Li, and L\"u~\cite{LiLiLu2025}.
Under other smallness conditions, Wen and Zhu~\cite{WenZhu2017} obtained global strong solutions for sufficiently small initial mass, while Li~\cite{Li2020} proved global well-posedness under a scaling-invariant smallness condition assuming $2\mu>\lambda$.
Subsequently, Wen~\cite{Wen2025} established global well-posedness under a different scaling-invariant smallness condition without imposing the additional restriction $2\mu>\lambda$.
For density-dependent viscosity in three-dimensional bounded domains with Dirichlet boundary conditions, Shen, Xu, and Zhang~\cite{ShenXuZhang2025} also obtained global strong solutions with initial vacuum under a small initial energy assumption.
In two dimensions, Shang~\cite{ShangZY} established the global existence of strong solutions with vacuum in the unit square, provided that the initial mass is sufficiently small.
For the same problem, Li and Shang~\cite{LS} obtained the global existence and exponential decay of strong solutions with vacuum, provided that the shear viscosity coefficient $\mu$ is sufficiently large.
For the Cauchy problem with vacuum at infinity, Wang~\cite{WX} established the local existence and uniqueness of strong solutions and obtained a blow-up criterion.
Recently, Fan, Song, and Wang~\cite{FSW} proved the global existence and uniqueness of strong solutions to the Cauchy problem with vacuum at infinity, provided that the initial energy is sufficiently small.

In the two-dimensional isentropic setting, Danchin and Mucha~\cite{DM3} established the global existence of strong solutions in critical Besov spaces on $\mathbb{R}^2$, provided that the bulk viscosity $\nu$ is sufficiently large and $\n_0$ is close to a positive constant.
Chen and Zhai~\cite{CZ} later extended this result from the critical $L^2$ setting to a critical $L^p$ framework.
On $\mathbb T^2$, Danchin and Mucha~\cite{DM4} justified the incompressible limit on any given finite time interval for initial densities bounded away from vacuum.
Allowing vacuum, Danchin and Mucha~\cite{DM} further proved the global existence of weak solutions with bounded initial density for sufficiently large $\nu$ under a bound on $\nu^{1/2}\|\div u_0\|_{L^2}$.
They also justified the incompressible limit toward the inhomogeneous incompressible Navier--Stokes equations as $\nu\to\infty$ for divergence-free initial velocities.
The exponential decay of these global solutions was established by Danchin and Wang~\cite{DW}.
For the Cauchy problem with non-vacuum far-field density, Liao and Zodji~\cite{LZ2} established the global well-posedness of solutions with striated density under assumptions on $\nu$ and $\nu^{1/2}\|\div u_0\|_{L^2}$ similar to those in~\cite{DM}.
They also justified the incompressible limit for divergence-free initial velocities.
In the periodic case, Liu and Zhang~\cite{LiuZhang} obtained an explicit convergence rate for the incompressible limit.
Lei and Xiong~\cite{LeXi1,LeXi2,LeXi3} proved the global existence, large-time behavior, and incompressible limit of weak, strong, and classical solutions for arbitrarily large initial data, provided that $\nu$ is sufficiently large.
In particular, they established the incompressible limit of weak solutions without assuming that the initial velocity is divergence-free.
Their results cover the periodic domain, general bounded simply connected domains, and the whole space with either vacuum or non-vacuum far-field density.
For related results in the half-plane, see Wang, Wu, and Zhong~\cite{WWZ} and Lei and Liang~\cite{LL}.

In this paper, we establish the global existence, large-time behavior, and incompressible limit of strong solutions to the two-dimensional full compressible Navier--Stokes equations for arbitrarily large initial data allowing vacuum, provided that the bulk viscosity coefficient is sufficiently large.

Before stating the main results, we first explain the notations
and conventions used throughout this paper. We define
\be\ba\nonumber
\na^\bot \triangleq (-\p_2,\p_1),\quad
\int f dx \triangleq \int_{\OM} fdx,\quad
\ol{f} \triangleq \frac{1}{|\OM|}\int f dx \quad \left( |\OM| < \infty \right).
\ea\ee
For a positive integer $s$ and $1\leq r\leq \infty$, we denote the standard Lebesgue and Sobolev spaces as follows:
\be\ba\nonumber
\begin{cases}
L^r =L^r(\OM),\quad W^{s,r} =W^{s,r}(\OM),\quad H^s =W^{s,2}, \\
\tilde{H}^1 =\{v \in H^1(\Omega )\vert v \cdot n=0, \curl v = -A v \cdot n^\bot \,\,\,\text{on}\,\,\, \partial\Omega \}.
\end{cases}
\ea\ee
The material derivative is defined by
\be\ba\nonumber
\frac{D}{Dt}f=\dot{f} \triangleq f_t + u\cdot\na f.
\ea\ee
The initial total energy is defined by
\begin{equation}\label{csnl}
\begin{aligned}
E_0 \triangleq & \frac12 \int \rho_0 |u_0|^2 dx
+ R \int (\rho_0\log\rho_0-\rho_0+1) dx \\
& + \int\rho_0(\theta_0-\log\theta_0-1) dx.
\end{aligned}
\end{equation}
We define the vorticity $\o$ as
\be\ba\nonumber
\o \triangleq \na^\bot \cdot u = \pa_1 u^2 - \pa_2 u^1.
\ea\ee
We now give the definition of strong solutions to (\ref{fns}).
\begin{definition}
If all derivatives involved in \eqref{fns} for $(\n,u,\theta)$ are regular distributions, and equations \eqref{fns} hold almost everywhere in 
$\OM \times(0,T)$, then $(\n,u,\theta)$ is called a strong solution.
\end{definition}

Our first result concerns the global existence of strong solutions in the periodic domain.
\begin{theorem}\la{th1}
Let $\OM = \T^2$.
Assume that the initial data $(\n_0,u_0,\theta_0)$ satisfy, for some $q>2$,
\be\la{th11}\ba
\begin{cases}
\n_0 \in W^{1,q}(\T^2), \quad \n_0 \ge 0, \quad M_0 \triangleq \int_{\T^2} \n_0 dx > 0, \\
u_0 \in H^1(\T^2), \quad \theta_0 \ge 0, \quad \sqrt{\n_0} \theta_0 \in L^2(\T^2), \quad E_0<\infty.
\end{cases}
\ea\ee
Then there exists a positive constant $\nu_1$ depending only on
$\mu$, $E_0$, $M_0$, $\| \n_0 \|_{L^\infty}$, $\| u_0 \|_{H^1}$, and $\| \sqrt{\n_0} \theta_0 \|_{L^2}$
such that if $\nu \ge \nu_1$, the problem \eqref{fns}--\eqref{zqbjtj} admits a unique global strong solution $(\n,u,\theta)$ in $\T^2 \times (0,\infty)$ satisfying, for any $0<T<\infty$,
\be\la{th12}\ba
\begin{cases}
\rho\in C([0,T];W^{1,q}), \quad \n_t \in L^\infty(0,T;L^2) \cap L^{\frac{q+1}{q}}(0,T;L^q), \\
u \in L^\infty(0,T;H^1) \cap L^2(0,T;H^2) \cap L^{\frac{q+1}{q}}(0,T;W^{2,q}), \\
\sqrt{t} \na^2 u \in L^\infty(0,T;L^2) \cap L^2(0,T;L^q), \quad \sqrt{\n} u_t \in L^2(\T^2 \times (0,T)), \\
\sqrt{t} \sqrt{\n} u_t \in L^\infty(0,T;L^2), \quad \sqrt{t} \na u_t \in L^2(\T^2 \times (0,T)), \\
\sqrt{\n} \theta \in L^\infty(0,T;L^2), \quad \sqrt{t} \theta \in L^\infty(0,T;H^1) \cap L^2(0,T;H^2), \\
t \na^2 \theta, t \sqrt{\n} \theta_t \in L^\infty(0,T;L^2), \quad \na \theta, \sqrt{t} \sqrt{\n} \theta_t, t \na \theta_t, t \na^3 \theta \in L^2(\T^2 \times (0,T)).
\end{cases}
\ea\ee

Set
\be\la{th13}\ba
u_\infty = \frac{1}{M_0}\int_{\T^2}\rho_0 u_0\,dx,\quad
\theta_\infty = \frac{1}{M_0}\int_{\T^2} \left( \rho_0 \theta_0 + \frac12 \rho_0 |u_0 - u_\infty|^2 \right) dx.
\ea\ee
For any $1\le p<\infty$, there exist positive constants $C_p$, $c_p$, and $t_0$ depending only on
$p$, $\mu$, $E_0$, $M_0$, $\| \n_0 \|_{L^\infty}$, $\| u_0 \|_{H^1}$, and $\| \sqrt{\n_0} \theta_0 \|_{L^2}$
such that, for all $t \ge t_0$,
\be\la{th14}\ba
&\|\rho(\cdot,t) - \ol{\rho}_0\|_{L^p} + \|u(\cdot,t) - u_\infty\|_{W^{1,p}}
+ \|\theta(\cdot,t) - \theta_\infty\|_{W^{1,p}}
\le C_p e^{-c_p \frac{t}{\nu}}.
\ea\ee
\end{theorem}

The following result establishes the global existence and exponential decay of strong solutions in bounded domains.

\begin{theorem}\la{th2}
Let $\OM$ be a simply connected bounded smooth domain in $\rr$.
Assume that $A + 2\chi \ge 0$ and that the initial data $(\n_0,u_0,\theta_0)$ satisfy, for some $q>2$,
\be\la{th21}\ba
\begin{cases}
\n_0 \in W^{1,q}(\OM), \quad \n_0 \ge 0, \quad M_0 \triangleq \int_{\OM} \n_0 dx > 0, \\
u_0 \in H^1(\OM), \quad \theta_0 \ge 0, \quad \sqrt{\n_0} \theta_0 \in L^2(\OM), \quad E_0<\infty.
\end{cases}
\ea\ee
Then there exists a positive constant $\nu_2$ depending only on
$\OM$, $A$, $\mu$, $E_0$, $M_0$, $\| \n_0 \|_{L^\infty}$, $\| u_0 \|_{H^1}$, and $\| \sqrt{\n_0} \theta_0 \|_{L^2}$
such that if $\nu \ge \nu_2$, the problem \eqref{fns}--\eqref{zqbjtj} admits a unique global strong solution $(\n,u,\theta)$ in $\OM \times (0,\infty)$ satisfying \eqref{th21} with $\T^2$ is replaced by $\OM$.

Moreover, for any $1\le p<\infty$, there exist positive constants $C_p$, $c_p$, and $t_0$ depending only on
$p$, $\OM$, $A$, $\mu$, $E_0$, $M_0$, $\| \n_0 \|_{L^\infty}$, $\| u_0 \|_{H^1}$, and $\| \sqrt{\n_0} \theta_0 \|_{L^2}$
such that, for all $t \ge t_0$,
\be\la{th22}\ba
&\|\rho(\cdot,t) - \ol{\rho}_0\|_{L^p} + \| u(\cdot,t) \|_{W^{1,p}}
+ \| \theta(\cdot,t) - \tilde{\theta}_\infty \|_{W^{1,p}}
\le C_p e^{-c_p\frac{t}{\nu}},
\ea\ee
where
\be\la{th23}\ba
\tilde{\theta}_\infty = \frac{1}{M_0} \left[ \int_\Omega \left( \frac12 \rho_0 |u_0|^2 + \rho_0 \theta_0 \right) dx
- \mu \int_0^\infty \int_{\partial\Omega} (A+2\chi) |u|^2 ds dt \right] > 0.
\ea\ee
\end{theorem}

For the Cauchy problem, we have the following result on the global existence and large-time behavior of strong solutions.

\begin{theorem}\la{th3}
Let $\OM = \rr$.
Assume that the initial data $(\n_0,u_0,\theta_0)$ satisfy, for some $q>2$,
\be\la{th31}\ba
\begin{cases}
\n_0 - 1 \in L^2(\rr), \quad \na \n_0 \in L^2(\rr) \cap L^q(\rr), \quad \n_0 \ge 0, \\
u_0 \in H^1(\rr), \quad \theta_0 \ge 0, \quad \sqrt{\n_0} (\theta_0-1) \in L^2(\rr), \quad E_0<\infty.
\end{cases}
\ea\ee
Then there exists a positive constant $\nu_3$ depending only on
$\mu$, $E_0$, $\| \n_0 \|_{L^\infty}$, $\| \n_0 - 1 \|_{L^2}$, $\| u_0 \|_{H^1}$, and $\| \sqrt{\n_0} (\theta_0-1) \|_{L^2}$
such that if $\nu \ge \nu_3$, the problem \eqref{fns}--\eqref{zqbjtj} admits a unique global strong solution $(\n,u,\theta)$ in $\rr \times (0,\infty)$ satisfying, for any $0<T<\infty$ and $2 \le p <\infty$,
\be\la{th32}\ba
\begin{cases}
\rho - 1 \in C([0,T];L^{p}), \quad \na \n \in C([0,T];L^2 \cap L^{q}), \quad \n_t \in L^\infty(0,T;L^2) \cap L^{\frac{q+1}{q}}(0,T;L^q), \\
u \in L^\infty(0,T;H^1) \cap L^2(0,T;H^2) \cap L^{\frac{q+1}{q}}(0,T;W^{2,q}), \\
\sqrt{t} \na^2 u \in L^\infty(0,T;L^2) \cap L^2(0,T;L^q), \quad \sqrt{\n} u_t \in L^2(\rr \times (0,T)), \\
\sqrt{t} \sqrt{\n} u_t \in L^\infty(0,T;L^2), \quad \sqrt{t} \na u_t \in L^2(\rr \times (0,T)), \\
\sqrt{\n} (\theta-1) \in L^\infty(0,T;L^2), \quad \sqrt{t} \na \theta \in L^\infty(0,T;L^2) \cap L^2(0,T;H^1), \\
t \na^2 \theta, t \sqrt{\n} \theta_t \in L^\infty(0,T;L^2), \quad \na \theta, \sqrt{t} \sqrt{\n} \theta_t, t \na \theta_t, t \na^3 \theta \in L^2(\rr \times (0,T)).
\end{cases}
\ea\ee
Furthermore, the following large-time behavior holds:
\be\la{th33}\ba
\lim_{t \to \infty} \left( \| \n(\cdot,t) - 1 \|_{L^p} + \| \na u(\cdot,t) \|_{L^{r}} + \| \na \theta(\cdot,t) \|_{L^{r}} \right) = 0,
\ea\ee
for any $p \in (2,\infty)$ and $r \in [2,\infty)$.
\end{theorem}

Based on the $\nu$-uniform a priori estimates for the full compressible Navier-Stokes equations (\ref{fns}) established in the proof of Theorems \ref{th1}--\ref{th3}, we can show that, as $\nu \to \infty$, the strong solutions obtained in Theorems \ref{th1}--\ref{th3} converge to a global strong solution of the following inhomogeneous incompressible Navier-Stokes-Fourier equations:
\be\la{isol2}\ba
\begin{cases}
\n_t+\div(\n u)=0,\\
(\n u)_t+\div(\n u\otimes u) -\mu \Delta u + \na \pi =0, \\
c_v\n(\theta_t + u \cdot \na \theta) - \kappa \Delta \theta = 2\mu |D(u)|^2, \\
\div u=0.
\end{cases}
\ea\ee

The following result establishes the incompressible limit.
\begin{theorem}\la{th4}
Let $\OM$ be one of the following domains: the two-dimensional torus $\T^2$, a simply connected bounded smooth domain in $\rr$, or the whole space $\rr$.
Assume that the initial data satisfy the corresponding assumptions in Theorems \ref{th1}--\ref{th3}.
For each $\nu \ge \nu_1$ or $\nu \ge \nu_2$, or $\nu \ge \nu_3$, let $(\n^{\nu},u^{\nu},\theta^{\nu})$ denote the global strong solution obtained in Theorems \ref{th1}--\ref{th3} for the corresponding problem.
Then, as $\nu \to \infty$, the family $(\n^{\nu},u^{\nu},\theta^{\nu})$ admits a subsequence converging to a global strong solution $(\n,u,\theta)$ of \eqref{isol2} with the corresponding periodic, Navier-slip boundary, or far-field condition.
In the periodic and bounded domain settings, the pressure is normalized by $\ol{\pi}=0$, while in the whole space it is determined up to a function of time.
The limit $(\n,u)$ satisfies, for any $0<T<\infty$,
\be\la{isol3}\ba
\begin{cases}
\rho\in L^{\infty}(\OM \times (0,\infty)), \quad u \in L^2(0,T;H^1), \\
\sqrt{t} \sqrt{\n} \du, \sqrt{t} \na \pi, \sqrt{t} \na^2 u, t \na \du \in L^2(\OM \times (0,T)), \\
\sqrt{t} \na u, t \sqrt{\n} \du, t \na \pi, t \na^2 u, t^2 \sqrt{\n} \dot{\theta}, t^2 \na^2 \theta \in L^\infty(0,T;L^2).
\end{cases}
\ea\ee
Moreover, for any $1\le p <\infty$, $2\le s<\infty$, and $0<T<\infty$, the following properties hold:
\be\la{isol30}\ba
\begin{cases}
\rho \in C([0,\infty);L^p(\OM)), &\textnormal{ if } |\OM| < \infty, \\
\rho - 1 \in C([0,\infty);L^s(\rr)), &\textnormal{ if } \OM=\rr.
\end{cases}
\ea\ee
Furthermore, for any $0 < \tau <\infty$, we have
\be\la{isol4}\ba
\div u^{\nu} = O(\nu^{-1/2}) \  \textnormal{in} \  L^2(\OM \times (0,\infty)) \cap L^\infty(\tau,\infty;L^2).
\ea\ee
If, in addition, the initial data $(\n_0,u_0)$ satisfy
\be\la{ws}\ba
\div u_0=0,
\ea\ee
then, as $\nu \to \infty$, the whole family $(\n^{\nu},u^{\nu},\theta^{\nu})$ converges to the unique global solution of \eqref{isol2} with the corresponding periodic, Navier-slip boundary, or far-field condition.
The limit $(\n,u,\theta)$ satisfies \eqref{isol3} and \eqref{isol30}, and for any $0<T<\infty$ and $2 \le p < \infty$,
\be\la{lws1}\ba
\begin{cases}
\na \n \in C([0,T];L^2 \cap L^{q}), \quad \n_t \in L^\infty(0,T;L^2) \cap L^{\frac{q+1}{q}}(0,T;L^q), \\
\na u \in L^\infty(0,T;L^2),\quad
\na u, \sqrt{\n} \du, \na^2 u, \na \pi, \sqrt{t} \na \du \in L^2(\OM \times (0,T)), \\
\sqrt{t} \na \pi, \sqrt{t} \na^2 u, \sqrt{t} \sqrt{\n} \du \in L^\infty(0,T;L^2) \cap L^2(0,T; L^p), \\
\sqrt{\n} (\theta-1) \in L^\infty(0,T;L^2), \quad \sqrt{t} \na \theta \in L^\infty(0,T;L^2) \cap L^2(0,T;H^1), \\
t \na^2 \theta, t \sqrt{\n} \theta_t \in L^\infty(0,T;L^2), \quad \na \theta, \sqrt{t} \sqrt{\n} \theta_t, t \na \theta_t, t \na^3 \theta \in L^2(\OM \times (0,T)).
\end{cases} 
\ea\ee
Moreover, it holds that
\be\la{lws2}\ba
\div u^{\nu} = O(\nu^{-1/2}) \  \textnormal{in} \  L^2(\OM \times (0,\infty)) \cap L^\infty(0,\infty;L^2).
\ea\ee
\end{theorem}

\begin{remark}\la{lrk1}
If the initial data $(\n_0,u_0,\theta_0)$ further satisfy higher regularity, then the strong solution obtained in Theorems \ref{th1}--\ref{th3} becomes a classical solution for positive time.
The detailed proofs follow from arguments analogous to those in \cite{HuangLi2018,LiLiLu2025,LLW}.
\end{remark}

\begin{remark}\la{lrk2}
It is worth noting that in Theorems~\ref{th1}--\ref{th3}, with the shear viscosity coefficient, the heat conductivity coefficient, and the initial data fixed, we only require the bulk viscosity coefficient to be sufficiently large.
In particular, no smallness conditions are imposed on the initial data, and the initial density is allowed to vanish.
\end{remark}

\section{Preliminaries}
In this section, we recall some known facts and elementary inequalities that will be used frequently later.

We begin with the local existence of strong solutions, which can be established by arguments similar to those in \cite{LZ,WX,LXZthermal}.

\begin{lemma}\label{lct}
Assume that the initial data $(\n_0,u_0,\theta_0)$ satisfy the conditions of Theorems \ref{th1}--\ref{th3} and
\be\la{lct1}\ba
\inf_{x \in \OM} \n_0(x) > 0, \quad \inf_{x \in \OM} \theta_0(x) > 0.
\ea\ee
Then there exists a small time $T>0$ such that the problem \eqref{fns}--\eqref{cztj}, supplemented with the corresponding boundary or far-field condition \eqref{zqbjtj}, \eqref{yjybjtj}, or \eqref{qkjbjtj}, admits a unique strong solution $(\rho,u,\theta)$ on $\Omega\times(0,T]$ enjoying the regularity in \eqref{th12} (or \eqref{th32} when $\Omega=\mathbb{R}^2$) and
\be\la{lct2}\ba
\inf_{x \in \OM \times (0,T)} \n(x,t) > 0, \quad \inf_{x \in \OM \times (0,T)} \theta(x,t) > 0.
\ea\ee
\end{lemma}

The following Gagliardo-Nirenberg inequalities (see \cite{NI,TG}) will be used frequently.
\begin{lemma}\la{gn1}
Assume that $\OM=\T^2$ or $\OM$ is a bounded smooth domain in $\rr$.
For $2<p<\infty$, there exists a positive constant $C$ depending only on $\OM$ such that for any $f \in H^1(\OM)$,
\be\ba\la{gn11}
\| f \|_{L^p} \le Cp^{1/2}\| f \|^{2/p}_{L^2} \| f \|^{1-2/p}_{H^1}.
\ea\ee
Moreover, the term $\| f \|_{H^1}$ on the right-hand side of \eqref{gn11} can be replaced by $\| \na f \|_{L^2}$ if $\ol{f}=0$ or $f \cdot n|_{\p \OM} = 0$.
\end{lemma}

\begin{lemma}\label{wpl}
Let $0\leq a\leq B$ a.e. in $\Omega$ for a constant $B>0$, and assume that one of the following holds:
\begin{itemize}
    \item[(i)] $\Omega=\mathbb{T}^2$ or $\Omega\subset\mathbb{R}^2$ is a smooth bounded domain, with $\int_\Omega a\,dx\geq m>0$;
    \item[(ii)] $\Omega=\mathbb{R}^2$, with $\|a-1\|_{L^2}\leq M$.
\end{itemize}
Then, for every $v\in H^1(\Omega)$ and $2\leq p<\infty$,
\begin{equation}\label{wp01}
\|v\|_{L^p}
\leq C\sqrt{p}\bigl(\|\sqrt{a}v\|_{L^2}+\|\nabla v\|_{L^2}\bigr),
\end{equation}
where $C>0$ depends only on $\Omega$, $B$, and $m$ in case~(i), and only on $M$ in case~(ii).
In particular, if $av=0$ a.e. in $\Omega$, then
\begin{equation}\label{wp02}
\|v\|_{L^p}\leq C\sqrt{p}\|\nabla v\|_{L^2}.
\end{equation}
\end{lemma}

\begin{proof}
In case~(i), by H\"older's and Poincar\'e's inequalities, we have
\begin{align*}
m|\bar{v}|
&\leq \int_\Omega a|\bar{v}|\,dx
\leq \int_\Omega a|v|\,dx + \int_\Omega a|v-\bar{v}|\,dx \\
&\leq \|\sqrt{a}\|_{L^2} \|\sqrt{a}v\|_{L^2} + \|a\|_{L^2}\|v-\bar{v}\|_{L^2} \\
&\leq C\bigl(\|\sqrt{a}v\|_{L^2}+\|\nabla v\|_{L^2}\bigr).
\end{align*}
Applying Poincar\'e's inequality again gives
\begin{equation}\label{wp11}
\|v\|_{L^2}
\leq C\bigl(\|\sqrt{a}v\|_{L^2}+\|\nabla v\|_{L^2}\bigr).
\end{equation}

In case~(ii), H\"older's, Gagliardo--Nirenberg, and Young's inequalities yield
\begin{align*}
\|v\|_{L^2}^2
&= \int_{\mathbb{R}^2}a|v|^2\,dx + \int_{\mathbb{R}^2}(1-a)|v|^2\,dx \\
&\leq \|\sqrt{a}v\|_{L^2}^2 + \|1-a\|_{L^2}\|v\|_{L^4}^2 \\
&\leq \|\sqrt{a}v\|_{L^2}^2 + CM\|v\|_{L^2}\|\nabla v\|_{L^2} \\
&\leq \|\sqrt{a}v\|_{L^2}^2 + \frac{1}{2}\|v\|_{L^2}^2 + C \|\nabla v\|_{L^2}^2,
\end{align*}
which implies \eqref{wp11}.

Finally, \eqref{wp11} and \eqref{gn11} give \eqref{wp01}, and \eqref{wp02} follows immediately.
\end{proof}

We will frequently use the following div-curl estimates (see \cite{AJ,MD,WWV}) to bound $\na u$.
\begin{lemma}\la{dc}
Let $k \ge 0$ be an integer and $1<p<\infty$, and let $\OM$ be a simply connected bounded domain in $\rr$ with $C^{k+1,1}$ boundary $\p \OM$.
Then there exists a positive constant $C$ depending only on $k$, $p$, and $\OM$ such that for every $u\in W^{k+1,p}(\OM)$ with $u \cdot n=0$ on $\p \OM$, the following estimate holds:
\be\ba\la{dc1}
\| \na u \|_{W^{k,p}} \le C\left( \|\div u\|_{W^{k,p}} +\| \curl u \|_{W^{k,p}} \right).
\ea\ee
\end{lemma}

To estimate $\| \na u\|_{L^{\infty}}$ and $\| \na \n\|_{L^{q}}$, we require the following Beale-Kato-Majda type inequality; its proof can be found in \cite{K,BKM,CL}.
\begin{lemma}\la{bkm}
Let $2<q<\infty$.
Assume that $\OM$ is a simply connected bounded smooth domain in $\rr$ and $u\in  \left\{ W^{2, q}(\Omega ) \big| u \cdot n=0, \curl u = -A u \cdot n^\bot \,\,\,\text{on}\,\,\, \partial\Omega \right\}$,
or $u \in W^{2,q}(\T^2)$, or $\na u \in L^2(\rr) \cap D^{1,q}(\rr)$.
Then there exists a positive constant $C$ depending only on $\OM$ and $q$ such that
\be\ba\la{bkm1}
\|\na u\|_{L^\infty} \le C \left( \|\div u \|_{L^\infty}
+ \|\curl u\|_{L^\infty} \right) \log \left(e+ \|\na^2 u\|_{L^q} \right)+ C\|\na u\|_{L^2}+C.
\ea\ee
\end{lemma}

The following Poincar\'e-type inequalities can be found in \cite[Lemma 4.1]{FLL}.

\begin{lemma}\la{yjypie}
Let $\Omega\subset\mathbb{R}^2$ be a smooth bounded domain.
Assume that $u \in H^2(\OM)$ with $u \cdot n = 0$ on $\p \OM$.
There exists a positive constant $C$ depending on $\OM$ such that
\be\la{emdu}\ba
\| \na \dot{u} \|_{L^2}
\le C \left( \| \div \dot{u} \|_{L^2}+\| \curl \dot{u} \|_{L^2}+\| \na u \|^2_{L^4} \right).
\ea\ee
\end{lemma}

\begin{lemma}\label{bdjac}
Let $\Omega\subset\mathbb{R}^2$ be a smooth bounded domain.
If $u,b\in H^1(\Omega;\mathbb{R}^2)$ satisfy $u\cdot n=b\cdot n=0$ on $\partial\Omega$, then for every $f\in H^1(\Omega)$,
\begin{equation}\label{bdjac01}
\left|\int_\Omega f\bigl(\nabla u^1\cdot\nabla^\bot b^2
+\nabla b^1\cdot\nabla^\bot u^2\bigr)\,dx\right|
\leq C_\Omega\|f\|_{H^1}\|u\|_{H^1}\|b\|_{H^1}.
\end{equation}
\end{lemma}
\begin{proof}
Assume first that $f\in C^\infty(\overline{\Omega})$.
For $w\in H^1(\Omega)$, let $\phi\in H_0^1(\Omega)$ solve
\be\la{bdjac11}\ba
\begin{cases}
-\Delta\phi=\nabla w\cdot\nabla^\bot f \quad & \text{ in }\Omega, \\
\phi=0 \quad & \text{ on }\partial\Omega.
\end{cases}
\ea\ee
By Wente's inequality \cite[Theorem~1.1]{GY}, we have
\be\la{bdjac12}\ba
\|\nabla\phi\|_2\leq C_\Omega\|\nabla w\|_2\|\nabla f\|_2.
\ea\ee
Hence, for any $v\in H_0^1(\Omega)$, integrating by parts gives
\begin{equation}\label{bdjac13}
\begin{aligned}
\left|\int_\Omega f\nabla v\cdot\nabla^\bot w\,dx\right|
&=\left|\int_\Omega v\nabla w\cdot\nabla^\bot f\,dx\right|
=\left|\int_\Omega\nabla v\cdot\nabla\phi\,dx\right|\\
&\leq C_\Omega\|\nabla f\|_2\|\nabla v\|_2\|\nabla w\|_2.
\end{aligned}
\end{equation}
Since $\nabla v\cdot\nabla^\bot w=-\nabla w\cdot\nabla^\bot v$, \eqref{bdjac13} also holds for $v\in H^1(\Omega)$ and $w\in H_0^1(\Omega)$.

Let $\widetilde{\tau}\in C^\infty(\overline{\Omega};\mathbb{R}^2)$ be an extension of the unit tangent $\tau$ on $\partial\Omega$, and set $a=u\cdot\widetilde{\tau}$ and $c=b\cdot\widetilde{\tau}$. Then
\be\la{bdjac14}\ba
\|a\|_{H^1}+\|a\widetilde{\tau}\|_{H^1}\leq C_\Omega\|u\|_{H^1}, \qquad
\|c\|_{H^1}+\|c\widetilde{\tau}\|_{H^1}\leq C_\Omega\|b\|_{H^1}.
\ea\ee
Since $u\cdot n=b\cdot n=0$ on $\partial\Omega$, both $u-a\widetilde{\tau}$ and $b-c\widetilde{\tau}$ belong to $H_0^1(\Omega;\mathbb{R}^2)$. By \eqref{bdjac13} and bilinearity, we are reduced to proving \eqref{bdjac01} with $(u,b)$ replaced by $(a\widetilde{\tau},c\widetilde{\tau})$.

Using the product rule and the cancellation $\nabla a\cdot\nabla^\bot c+\nabla c\cdot\nabla^\bot a=0$, we arrive at
\be\la{bdjac15}\ba
&\nabla(a\widetilde{\tau}^1)\cdot\nabla^\bot(c\widetilde{\tau}^2)
+\nabla(c\widetilde{\tau}^1)\cdot\nabla^\bot(a\widetilde{\tau}^2)\\
& = \widetilde{\tau}^1\nabla(ac)\cdot\nabla^\bot\widetilde{\tau}^2
+\widetilde{\tau}^2\nabla\widetilde{\tau}^1\cdot\nabla^\bot(ac)
+2ac\nabla\widetilde{\tau}^1\cdot\nabla^\bot\widetilde{\tau}^2.
\ea\ee
Applying H\"older's inequality and the Sobolev inequality, we derive
\be\la{bdjac16}\ba
&\left|\int_\Omega f\bigl(\nabla(a\widetilde{\tau}^1)\cdot\nabla^\bot(c\widetilde{\tau}^2)
+\nabla(c\widetilde{\tau}^1)\cdot\nabla^\bot(a\widetilde{\tau}^2)\bigr)\,dx\right|\\
&\quad\leq C_\Omega\|f\|_4\bigl(\|\nabla(ac)\|_{4/3}+\|ac\|_{4/3}\bigr)\\
&\quad\leq C_\Omega\|f\|_4\bigl(\|a\|_4\|\nabla c\|_2+\|c\|_4\|\nabla a\|_2+\|a\|_4\|c\|_2\bigr)\\
&\quad\leq C_\Omega\|f\|_{H^1}\|u\|_{H^1}\|b\|_{H^1}.
\ea\ee
This proves \eqref{bdjac01} for $f\in C^\infty(\overline{\Omega})$, and the general case follows by density.
\end{proof}

\section{A priori estimates on $\T^2$}

In this section, we derive some a priori estimates for the case $\OM=\mathbb{T}^2$.
Assume that the initial data $(\n_0,u_0,\theta_0)$ satisfy (\ref{th11}) and (\ref{lct1}).
Let $(\n,u,\theta)$ be a strong solution to (\ref{fns})--(\ref{zqbjtj}) on $\T^2 \times (0,T]$, whose existence is guaranteed by Lemma \ref{lct}.

Moreover, since the total momentum is conserved for classical solutions
of (\ref{fns}) and the system is Galilean invariant,
we may assume without loss of generality that
\be\ba\la{csdl}
\int_{\T^2} \n u dx = \int_{\T^2} \n_0 u_0 dx = 0 \quad \text{ for all } t \in [0,T].
\ea\ee

We define the effective viscous flux $G$ as
\be\ba\la{gw}
G \triangleq (2\mu+\lam)\div u - (P-\ol{P}).
\ea\ee

We set
\be\ba\la{a1a2}
Q \triangleq 2\mu |D(u)|^2 + \lam (\div u)^2, \quad
A_1^2(t) \triangleq e + \frac{1}{\nu} \| G \|_{L^2}^2 + \mu \| \o \|_{L^2}^2.
\ea\ee

This section aims to derive the following a priori estimates.

\begin{proposition}\label{prop1}
Let $(\rho,u,\theta)$ be a strong solution on $\mathbb{T}^2\times[0,T]$.
There exist constants $N>1$ and $\nu_1>0$ depending only on
$\mu$, $E_0$, $M_0$, $\| \n_0 \|_{L^\infty}$, $\| u_0 \|_{H^1}$, and $\| \sqrt{\n_0} \theta_0 \|_{L^2}$
such that if $(\n,u,\theta)$ satisfies, for $\tau_\nu = \nu^{-8}$,
\be\label{pr01}\ba
\sup_{0\leq t\leq T} \|\rho(t)\|_\infty \leq 2 \left(1 + \| \n_0 \|_{L^\infty} \right), \quad \sup_{\tau_\nu \leq t \leq T} \|\theta(t)\|_\infty\leq \nu^{N},
\ea\ee
then
\be\label{pr02}\ba
\sup_{0\leq t\leq T} \|\rho(t)\|_\infty \leq \frac32 \left(1 + \| \n_0 \|_{L^\infty} \right), \quad \sup_{\tau_\nu\leq t\leq T} \|\theta(t)\|_\infty\leq \frac12 \nu^{N},
\ea\ee
provided that $\nu \ge \nu_1$.

Under the same assumptions, for any $\delta>0$ there exists a positive constant $C_\delta$ such that, whenever $\tau_\nu+\delta\le T$,
\be\label{pr03}\ba
 \sup_{\tau_\nu+\delta\le t\le T}\|\theta(t)\|_\infty
 \le C_\delta.
\ea\ee
There also exist positive constants $T_{w}$ and $\theta_*$ such that, whenever
$T\ge T_{w}$,
\be\label{pr04}\ba
\theta(t,x)\ge \theta_*
\quad \textnormal{ for all } (t,x) \in[T_{w},T] \times \T^2.
\ea\ee
\end{proposition}

\subsection{Some common estimates}

\begin{lemma}\la{fpl1}
There exists a positive constant $C$ depending only on
$\mu$, $E_0$, $M_0$, $\| \n_0 \|_{L^\infty}$, $\| u_0 \|_{L^2}$, and $\| \sqrt{\n_0} \theta_0 \|_{L^2}$ such that
\be\ba\la{fp01}
\sup_{0 \leq t \leq T} \int \left( \n + \rho |u|^2 + \n \theta \right) dx
+ \int_0^T \int \left( \frac{Q}{\theta} + |\na \log \theta|^2 \right) dx dt \le C,
\ea\ee
and
\be\la{fp01a}\ba
\| \theta \|_{H^1} \le C \left( 1 + \| \na \theta \|_{L^2} \right).
\ea\ee
Moreover, for any $t \in [0,T]$, it holds that
\begin{equation}\label{fp001}
\int \rho \theta dx \ge M_0 \exp \left(-1-\frac{E_0}{M_0}\right)>0.
\end{equation}
\end{lemma}
\begin{proof}
First, the continuity equation $(\ref{fns})_1$ gives
\be\la{fp11a}\ba
\int \n dx = \int \n_0 dx = M_0.
\ea\ee
Multiplying $(\ref{fns})_2$ by $u$ and integrating by parts over $\T^2$, we derive
\be\la{fp11}\ba
\frac{d}{dt} \int \frac{1}{2} \rho |u|^2 dx
+ \int \left( \mu |\na u|^2 + (\mu+\lam) (\div u)^2 \right) dx = \int P \div u dx.
\ea\ee
Integrating $(\ref{fns})_3$ over $\T^2$ yields
\be\la{fp12}\ba
\frac{d}{dt} \int \n \theta dx
= \int \left( 2 \mu |D(u)|^2 + \lam (\div u)^2 \right) dx - \int P \div u dx.
\ea\ee
Noting that
\be\la{fp13}\ba
\int \left( \mu |\na u|^2 + (\mu+\lam) (\div u)^2 \right) dx
= \int \left( 2\mu |D(u)|^2 + \lam (\div u)^2 \right) dx,
\ea\ee
we obtain from (\ref{fp11}) and (\ref{fp12}) that
\be\la{fp14}\ba
\frac{d}{dt} \int \left( \frac{1}{2} \rho |u|^2 + \n \theta \right) dx = 0.
\ea\ee
Integrating (\ref{fp14}) over $(0,T)$ leads to
\be\la{fp15}\ba
\sup_{0 \le t \le T} \int \left( \frac{1}{2} \rho |u|^2 + \n \theta \right) dx
\le \int \left( \frac{1}{2} \rho_0 |u_0|^2 + \n_0 \theta_0 \right) dx.
\ea\ee
Moreover, multiplying $(\ref{fns})_3$ by $1-\theta^{-1}$, integrating by parts over $\T^2$, using $(\ref{fns})_1$, and adding the resulting equation to (\ref{fp11}), we arrive at
\be\la{fp118}\ba
& \frac{d}{dt} \int \left( \frac12 \rho|u|^2 + \rho (\theta-\log\theta-1) + R (\rho \log \rho - \rho + 1) \right) dx \\
& + \int \left( \frac{2 \mu |D(u)|^2 + \lam (\div u)^2}{\theta} + \frac{|\nabla\theta|^2}{\theta^2} \right) dx = 0.
\ea\ee
Since for $\n \ge 0$ and $\theta>0$,
\be\la{fp119}\ba
\rho \log \rho - \rho + 1 \ge 0, \quad \theta-\log\theta-1 \ge 0,
\ea\ee
we integrate (\ref{fp118}) over $(0,t)$ and use (\ref{csnl}) to obtain
\be\la{fp121}\ba
& \int \left( \frac12 \rho|u|^2 + \rho (\theta-\log\theta-1) + R (\rho \log \rho - \rho + 1) \right) dx \\
& + \int_0^t \int \left( \frac{2 \mu |D(u)|^2 + \lam (\div u)^2}{\theta} + |\na \log \theta|^2 \right) dx ds = E_0.
\ea\ee
Using (\ref{fp11a}), (\ref{pr01}), and Poincar\'e's inequality, we derive
\be\la{fp122}\ba
|\ol{\theta}| \le \frac{1}{M_0} \int \left( \n \theta + \n |\theta-\ol{\theta}| \right) dx
\le C + C \| \theta - \ol{\theta} \|_{L^2}
\le C \left( 1 + \| \na \theta \|_{L^2} \right),
\ea\ee
which together with Poincar\'e's inequality yields
\be\la{fp123}\ba
\| \theta \|_{H^1} \le C \left( 1 + \| \na \theta \|_{L^2} \right).
\ea\ee
Combining (\ref{fp11a}), (\ref{fp15}), (\ref{fp119}), (\ref{fp121}), and (\ref{fp123}), we obtain (\ref{fp01}) and (\ref{fp01a}).

Finally, by (\ref{fp11a}), (\ref{fp121}), and Jensen's inequality (see \cite[Theorem 3.3]{Rudin}), we have
\be\la{fp124}\ba
- \log \left( \frac{1}{M_0} \int \rho \theta\,dx \right)
\le \frac{1}{M_0} \int \rho(-\log\theta)\,dx
\le 1 + \frac{1}{M_0} \int \rho(\theta-\log\theta-1)\,dx
\le 1+\frac{E_0}{M_0},
\ea\ee
which gives (\ref{fp001}) and completes the proof of Lemma \ref{fpl1}.
\end{proof}

\begin{lemma}\la{fpl2}
There exists a positive constant $C$ depending only on
$\mu$, $E_0$, $M_0$, $\| \n_0 \|_{L^\infty}$, $\| u_0 \|_{L^2}$, and $\| \sqrt{\n_0} \theta_0 \|_{L^2}$ such that
\be\la{fp02}\ba
\frac{d}{dt} A_1^2 + \| \sqrt{\n} \dot{u} \|_{L^2}^2
& \le \frac{C}{\nu^2} \| \na \theta \|_{L^2}^2 + C A_1^2 \| \na u \|_{L^2}^2 + C \| \na u \|_{L^2}^4,
\ea\ee
and
\be\la{fp002}\ba
\frac{d}{dt} \| \sqrt{\n} \theta \|_{L^2}^2 + 2 \| \na \theta \|_{L^2}^2
\le C \int \theta \left( |\na u|^2 + \nu |\div u|^2 + \nu^{-1} |P|^2 \right) dx.
\ea\ee
\end{lemma}
\begin{proof}
First, using the effective viscous flux $G$ defined in (\ref{gw}), we rewrite $(\ref{fns})_2$ as
\be\la{fp21}\ba
\n\dot{u}= \na G + \mu \na^\bot \o,
\ea\ee
which implies
\be\la{fp22}\ba
\Delta G = \div(\n\dot{u}), \quad \mu \Delta \o = \na^{\bot} \cdot(\n \dot{u}).
\ea\ee
Applying the standard elliptic estimates, we deduce that for any $1<p<\infty$ and any integer $k \ge 1$, there exists a positive constant $C$ depending only on $k$, $p$, and $\mu$ such that
\be\la{fp23}
\|\na^k G\|_{L^p}+\|\na^k \o\|_{L^p} \leq C \| \na ^{k-1}(\n \dot{u}) \|_{L^p}.
\ee
Multiplying (\ref{fp21}) by $2 \dot{u}$ and integrating by parts over $\T^2$, we obtain
\be\la{fp24}\ba
\frac{d}{dt} A_1^2 + 2 \| \sqrt{\n} \dot{u} \|_{L^2}^2
& = - \int \left( \mu \o^2 + \frac{1}{\nu} G^2 \right) \div u dx - 4 \int G\nabla u^1 \cdot\nabla^{\perp}u^2 dx \\
& \quad + \frac{2 \ol{P}}{\nu} \int G \div u dx
- \frac{2 R}{\nu} \int \n \dot{\theta} G dx,
\ea\ee
where we have used the identities
\be\ba\la{fp25}
\na^{\bot}\cdot \dot u= \frac{D}{Dt}\o + (\p_1 u\cdot\na) u^2 - (\p_2 u \cdot \na) u^1
 = \frac{D}{Dt}\o + \o \div u,
\ea\ee
\be\ba\la{fp26}
\div \dot u&=\frac{D}{Dt}\div u +(\p_1u\cdot\na) u^1
+(\p_2u\cdot\na)u^2 \\ 
& = \frac{1}{\nu} \frac{D}{Dt}G
+ \frac{1}{\nu} \frac{D}{Dt}(P-\ol{P})
+ 2\nabla u^1\cdot\nabla^{\perp}u^2 + (\div u)^2,
\ea\ee
and
\be\ba\la{fp27}
\dot{P} + P \div u = R \n \dot{\theta}.
\ea\ee
Since
\be\la{fp27a1}\ba
Q-P\div u
&=\nu(\div u)^2-P\div u+\mu\o^2+4\mu\na u^1\cdot\na^\bot u^2\\
&=(G-\ol P)\div u+\mu\o^2+4\mu\na u^1\cdot\na^\bot u^2,
\ea\ee
we deduce from $(\ref{fns})_3$ that
\be\la{fp27a2}\ba
-\frac{2R}{\nu}\int\n\dot\theta G dx
&=\frac{2R}{\nu}\int\na\theta\cdot\na G dx
-\frac{2R}{\nu}\int G(G-\ol P)\div u dx\\
&\quad-\frac{2R\mu}{\nu}\int G\o^2 dx
-\frac{8R\mu}{\nu}\int G\na u^1\cdot\na^\bot u^2 dx.
\ea\ee
This, combined with (\ref{fp24}), yields
\be\la{fp27a3}\ba
\frac{d}{dt} A_1^2 + 2 \| \sqrt{\n} \dot{u} \|_{L^2}^2
& = - \int \left( \mu \o^2 + \frac{1+2R}{\nu} G^2 \right) \div u dx
- \left( 4+\frac{8R\mu}{\nu} \right) \int G\nabla u^1 \cdot\nabla^{\perp}u^2 dx \\
& \quad + \frac{2 \ol{P}(1+R)}{\nu} \int G \div u dx
+ \frac{2R}{\nu} \int \na \theta \cdot \na G dx
-\frac{2R\mu}{\nu}\int G\o^2 dx,
\ea\ee
It follows from (\ref{gn11}), (\ref{pr01}), (\ref{fp01}), (\ref{fp23}), and Young's inequality that
\be\la{fp28}\ba
& - \int \left( \mu \o^2 + \frac{1+2R}{\nu} G^2 \right) \div u dx
+ \frac{2 \ol{P}(1+R)}{\nu} \int G \div u dx
-\frac{2R\mu}{\nu}\int G\o^2 dx \\
& \le C \| \o \|_{L^4}^2 \left( \| \div u \|_{L^2} + \frac{1}{\nu} \| G \|_{L^2} \right)
+ \frac{C}{\nu} \| G \|_{L^4}^2 \| \div u \|_{L^2} + \frac{C}{\nu} \| G \|_{L^2} \| \div u \|_{L^2} \\
& \le C \| \o \|_{L^2} \| \na \o \|_{L^2} \left( \| \div u \|_{L^2} + A_1 \right)
+ \frac{C}{\nu} \| G \|_{L^2} \| \na G \|_{L^2} \| \div u \|_{L^2} + C \| \sqrt{\n} \dot{u} \|_{L^2} \| \na u \|_{L^2} \\
& \le C A_1 \| \sqrt{\n} \dot{u} \|_{L^2} \| \na u \|_{L^2} + C \| \sqrt{\n} \dot{u} \|_{L^2} \| \na u \|_{L^2} \\
& \le \frac{1}{4} \| \sqrt{\n} \dot{u} \|_{L^2}^2 + C A_1^2 \| \na u \|_{L^2}^2.
\ea\ee
Noting that
\be\ba\nonumber
\na^{\bot} \cdot \na u^1=0,
\quad \div \na^{\bot}u^2=0,
\ea\ee
we conclude from \cite[Theorem II.1]{CLMS} that
\be\la{fp29}\ba
\|\na u^1
\cdot \na^{\bot}u^2\|_{\mathcal{H}^1}\le C\|\na u\|_{L^2}^2.
\ea\ee
Since $\mathcal{BMO}$ is the dual space of $\mathcal{H}^1$ (see \cite{FC}), we arrive at
\be\la{fp210}\ba
\left( 4+\frac{8R\mu}{\nu} \right) \left| \int G\nabla u^1 \cdot\nabla^{\perp}u^2 dx \right|
\le C \| \na G \|_{L^2} \| \na u \|_{L^2}^2
\le \frac{1}{4} \| \sqrt{\n} \dot{u} \|_{L^2}^2 + C \| \na u \|_{L^2}^4.
\ea\ee
By $(\ref{fns})_3$, (\ref{pr01}), (\ref{fp23}), and Young's inequality, we have
\be\la{fp211}\ba
\frac{2R}{\nu} \left| \int \na \theta \cdot \na G dx \right|
\le \frac{C}{\nu} \| \na G \|_{L^2} \| \na \theta \|_{L^2}
\le \frac{1}{4} \| \sqrt{\n} \dot{u} \|_{L^2}^2 + \frac{C}{\nu^2} \| \na \theta \|_{L^2}^2.
\ea\ee
Substituting (\ref{fp28}), (\ref{fp210}), and (\ref{fp211}) into (\ref{fp27a3}) leads to
\be\la{fp212}\ba
\frac{d}{dt} A_1^2 + \| \sqrt{\n} \dot{u} \|_{L^2}^2
& \le \frac{C}{\nu^2} \| \na \theta \|_{L^2}^2 + C A_1^2 \| \na u \|_{L^2}^2 + C \| \na u \|_{L^2}^4,
\ea\ee
which gives (\ref{fp02}).

Moreover, multiplying $(\ref{fns})_3$ by $2 \theta$ and integrating by parts over $\T^2$, we obtain
\be\la{fp213}\ba
\frac{d}{dt} \| \sqrt{\n} \theta \|_{L^2}^2 + 2 \| \na \theta \|_{L^2}^2
& = 2 \int \theta \left( Q - P \div u \right) dx \\
& \le C \int \theta \left( |\na u|^2 + \nu |\div u|^2 + P |\div u| \right) dx \\
& \le C \int \theta \left( |\na u|^2 + \nu |\div u|^2 + \nu^{-1} |P|^2 \right) dx.
\ea\ee
This yields (\ref{fp002}) and completes the proof of Lemma \ref{fpl2}.
\end{proof}

\begin{lemma}\la{fpl3}
There exist positive constants $\de_0$ and $C$ depending only on
$\mu$, $E_0$, $M_0$, $\| \n_0 \|_{L^\infty}$, $\| u_0 \|_{L^2}$, and $\| \sqrt{\n_0} \theta_0 \|_{L^2}$ such that
\be\la{fp03}\ba
& \frac{d}{dt} \left( \| \sqrt{\n} \dot{u} \|_{L^2}^2 + 2 \int G \p_i u \cdot \na u^i dx \right)
+ \de_0 \left( \| \na \dot{u} \|_{L^2}^2 + \nu \| \dot{\div u} \|^2_{L^2} \right) \\
& \le \frac{C}{\nu} \| \sqrt{\n} \dot{\theta} \|_{L^2}^2
+ C \| \sqrt{\n} \dot{u} \|_{L^2}^2 \| \na u \|_{L^2}^2
+ C \left( \| \na u \|_{L^4}^4 + \nu \| \div u \|_{L^4}^4 + \| P \div u \|_{L^2}^2 + \| \na u \|_{L^2}^2 \right).
\ea\ee
\end{lemma}
\begin{proof}
First, applying the operator $ \dot u^j[\pa/\pa t+\div(u\cdot)]$ to $ (\ref{fp21})^j$, summing with respect to $j$, and integrating by parts over $\T^2$, we obtain
\be\la{fp31}\ba
\frac{d}{dt}\left(\frac{1}{2}\int\rho|\dot{u}|^2dx \right)
& = \int \bigg( {\dot{u}}\cdot \nabla G_t +{\dot{u}}^j \div(u \partial_j G) \bigg) dx \\
& \quad + \mu \int \bigg( {\dot{u}}\cdot \nabla ^\bot \omega _t 
+{\dot{u}}^j\partial _k(u^k (\nabla ^\bot \omega )_j ) \bigg) dx \\
& \triangleq I_1+I_2.
\ea\ee
Integration by parts yields
\be\la{fp32}\ba
I_1 & = - \int \div \dot{u} \left( \dot{G}-u \cdot \na G \right) dx
- \int u \cdot \na \dot{u}^j \p_j G dx \\
& = - \int \div \dot{u} \dot{G} dx
- \int G \left( \div u \div \dot{u} + u \cdot \na \div \dot{u} \right) dx
+ \int G \left( u \cdot \na \div \dot{u} + \p_j u^i \p_i \dot{u}^j \right) dx \\
& = - \int \div \dot{u} \dot{G} dx
+ \int G \left( \na u^1 \cdot \na^\bot \dot{u}^2 + \na \dot{u}^1 \cdot \na^\bot u^2 \right) dx,
\ea\ee
where we have used the identity
\be\la{fp33}\ba
\sum_{i,j=1}^{2} \p_j u^i \p_i \dot{u}^j
= \div u \div \dot{u} + \na u^1 \cdot \na^\bot \dot{u}^2 + \na \dot{u}^1 \cdot \na^\bot u^2.
\ea\ee
We now estimate the first term in the last line of (\ref{fp32}).
The definition of $G$ shows
\be\ba\la{fp34}
\div \dot{u} & = \dot{\div u} + \p_i u^j \p_j u^i, \quad \dot{G} = \nu \dot{\div u} - \dot{P} + \ol{P_t},
\ea\ee
which gives
\be\la{fp35}\ba
- \int \div \dot{u} \dot{G} dx
= - \nu \| \dot{\div u} \|^2_{L^2}
+ \int \dot{\div u} \left( \dot{P} - \ol{P_t} \right) dx - \int \dot{G} \p_i u^j \p_j u^i dx.
\ea\ee
From $(\ref{fns})_1$, we deduce that
\be\la{fp36}\ba
\p_t P + \div(P u) = R \rho \dot \theta,
\ea\ee
which implies
\be\la{fp37}\ba
\ol{P_t} = R \int \rho \dot \theta dx.
\ea\ee
Using (\ref{gw}), (\ref{pr01}), (\ref{fp01}), (\ref{fp27}), and (\ref{fp37}), we arrive at
\be\la{fp38}\ba
\| \dot{P} - \ol{P_t} \|_{L^2}^2
\le C \| \sqrt{\n} \dot{\theta} \|_{L^2}^2 + C \| P \div u \|_{L^2}^2,
\ea\ee
and
\be\la{fp39}\ba
\| G \div u \|_{L^2}^2
\le C \nu^2 \| \div u \|_{L^4}^4 + C \| P \div u \|_{L^2}^2 + C \| \div u \|_{L^2}^2.
\ea\ee
In addition, integration by parts leads to
\be\la{fp310}\ba
& \int \dot{G} \p_i u^j \p_j u^i dx \\
& = \int ( G_t + u \cdot \na G ) \p_i u \cdot \na u^i dx \\
& = \frac{d}{dt} \left( \int G \p_i u \cdot \na u^i dx \right) 
- 2 \int G \p_i u \cdot \na u^i_t dx
- \int G \div u \p_i u \cdot \na u^i dx 
- 2 \int G u \cdot \na \p_i u \cdot \na u^i dx \\
& = \frac{d}{dt} \left( \int G \p_i u \cdot \na u^i dx \right) 
- 2 \int G \p_i u \cdot \na \dot{u}^i dx
+ 2 \int G \p_i u \cdot \na u \cdot \na u^i dx
-\int G \div u \p_i u \cdot \na u^i dx \\
& = \frac{d}{dt} \left( \int G \p_i u \cdot \na u^i dx \right) 
- 2 \int G \left( \div u \div \dot{u} + \na u^1 \cdot \na^\bot \dot{u}^2 + \na \dot{u}^1 \cdot \na^\bot u^2 \right) dx \\
& \quad + \int G \left( (\div u)^3 + 4 \div u \na u^1\cdot \na^\bot u^2 \right) dx \\
& = \frac{d}{dt} \left( \int G \p_i u \cdot \na u^i dx \right) 
- 2 \int G \left( \na u^1 \cdot \na^\bot \dot{u}^2 + \na \dot{u}^1 \cdot \na^\bot u^2 \right) dx \\
& \quad - \int G \left( 2 \div u \dot{\div u} + (\div u)^3 \right) dx,
\ea\ee
where we have use the facts
\be\la{fp311}\ba
\sum_{i=1}^{2} \p_i u \cdot \na u^i
= (\div u)^2 + 2 \na u^1 \cdot \na^\bot u^2, \quad
\sum_{i=1}^{2} \p_i u \cdot \na u \cdot \na u^i
= (\div u)^3 +3 \div u \na u^1\cdot \na^\bot u^2,
\ea\ee
and
\be\la{fp312}\ba
\div u \div \dot{u} = \div u \dot{\div u} + (\div u)^3 + 2 \div u \na u^1 \cdot \na^\bot u^2.
\ea\ee
It follows from (\ref{pr01}), (\ref{fp23}), (\ref{fp32}), (\ref{fp35}), (\ref{fp38}), (\ref{fp39}), (\ref{fp310}), and Young's inequality that
\be\la{fp313}\ba
I_1 & = - \nu \| \dot{\div u} \|^2_{L^2}
+ \int \dot{\div u} \left( \dot{P} - \ol{P_t} \right) dx
- \frac{d}{dt} \left( \int G \p_i u \cdot \na u^i dx \right) \\
& \quad + 3 \int G \left( \na u^1 \cdot \na^\bot \dot{u}^2 + \na \dot{u}^1 \cdot \na^\bot u^2 \right) dx
+ \int G \left( 2 \div u \dot{\div u} + (\div u)^3 \right) dx \\
& \le - \frac{\nu}{2} \| \dot{\div u} \|^2_{L^2}
+ \frac{C}{\nu} \left( \| \dot{P} - \ol{P_t} \|_{L^2}^2 + \| G \div u \|_{L^2}^2 \right)
- \frac{d}{dt} \left( \int G \p_i u \cdot \na u^i dx \right) \\
& \quad + C \| G\|_{\mathcal{BMO}} \left( \|\na u^1\cdot \na^{\bot}\du^2\|_{\mathcal{H}^1}
+ \| \na \dot{u}^1 \cdot \na^\bot u^2 \|_{\mathcal{H}^1} \right)
+ C \| G \div u \|_{L^2} \| \div u \|_{L^4}^2 \\
& \le - \frac{\nu}{2} \| \dot{\div u} \|^2_{L^2}
+ \frac{C}{\nu} \left( \| \sqrt{\n} \dot{\theta} \|_{L^2}^2 + \| P \div u \|_{L^2}^2 + \nu^2 \| \div u \|_{L^4}^4 + C \| \div u \|_{L^2}^2 \right)
- \frac{d}{dt} \left( \int G \p_i u \cdot \na u^i dx \right) \\
& \quad + C \| \na G \|_{L^2} \| \na u \|_{L^2} \| \na \dot{u} \|_{L^2}
+ C \left( \nu \| \div u \|_{L^4}^2 + \| P \div u \|_{L^2} + \| \div u \|_{L^2} \right) \| \div u \|_{L^4}^2 \\
& \le - \frac{\nu}{2} \| \dot{\div u} \|^2_{L^2} + \ep \| \na \dot{u} \|_{L^2}^2
- \frac{d}{dt} \left( \int G \p_i u \cdot \na u^i dx \right)
+ \frac{C}{\nu} \| \sqrt{\n} \dot{\theta} \|_{L^2}^2 \\
& \quad + C(\ep) \| \sqrt{\n} \dot{u} \|_{L^2}^2 \| \na u \|_{L^2}^2
+ C \left( \nu \| \div u \|_{L^4}^4 + \| P \div u \|_{L^2}^2 + \| \div u \|_{L^2}^2 + \| \na u \|_{L^4}^4 \right).
\ea\ee
On the other hand, integration by parts together with (\ref{fp25}) and Young's inequality gives
\be\la{fp314}\ba
I_2 & = \mu \int \left({\dot{u}}\cdot \nabla ^\bot \omega _t
+{\dot{u}}^j \p_k \left( u^k (\na^\bot \o)^j \right) \right) dx \\
& = - \mu \int \curl \dot{u} \o_t dx-\mu \int u \cdot \na \dot{u} \cdot \na^\bot \o dx \\
& = - \mu \int (\curl \dot{u})^2 dx
+ \mu \int \omega \left( \p_1 u \cdot \na \dot u^2 - \p_2 u \cdot \na \dot u^1 \right) dx \\
& \le - \mu \int (\curl \dot{u})^2 dx
+ \ep \| \na \dot{u} \|_{L^2}^2 + C(\ep) \| \na u \|_{L^4}^4.
\ea\ee
By (\ref{fp34}), we have
\be\la{fp315}\ba
\| \na \dot{u} \|_{L^2}^2 \le C \| \div \dot{u} \|_{L^2}^2 + C \| \curl \dot{u} \|_{L^2}^2
\le C \| \dot{\div u} \|_{L^2}^2 + C \| \na u \|_{L^4}^4 + C \| \curl \dot{u} \|_{L^2}^2.
\ea\ee
Substituting (\ref{fp313}) and (\ref{fp314}) into (\ref{fp31}) and using (\ref{fp315}), we derive
\be\la{fp316}\ba
& \frac{d}{dt} \left( \| \sqrt{\n} \dot{u} \|_{L^2}^2 + 2 \int G \p_i u \cdot \na u^i dx \right)
+ \frac{\nu}{2} \| \dot{\div u} \|^2_{L^2}
+ \mu \| \curl \dot{u} \|_{L^2}^2 \\
& \le 4 \ep \| \na \dot{u} \|_{L^2}^2
+ \frac{C}{\nu} \| \sqrt{\n} \dot{\theta} \|_{L^2}^2
+ C(\ep) \| \sqrt{\n} \dot{u} \|_{L^2}^2 \| \na u \|_{L^2}^2 \\
& \quad + C \left( \nu \| \div u \|_{L^4}^4 + \| P \div u \|_{L^2}^2 + \| \div u \|_{L^2}^2 + \| \na u \|_{L^4}^4 \right) \\
& \le C \ep \left( \| \dot{\div u} \|_{L^2}^2 + \| \curl \dot{u} \|_{L^2}^2 \right)
+ \frac{C}{\nu} \| \sqrt{\n} \dot{\theta} \|_{L^2}^2
+ C(\ep) \| \sqrt{\n} \dot{u} \|_{L^2}^2 \| \na u \|_{L^2}^2 \\
& \quad + C \left( \| \na u \|_{L^4}^4 + \nu \| \div u \|_{L^4}^4 + \| P \div u \|_{L^2}^2 + \| \na u \|_{L^2}^2 \right).
\ea\ee
Choosing $\ep$ sufficiently small in (\ref{fp316}), we conclude that there exists $\de_0>0$ such that (\ref{fp03}) holds, which completes the proof of Lemma \ref{fpl3}.
\end{proof}

\begin{lemma}\la{fpl4}
For any $0 < \ep \le 1$, there exists a positive constant $C(\ep)$ depending only on
$\ep$, $\mu$, $E_0$, $M_0$, $\| \n_0 \|_{L^\infty}$, $\| u_0 \|_{L^2}$, and $\| \sqrt{\n_0} \theta_0 \|_{L^2}$ such that
\be\la{fp04}\ba
& \frac{d}{dt} \int \left( \frac{1}{2} |\na \theta|^2 - \theta Q \right) dx
+ \frac{1}{2} \int \n |\dot{\theta}|^2 dx \\
& \le \ep \left( \| \na \dot{u} \|_{L^2}^2 + \nu \|\dot{\div u}\|_{L^2}^2 \right)
+ C(\ep) \int \theta^2 \left( |\na u|^2 + \lam (\div u)^2 \right) dx \\
& \quad + C(\ep) \left( \| \na u \|_{L^2}^2 \| \na \theta \|_{L^2}^2 + \| \na u \|_{L^4}^4 + \nu^2 \| \div u \|_{L^4}^4 + \| P \div u \|_{L^2}^2 \right).
\ea\ee
\end{lemma}
\begin{proof}
First, multiplying $(\ref{fns})_3$ by $\dot{\theta}$ yields
\be\ba\la{fp41}
\int \n |\dot{\theta}|^2 dx
- \int \Delta \theta \dot{\theta} dx
= \int \left( Q - P \div u \right) \dot{\theta} dx.
\ea\ee
Integration by parts together with $(\ref{fns})_3$, (\ref{gn11}), and Young's inequality yields
\be\ba\la{fp42}
& \int \Delta \theta \dot{\theta} dx
= \int \Delta \theta \left( \theta_t + u \cdot \na \theta \right) dx \\
& = - \frac{1}{2} \frac{d}{dt} \int |\na \theta|^2 dx
- \int \p_i \theta \p_i u^j \p_j \theta dx
+ \frac{1}{2} \int |\na \theta|^2 \div u dx \\
& \le - \frac{1}{2} \frac{d}{dt} \int |\na \theta|^2 dx
+ C \| \na u \|_{L^2} \| \na \theta \|_{L^4}^2 \\
& \le - \frac{1}{2} \frac{d}{dt} \int |\na \theta|^2 dx
+ C \| \na u \|_{L^2} \| \na \theta \|_{L^2} \| \Delta \theta \|_{L^2} \\
& \le - \frac{1}{2} \frac{d}{dt} \int |\na \theta|^2 dx
+ C \| \na u \|_{L^2} \| \na \theta \|_{L^2}
\left( \| \n \dot{\theta} \|_{L^2} + \| \na u \|_{L^4}^2 + \nu \| \div u \|_{L^4}^2 + \| P \div u \|_{L^2} \right) \\
& \le - \frac{1}{2} \frac{d}{dt} \int |\na \theta|^2 dx
+ \frac{1}{4} \| \sqrt{\n} \dot{\theta} \|_{L^2}^2
+ C \left( \| \na u \|_{L^2}^2 \| \na \theta \|_{L^2}^2 + \| \na u \|_{L^4}^4 + \nu^2 \| \div u \|_{L^4}^4 + \| P \div u \|_{L^2}^2 \right).
\ea\ee
A direct calculation gives
\be\ba\la{fp43}
\dot{Q} + Q \div u & = 2\mu(\p_i u^j + \p_j u^i)(\p_i \dot{u}^j - \p_i u^k \p_k u^j) + 2\lambda \div u \dot{\div u} \\
& \quad + \lambda (\div u)^3 + 2\mu |D(u)|^2 \div u.
\ea\ee
Using (\ref{fp43}), integration by parts, and Young's inequality, we obtain for any $0 < \ep \le 1$,
\be\ba\la{fp44}
\int Q \dot{\theta} dx
& = \frac{d}{dt} \int \theta Q dx - \int \theta (\dot{Q} + Q \div u) dx \\
& \le \frac{d}{dt} \int \theta Q dx
+ \ep \left( \| \na \dot{u} \|_{L^2}^2 + \nu \|\dot{\div u}\|_{L^2}^2 \right) \\
& \quad + C(\ep) \int \theta^2 \left( |\na u|^2 + \lam (\div u)^2 \right) dx
+ C(\ep) \int \left( |\na u|^4 + \lambda (\div u)^4 \right) dx.
\ea\ee
It follows from Young's inequality that
\be\ba\la{fp45}
- \int P \div u \dot{\theta} dx
\le \frac{1}{4} \int \n |\dot{\theta}|^2 dx + C \int \theta^2 (\div u)^2 dx
\ea\ee
Combining (\ref{fp41}), (\ref{fp42}), (\ref{fp44}), and (\ref{fp45}) gives (\ref{fp04}) and completes the proof of Lemma \ref{fpl4}.
\end{proof}

\begin{lemma}\la{fpl5}
There exists a positive constant $C$ depending only on
$\mu$, $E_0$, $M_0$, $\| \n_0 \|_{L^\infty}$, $\| u_0 \|_{L^2}$, and $\| \sqrt{\n_0} \theta_0 \|_{L^2}$ such that
\be\la{fp05}\ba
\frac{d}{dt} \| \sqrt{\n} \dot{\theta} \|_{L^2}^2 + \| \na \dot{\theta} \|_{L^2}^2
& \le C \| \sqrt{\n} \dot{\theta} \|_{L^2}^2
+ C \| \na u \|_{L^4}^2 \left( \| \na u \|_{L^4}^4 + \nu^2 \| \div u \|_{L^4}^4 + \| P \div u \|_{L^2}^2 \right) \\
& \quad + C \left( \| \na \dot{u} \|_{L^2}^2 + \nu \| \dot{\div u} \|_{L^2}^2 + \| \sqrt{\n} \dot{\theta} \|_{L^2}^2 \right) \left( \| \na u \|_{L^4}^2 + \nu \| \div u \|_{L^4}^2 + \nu^{-1} \| P \|_{L^4}^2 \right).
\ea\ee
\end{lemma}
\begin{proof}
First, it follows from $(\ref{fns})_3$ and (\ref{pr01}) that
\be\la{fp51}\ba
\|\nabla^2\theta\|_{L^2}^2 \le C \|\Delta\theta\|_{L^2}^2
\le C \left( \| \sqrt{\n} \dot{\theta}\|_{L^2}^2 + \| \na u \|_{L^4}^4 + \nu^2 \| \div u \|_{L^4}^4 + \| P \div u \|_{L^2}^2 \right).
\ea\ee
Applying $\p_t + \div(u \cdot)$ to $(\ref{fns})_3$ and using $(\ref{fns})_1$, we obtain
\be\la{fp52}\ba
& \n (\p_t \dot{\theta} + u \cdot \na \dot{\theta}) - \Delta \dot{\theta} \\
& = \p_i \left( \div u \p_i \theta - (\p_i u^j + \p_j u^i) \p_j \theta \right) \\
& \quad + 2\mu(\p_i u^j + \p_j u^i)(\p_i \dot{u}^j - \p_i u^k \p_k u^j) + 2 \lambda \div u \dot{\div u} \\
& \quad + \lambda (\div u)^3 + 2\mu |D(u)|^2 \div u
- P \dot{\div u} - R \n \dot{\theta} \div u.
\ea\ee
Multiplying (\ref{fp52}) by $\dot{\theta}$, integrating by parts over $\T^2$, and using (\ref{pr01}), (\ref{fp51}), and Poincar\'e's inequality, we derive
\be\la{fp53}\ba
& \frac{1}{2} \frac{d}{dt} \int \n |\dot{\theta}|^2 dx
+ \| \na \dot{\theta} \|_{L^2}^2 \\
& \le C \int |\na u| |\na \theta| |\na \dot{\theta}| dx
+ C \int \left( |\na u| |\na \dot{u}| + |\na u|^3 \right) |\dot{\theta}| dx \\
& \quad + C \int \left( \nu |\div u| |\dot{\div u}| + \nu |\div u|^3 + P |\dot{\div u}|
+ \n |\dot{\theta}| |\div u| \right) |\dot{\theta}| dx \\
& \le C \| \na \dot{\theta} \|_{L^2} \| \na u \|_{L^4} \| \na \theta \|_{L^4}
+ C \left( \| \na \dot{u} \|_{L^2} \| \na u \|_{L^4}
+ \| \na u \|_{L^4}^3 \right) \| \dot{\theta} \|_{L^4} \\
& \quad + C \left( \nu \| \dot{\div u} \|_{L^2} \| \div u \|_{L^4}
+ \nu \| \div u \|_{L^4}^3 + \| \dot{\div u} \|_{L^2} \| P \|_{L^4}
+ \| \sqrt{\n} \dot{\theta} \|_{L^2} \| \div u \|_{L^4} \right) \| \dot{\theta} \|_{L^4} \\
& \le C \| \na \dot{\theta} \|_{L^2} \| \na u \|_{L^4}
\left( \| \sqrt{\n} \dot{\theta}\|_{L^2} + \| \na u \|_{L^4}^2 + \nu \| \div u \|_{L^4}^2 + \| P \div u \|_{L^2} \right) \\
& \quad + C \left( \| \na \dot{u} \|_{L^2} \| \na u \|_{L^4}
+ \| \na u \|_{L^4}^3 + \nu \| \dot{\div u} \|_{L^2} \| \div u \|_{L^4} \right) \left( \| \sqrt{\n} \dot{\theta} \|_{L^2} + \| \na \dot{\theta} \|_{L^2} \right) \\
& \quad + C \left( \nu \| \div u \|_{L^4}^3 + \| \dot{\div u} \|_{L^2} \| P \|_{L^4}
+ \| \sqrt{\n} \dot{\theta} \|_{L^2} \| \div u \|_{L^4} \right)
\left( \| \sqrt{\n} \dot{\theta} \|_{L^2} + \| \na \dot{\theta} \|_{L^2} \right) \\
& \le \frac{1}{2} \| \na \dot{\theta} \|_{L^2}^2
+ C \| \sqrt{\n} \dot{\theta} \|_{L^2}^2
+ C \| \na u \|_{L^4}^2 \left( \| \na u \|_{L^4}^4 + \nu^2 \| \div u \|_{L^4}^4 + \| P \div u \|_{L^2}^2 \right) \\
& \quad + C \left( \| \na \dot{u} \|_{L^2}^2 + \nu \| \dot{\div u} \|_{L^2}^2 + \| \sqrt{\n} \dot{\theta} \|_{L^2}^2 \right) \left( \| \na u \|_{L^4}^2 + \nu \| \div u \|_{L^4}^2 + \nu^{-1} \| P \|_{L^4}^2 \right).
\ea\ee
This gives (\ref{fp05}) and completes the proof of Lemma \ref{fpl5}.
\end{proof}

\subsection{Short-time estimates}

\begin{lemma}\la{tpl1}
There exist positive constants $C$, $c_0$, and $\nu_{11}$ depending only on
$\mu$, $E_0$, $M_0$, $\| \n_0 \|_{L^\infty}$, $\| u_0 \|_{H^1}$, and $\| \sqrt{\n_0} \theta_0 \|_{L^2}$ such that for $\tilde{\tau}_\nu = c_0 \nu^{-4}$,
\be\la{tp01}\ba
\sup_{0 \le t \le \tilde{\tau}_\nu} \left( \nu^{-1} A_1^2 + \| \sqrt{\n} \theta \|_{L^2}^2 \right)
+ \int_0^{\tilde{\tau}_\nu} \left( \nu^{-1} \| \sqrt{\n} \dot{u} \|_{L^2}^2 + \| \na \theta \|_{L^2}^2 \right) dt \le C,
\ea\ee
and
\be\la{tp001}\ba
\sup_{0 \le t \le \tilde{\tau}_\nu} A_1^2 + \int_0^{\tilde{\tau}_\nu} \| \sqrt{\n} \dot{u} \|_{L^2}^2 dt \le C + C \nu \| \div u_0 \|_{L^2}^2,
\ea\ee
provided that $\nu \ge \nu_{11}$.
\end{lemma}
\begin{proof}
Define
\be\la{tp11a}\ba
H(t) \triangleq 1 + \nu^{-1} A_1^2 + \| \sqrt{\n} \theta \|_{L^2}^2.
\ea\ee
It follows from (\ref{gn11}), (\ref{gw}), (\ref{pr01}), (\ref{fp01a}), (\ref{fp23}), and H\"older's inequality that
\be\la{tp11}\ba
\| \na u \|_{L^2}^2 + \nu \| \div u \|_{L^2}^2 + \frac{1}{\nu} \| P \|_{L^2}^2
& \le C \nu \| \div u \|_{L^2}^2 + C \| \o \|_{L^2}^2 + \frac{1}{\nu} \| P \|_{L^2}^2 \\
& \le \frac{C}{\nu} \| G \|_{L^2}^2 + \frac{C}{\nu} \| P \|_{L^2}^2 + C A_1^2 \\
& \le C A_1^2 + \frac{C}{\nu} \| \sqrt{\n} \theta \|_{L^2}^2
\le C \nu H(t),
\ea\ee
and
\be\la{tp12}\ba
& \| \na u \|_{L^4} + \nu^{\frac{1}{2}} \| \div u \|_{L^4} + \| P \div u \|_{L^2}^{\frac{1}{2}} + \| P \|_{L^4} \\
& \le C \nu^{\frac{1}{2}} \| \div u \|_{L^4} + C \| \o \|_{L^4} + C \| P \|_{L^4} \\
& \le C \nu^{-\frac{1}{2}} \| G \|_{L^4} + C \| \o \|_{L^2}^{\frac{1}{2}} \| \na \o \|_{L^2}^{\frac{1}{2}} + C \| P \|_{L^2}^{\frac{1}{3}} \| P \|_{L^8}^{\frac{2}{3}} \\
& \le C \nu^{-\frac{1}{2}} \| G \|_{L^2}^{\frac{1}{2}} \| \na G \|_{L^2}^{\frac{1}{2}} + C A_1^{\frac{1}{2}} \| \sqrt{\n} \dot{u} \|_{L^2}^{\frac{1}{2}}
+ C \| \sqrt{\n} \theta \|_{L^2}^{\frac{1}{3}} \| \theta \|_{L^8}^{\frac{2}{3}} \\
& \le C A_1^{\frac{1}{2}} \| \sqrt{\n} \dot{u} \|_{L^2}^{\frac{1}{2}}
+ C \| \sqrt{\n} \theta \|_{L^2}^{\frac{1}{3}} \left( 1 + \| \na \theta \|_{L^2} \right)^{\frac{2}{3}} \\
& \le C \nu^{\frac{1}{4}} H^{\frac{1}{4}} \| \sqrt{\n} \dot{u} \|_{L^2}^{\frac{1}{2}} + C H^{\frac{1}{6}} + C H^{\frac{1}{6}} \| \na \theta \|_{L^2}^{\frac{2}{3}}.
\ea\ee
By (\ref{fp02}), (\ref{tp11}), and (\ref{tp12}), we have
\be\la{tp14}\ba
\frac{d}{dt} A_1^2 + \| \sqrt{\n} \dot{u} \|_{L^2}^2
& \le \frac{C}{\nu^2} \| \na \theta \|_{L^2}^2 + C A_1^2 \| \na u \|_{L^2}^2 + C \| \na u \|_{L^2}^4 \\
& \le C \| \na \theta \|_{L^2}^2 + C \nu^2 H^2.
\ea\ee
On the other hand, using (\ref{fp002}), (\ref{tp11}), (\ref{tp12}), and Young's inequality, we derive
\be\la{tp15}\ba
\frac{d}{dt} \| \sqrt{\n} \theta \|_{L^2}^2 + \| \na \theta \|_{L^2}^2
& \le C \int \theta \left( |\na u|^2 + \nu |\div u|^2 + \nu^{-1} |P|^2 \right) dx \\
& \le C \| \theta \|_{L^4} \left( \| \na u \|_{L^2} \| \na u \|_{L^4} + \nu \| \div u \|_{L^2} \| \div u \|_{L^4} + \nu^{-1} \| P \|_{L^2} \| P \|_{L^4} \right) \\
& \le C \nu^{\frac{1}{2}} H^{\frac{1}{2}} \left( 1 + \| \na \theta \|_{L^2} \right)
\left( \nu^{\frac{1}{4}} H^{\frac{1}{4}} \| \sqrt{\n} \dot{u} \|_{L^2}^{\frac{1}{2}} + H^{\frac{1}{6}} + H^{\frac{1}{6}} \| \na \theta \|_{L^2}^{\frac{2}{3}} \right) \\
& \le \frac{1}{4 \nu} \| \sqrt{\n} \dot{u} \|_{L^2}^2 + \frac{1}{4} \| \na \theta \|_{L^2}^2 + C \nu^4 H^4,
\ea\ee
which yields
\be\la{tp16}\ba
\frac{d}{dt} \| \sqrt{\n} \theta \|_{L^2}^2 + \frac{3}{4} \| \na \theta \|_{L^2}^2
\le \frac{1}{4 \nu} \| \sqrt{\n} \dot{u} \|_{L^2}^2 + C \nu^4 H^4.
\ea\ee
Multiplying (\ref{tp14}) by $\nu^{-1}$ and adding the resulting equation to (\ref{tp16}), we arrive at
\be\la{tp17}\ba
\frac{d}{dt} H(t) + \frac{1}{2 \nu} \| \sqrt{\n} \dot{u} \|_{L^2}^2 + \frac{3}{4} \| \na \theta \|_{L^2}^2
& \le C \nu^4 H^4 + \frac{\mathbf{C}_1}{\nu} \| \na \theta \|_{L^2}^2
\le \frac{1}{4} \| \na \theta \|_{L^2}^2 + C \nu^4 H^4,
\ea\ee
provided that $\nu \ge 4 \mathbf{C}_1 \triangleq \nu_{11}$.
Thus, 
\be\la{tp18}\ba
\frac{d}{dt} H(t) + \frac{1}{2 \nu} \| \sqrt{\n} \dot{u} \|_{L^2}^2 + \frac{1}{2} \| \na \theta \|_{L^2}^2
\le \mathbf{C}_2 \nu^4 H^4.
\ea\ee
A direct calculation yields
\be\la{tp19}\ba
\frac{d}{dt} H(t)^{-3} = -3 H(t)^{-4} \frac{d}{dt} H(t) \ge - 3 \mathbf{C}_2 \nu^4.
\ea\ee
Integrating (\ref{tp19}) over time gives
\be\la{tp110}\ba
H(t)^{-3} \ge H(0)^{-3} -3 C \nu^4 t = \frac{1-3 \mathbf{C}_2 H(0)^3 \nu^4 t}{H(0)^{3}}.
\ea\ee
Using (\ref{tp11a}) and (\ref{a1a2}), we obtain
\be\la{tp111}\ba
1 \le H(0) \le 1 + \frac{e}{\nu} + 2 \| \div u_0 \|_{L^2}^2 + 2 \nu^{-2} \| P_0-\ol{P_0} \|_{L^2}^2 + \frac{\mu}{\nu} \| \o_0 \|_{L^2}^2 + \| \sqrt{\n_0} \theta_0 \|_{L^2}^2
\le \mathbf{C}_3.
\ea\ee
Set
\be\la{tp112}\ba
c_0 \triangleq \left( 6 \mathbf{C}_2 \mathbf{C}_3^3 \right)^{-1}, \quad \tilde{\tau}_\nu \triangleq c_0 \nu^{-4}.
\ea\ee
From (\ref{tp110}), (\ref{tp111}), and (\ref{tp112}), we deduce that for $t \le \tilde{\tau}_\nu$,
\be\la{tp113}\ba
H(t) \le \frac{H(0)}{ \left( 1-3 \mathbf{C}_2 H(0)^3 \nu^4 t \right)^{\frac{1}{3}} }
\le \frac{\mathbf{C}_3}{ \left( 1-3 \mathbf{C}_2 \mathbf{C}_3^3 \nu^4 t \right)^{\frac{1}{3}} }
\le 2^{\frac{1}{3}} \mathbf{C}_3 \le C.
\ea\ee
Integrating (\ref{tp18}) over $(0,\tilde{\tau}_\nu)$ and using (\ref{tp112}) and (\ref{tp113}), we arrive at
\be\la{tp114}\ba
\sup_{0 \le t \le \tilde{\tau}_\nu} \left( \nu^{-1} A_1^2 + \| \sqrt{\n} \theta \|_{L^2}^2 \right)
+ \int_0^{\tilde{\tau}_\nu} \left( \nu^{-1} \| \sqrt{\n} \dot{u} \|_{L^2}^2 + \| \na \theta \|_{L^2}^2 \right) dt \le C,
\ea\ee
which gives (\ref{tp01}).

Finally, integrating (\ref{tp14}) over $(0,\tilde{\tau}_\nu)$ and using (\ref{tp112}) and (\ref{tp113}), we obtain (\ref{tp001}) and complete the proof of Lemma \ref{tpl1}.
\end{proof}

\begin{lemma}\la{tpl2}
There exist positive constants $C$ and $\nu_{12}$ depending only on
$\mu$, $E_0$, $M_0$, $\| \n_0 \|_{L^\infty}$, $\| u_0 \|_{H^1}$, and $\| \sqrt{\n_0} \theta_0 \|_{L^2}$ such that
\be\la{tp02}\ba
& \sup_{0 \le t \le \tau_\nu} t \left( \| \sqrt{\n} \dot{u} \|_{L^2}^2 + \| \na \theta \|_{L^2}^2 \right) \\
& + \int_0^{\tau_\nu} t \left( \| \na \dot{u} \|_{L^2}^2 + \nu \| \dot{\div u} \|_{L^2}^2 + \| \sqrt{\n} \dot{\theta} \|_{L^2}^2 + \| \na^2 \theta \|_{L^2}^2 \right) dt
\le C \nu,
\ea\ee
provided that $\nu \ge \nu_{12}$.
\end{lemma}
\begin{proof}
First, we deduce from (\ref{tp01}), (\ref{tp11}), and (\ref{tp12}) that
\be\la{tp21}\ba
\| \na u \|_{L^2}^2 + \nu \| \div u \|_{L^2}^2 + \frac{1}{\nu} \| P \|_{L^2}^2
\le C \nu,
\ea\ee
and
\be\la{tp22}\ba
\| \na u \|_{L^4}^4 + \nu^2 \| \div u \|_{L^4}^4 + \| P \div u \|_{L^2}^2 + \| P \|_{L^4}^4
\le C + C \nu \| \sqrt{\n} \dot{u} \|_{L^2}^2 + C \| \na \theta \|_{L^2}^{\frac{8}{3}}.
\ea\ee
By (\ref{fp03}), (\ref{tp21}), and (\ref{tp22}), we have
\be\la{tp23}\ba
& \frac{d}{dt} \left( \| \sqrt{\n} \dot{u} \|_{L^2}^2 + 2 \int G \p_i u \cdot \na u^i dx \right)
+ \de_0 \left( \| \na \dot{u} \|_{L^2}^2 + \nu \| \dot{\div u} \|^2_{L^2} \right) \\
& \le \frac{C}{\nu} \| \sqrt{\n} \dot{\theta} \|_{L^2}^2
+ C \| \sqrt{\n} \dot{u} \|_{L^2}^2 \| \na u \|_{L^2}^2
+ C \left( \| \na u \|_{L^4}^4 + \nu \| \div u \|_{L^4}^4 + \| P \div u \|_{L^2}^2 + \| \na u \|_{L^2}^2 \right) \\
& \le \hat{c} \| \sqrt{\n} \dot{\theta} \|_{L^2}^2
+ C \nu \| \sqrt{\n} \dot{u} \|_{L^2}^2 + C \nu + C \| \na \theta \|_{L^2}^{\frac{8}{3}}.
\ea\ee
In addition, in view of (\ref{fp01a}), (\ref{tp22}), and H\"older's inequality, we arrive at
\be\la{tp24}\ba
\int \theta^2 \left( |\na u|^2 + \lam (\div u)^2 \right) dx
& \le C \| \theta \|_{L^4}^2 \left( \| \na u \|_{L^4}^2 + \nu \| \div u \|_{L^4}^2 \right) \\
& \le C \left( 1 + \| \na \theta \|_{L^2}^2 \right)
\left( 1 + \nu^{\frac{1}{2}} \| \sqrt{\n} \dot{u} \|_{L^2} + \| \na \theta \|_{L^2}^{\frac{4}{3}} \right) \\
& \le C \left( 1 + \| \na \theta \|_{L^2}^{\frac{10}{3}} + \nu^{\frac{5}{4}} \| \sqrt{\n} \dot{u} \|_{L^2}^{\frac{5}{2}} \right),
\ea\ee
which together with (\ref{fp04}) yields
\be\la{tp25}\ba
& \frac{d}{dt} \int \left( \frac{1}{2} |\na \theta|^2 - \theta Q \right) dx
+ \frac{1}{2} \int \n |\dot{\theta}|^2 dx \\
& \le \ep \left( \| \na \dot{u} \|_{L^2}^2 + \nu \|\dot{\div u}\|_{L^2}^2 \right)
+ C(\ep) \int \theta^2 \left( |\na u|^2 + \lam (\div u)^2 \right) dx \\
& \quad + C(\ep) \left( \| \na u \|_{L^2}^2 \| \na \theta \|_{L^2}^2 + \| \na u \|_{L^4}^4 + \nu^2 \| \div u \|_{L^4}^4 + \| P \div u \|_{L^2}^2 \right) \\
& \le \ep \left( \| \na \dot{u} \|_{L^2}^2 + \nu \|\dot{\div u}\|_{L^2}^2 \right)
+ C(\ep) \nu^2 \left( 1 + \| \sqrt{\n} \dot{u} \|_{L^2}^2 + \| \na \theta \|_{L^2}^2 \right)^{\frac{5}{3}}.
\ea\ee
Multiplying (\ref{tp23}) by $\frac{1}{4 \hat{c}}$, adding the resulting equation to (\ref{tp25}), and choosing $\ep = \min\{1,\frac{\de_0}{8 \hat{c}}\}$, we obtain
\be\la{tp26}\ba
& \frac{d}{dt} \left( \frac{1}{4 \hat{c}} \| \sqrt{\n} \dot{u} \|_{L^2}^2 + \frac{1}{2 \hat{c}} \int G \p_i u \cdot \na u^i dx
+ \frac{1}{2} \| \na \theta \|_{L^2}^2 - \int \theta Q dx \right) \\
& \quad + \frac{\de_0}{8 \hat{c}} \left( \| \na \dot{u} \|_{L^2}^2 + \nu \| \dot{\div u} \|^2_{L^2} \right) + \frac{1}{4} \| \sqrt{\n} \dot{\theta} \|_{L^2}^2 \\
& \le C \nu^2 \left( 1 + \| \sqrt{\n} \dot{u} \|_{L^2}^2 + \| \na \theta \|_{L^2}^2 \right)^{\frac{5}{3}}.
\ea\ee
By (\ref{fp01a}), (\ref{fp23}), (\ref{fp311}), (\ref{tp21}), (\ref{tp22}), and Young's inequality, we have
\be\la{tp27}\ba
\frac{1}{2 \hat{c}} \left| \int G \p_i u \cdot \na u^i dx \right|
& = \frac{1}{2 \hat{c}} \left| \int \left( G (\div u)^2 + 2G\na u^1 \cdot \na^\bot u^2 \right) dx \right| \\
& \le C \| G \|_{L^2} \| \div u \|_{L^4}^2 + C \| G\|_{\mathcal{BMO}} \|\na u^1 \cdot \na^{\bot} u^2\|_{\mathcal{H}^1} \\
& \le C \nu \| \div u \|_{L^4}^2
+ C \| \na G \|_{L^2} \| \na u \|^2_{L^2} \\
& \le C \nu^{\frac{1}{2}} \| \sqrt{\n} \dot{u} \|_{L^2} + C + C \| \na \theta \|_{L^2}^{\frac{4}{3}} + C \nu \| \sqrt{\n} \dot{u} \|_{L^2} \\
& \le \frac{1}{16 \hat{c}} \| \sqrt{\n} \dot{u} \|_{L^2}^2 + \frac{1}{8} \| \na \theta \|_{L^2}^2 + \hat{C}_1 \nu^2,
\ea\ee
and
\be\la{tp28}\ba
\left| \int \theta Q dx \right|
& \le C \| \theta \|_{L^4} \left( \| \na u \|_{L^2} \| \na u \|_{L^4} + \nu \| \div u \|_{L^2} \| \div u \|_{L^4} \right) \\
& \le C \nu^{\frac{1}{2}} \left( 1 + \| \na \theta \|_{L^2} \right) \left( \nu^{\frac{1}{4}} \| \sqrt{\n} \dot{u} \|_{L^2}^{\frac{1}{2}} +  1 + \| \na \theta \|_{L^2}^{\frac{2}{3}} \right) \\
& \le \frac{1}{16 \hat{c}} \| \sqrt{\n} \dot{u} \|_{L^2}^2 + \frac{1}{8} \| \na \theta \|_{L^2}^2 + \hat{C}_2 \nu^3.
\ea\ee
Set
\be\la{tp29}\ba
f(t) \triangleq 1 + \frac{1}{4 \hat{c}} \| \sqrt{\n} \dot{u} \|_{L^2}^2 + \frac{1}{2 \hat{c}} \int G \p_i u \cdot \na u^i dx
+ \frac{1}{2} \| \na \theta \|_{L^2}^2 - \int \theta Q dx + \hat{C}_1 \nu^2 + \hat{C}_2 \nu^3.
\ea\ee
From (\ref{tp27}), (\ref{tp28}), and (\ref{tp29}), we deduce that
\be\la{tp210}\ba
1 + \frac{1}{8 \hat{c}} \| \sqrt{\n} \dot{u} \|_{L^2}^2 + \frac{1}{4} \| \na \theta \|_{L^2}^2
\le f(t) \le
1 + \frac{1}{2 \hat{c}} \| \sqrt{\n} \dot{u} \|_{L^2}^2 + \| \na \theta \|_{L^2}^2 + 2 \hat{C}_1 \nu^2 + 2 \hat{C}_2 \nu^3,
\ea\ee
which along with (\ref{tp29}) and (\ref{tp26}) gives
\be\la{tp211}\ba
\frac{d}{dt} f(t) + \frac{\de_0}{8 \hat{c}} \left( \| \na \dot{u} \|_{L^2}^2 + \nu \| \dot{\div u} \|^2_{L^2} \right) + \frac{1}{4} \| \sqrt{\n} \dot{\theta} \|_{L^2}^2
\le C \nu^2 f(t)^{\frac{5}{3}}.
\ea\ee
Multiplying (\ref{tp211}) by $t$ yields
\be\la{tp212}\ba
\frac{d}{dt} \left( t f(t) \right) + \frac{\de_0}{8 \hat{c}} t \left( \| \na \dot{u} \|_{L^2}^2 + \nu \| \dot{\div u} \|^2_{L^2} \right)
+ \frac{1}{4} t \| \sqrt{\n} \dot{\theta} \|_{L^2}^2
\le f(t) + C \nu^2 t f(t)^{\frac{5}{3}}.
\ea\ee
Applying Gr\"onwall's inequality to (\ref{tp212}) and using (\ref{tp210}), (\ref{tp01}), and H\"older's inequality, we derive for $t \le \nu^{-8}$,
\be\la{tp213}\ba
t f(t)
& \le \exp \left( C \nu^2 \int_0^t f(s)^{\frac{2}{3}} ds \right) \int_0^t f(s) ds \\
& \le C \nu \exp \left( C \nu^2 t^{\frac{1}{3}} \left( \int_0^t f(s) ds \right)^{\frac{2}{3}} \right) \\
& \le C \nu \exp \left( C \nu^{\frac{8}{3}} t^{\frac{1}{3}} \right)
\le C \nu.
\ea\ee

Define
\be\la{tp213a}\ba
\nu_{12} \triangleq \max\left\{ \nu_{11}, c_0^{-\frac14} \right\},
\ea\ee
with $\nu_{11}$ and $c_0$ as in Lemma~\ref{tpl1}.
When $\nu \ge \nu_{12}$, $\tau_{\nu} = \nu^{-8} \le c_0 \nu^{-4} = \tilde{\tau}_\nu$.

Integrating (\ref{tp212}) over $(0,\tau_\nu)$ and using (\ref{tp01}), (\ref{tp210}), and (\ref{tp213}), we arrive at
\be\la{tp214}\ba
\sup_{0 \le t \le \tau_\nu} t \left( \| \sqrt{\n} \dot{u} \|_{L^2}^2 + \| \na \theta \|_{L^2}^2 \right)
+ \int_0^{\tau_\nu} t \left( \| \na \dot{u} \|_{L^2}^2 + \nu \| \dot{\div u} \|_{L^2}^2 + \| \sqrt{\n} \dot{\theta} \|_{L^2}^2 \right) dt
\le C \nu.
\ea\ee

Finally, by $(\ref{fns})_3$ and (\ref{tp22}), we have
\be\la{tp215}\ba
\|\nabla^2\theta\|_{L^2}^2 \le C \|\Delta\theta\|_{L^2}^2
& \le C \left( \|\n \dot{\theta}\|_{L^2}^2 + \| \na u \|_{L^4}^4 + \nu^2 \| \div u \|_{L^4}^4 + \| P \div u \|_{L^2}^2 \right) \\
& \le C \left( \| \sqrt{\n} \dot{\theta}\|_{L^2}^2 + \nu \| \sqrt{\n} \dot{u} \|_{L^2}^2 + \| \na \theta \|_{L^2}^{\frac{8}{3}} + 1 \right),
\ea\ee
which together with (\ref{tp01}) and (\ref{tp214}) yields
\be\la{tp216}\ba
\int_0^{\tau_\nu} t \| \na^2 \theta \|_{L^2}^2 dt \le C \nu.
\ea\ee
Combining (\ref{tp214}) and (\ref{tp216}), we obtain (\ref{tp02}) and complete the proof of Lemma \ref{tpl2}.
\end{proof}

\begin{lemma}\la{tpl4}
Assume that $T \ge \tau_\nu$, there exists a positive constant $C$ depending only on
$\mu$, $E_0$, $M_0$, $\| \n_0 \|_{L^\infty}$, $\| u_0 \|_{H^1}$, and $\| \sqrt{\n_0} \theta_0 \|_{L^2}$ such that
\be\la{tp04}\ba
\sup_{0<t\le\tau_\nu} t^2 \left( \|\sqrt\n\dot\theta\|_{L^2}^2 + \| \na^2 \theta \|_{L^2}^2 \right)
+\int_0^{\tau_\nu}t^2\|\na\dot\theta\|_{L^2}^2 dt\le C\nu.
\ea\ee
\end{lemma}
\begin{proof}
First, using (\ref{tp01}), (\ref{tp02}), and (\ref{tp22}), we obtain
\be\la{tp41}\ba
& \sup_{0 \le t \le \tau_\nu} t^2 \left( \| \na u \|_{L^4}^4 + \nu^2 \| \div u \|_{L^4}^4 + \| P \div u \|_{L^2}^2 + \| P \|_{L^4}^4 \right) \\
& \le C \tau_\nu^2 \left( 1 + \nu \| \sqrt{\n} \dot{u} \|_{L^2}^2 + \| \na \theta \|_{L^2}^{\frac{8}{3}} \right)
\le C \left( \tau_\nu^2 + \nu^2 \tau_\nu + \nu^{\frac{4}{3}} \tau_\nu^{\frac{2}{3}} \right)
\le C,
\ea\ee
and
\be\la{tp42}\ba
& \int_0^{\tau_\nu} t \left( \| \na u \|_{L^4}^4 + \nu^2 \| \div u \|_{L^4}^4 + \| P \div u \|_{L^2}^2 + \| P \|_{L^4}^4 \right) dt \\
& \le C \int_0^{\tau_\nu} t \left( 1 + \nu \| \sqrt{\n} \dot{u} \|_{L^2}^2 + \| \na \theta \|_{L^2}^{\frac{8}{3}} \right) dt
\le C.
\ea\ee
Multiplying (\ref{fp05}) by $t^2$ and using (\ref{tp41}), we derive
\be\la{tp43}\ba
\frac{d}{dt}\left(t^2\|\sqrt\n\dot\theta\|_{L^2}^2\right)
+t^2\|\na\dot\theta\|_{L^2}^2
& \le Ct\left(\|\sqrt\n\dot\theta\|_{L^2}^2+\|\na\dot u\|_{L^2}^2
+\nu\|\dot{\div u}\|_{L^2}^2\right) \\
& \quad + C t \left( \| \na u \|_{L^4}^4 + \nu^2 \| \div u \|_{L^4}^4 + \| P \div u \|_{L^2}^2 + \| P \|_{L^4}^4 \right).
\ea\ee
Integrating (\ref{tp43}) over $(0,\tau_\nu)$ and applying (\ref{tp02}) and (\ref{tp42}), we obtain
\be\la{tp44}\ba
\sup_{0<t\le\tau_\nu} t^2 \|\sqrt\n\dot\theta\|_{L^2}^2
+ \int_0^{\tau_\nu} t^2 \|\na\dot\theta\|_{L^2}^2 dt \le C \nu.
\ea\ee
Moreover, (\ref{fp51}) and (\ref{tp22}) imply that
\be\la{tp45}\ba
\sup_{0 \le t \le \tau_\nu} t^2 \|\nabla^2\theta\|_{L^2}^2
\le C \sup_{0 \le t \le \tau_\nu} t^2 \left( \| \sqrt{\n} \dot{\theta}\|_{L^2}^2 + \| \na u \|_{L^4}^4 + \nu^2 \| \div u \|_{L^4}^4 + \| P \div u \|_{L^2}^2 \right)
\le C \nu.
\ea\ee
Combining (\ref{tp44}) and (\ref{tp45}), we obtain (\ref{tp04}) and complete the proof of Lemma \ref{tpl4}.
\end{proof}

\subsection{Long-time estimates}

Throughout this subsection, unless stated otherwise, we work on the time interval $[\tau_\nu,T]$.

Set
\be\la{wdn1}\ba
n \triangleq 3 \log(e+\nu^N),
\ea\ee
which, together with (\ref{pr01}), yields
\be\la{wdn2}\ba
\sup_{\tau_\nu \le t \le T} \| \theta \|_{L^\infty}^{\frac{1}{n}} \le e^{\frac{1}{3}}.
\ea\ee

\begin{lemma}\label{ltpl1}
There exist positive constants $C$ and $\Lambda_1$ depending only on
$\mu$, $E_0$, $M_0$, $\| \n_0 \|_{L^\infty}$, $\| u_0 \|_{L^2}$, and $\| \sqrt{\n_0} \theta_0 \|_{L^2}$
such that if
$\nu \ge \Lambda_1 n^2$, then
\begin{equation}\label{ltp01}
\int_{\tau_\nu}^T \left( \|\nabla u\|_{L^2}^2 + \nu \|\div u\|_{L^2}^2 \right) dt \le C,
\end{equation}
and
\begin{equation}\label{ltp01a}
\int_{\tau_\nu}^T \| P \|_{L^2}^2 dt \le C(T+n^2),\quad
\int_{\tau_\nu}^T \int P |\div u| dxdt \le C \left( \frac{T+n^2}{\nu} \right)^{\frac12}.
\end{equation}
Furthermore, for any interval $I\subset[\tau_\nu,T]$ with $|I|\le1$,
\begin{equation}\label{ltp01b}
\int_I \left( \| \sqrt{\n} \theta \|_{L^2} + n^{-2} \| \sqrt{\n} \theta \|_{L^2}^2 \right) dt \le C,
\end{equation}
and for any $t \in [\tau_\nu,T]$,
\be\ba\la{ltp01c}
\| \sqrt{\n} \theta \|_{L^2}^2 \le C \sqrt{n} \left( 1 + \| \na \theta \|_{L^2} \right).
\ea\ee
\end{lemma}
\begin{proof}
First, by (\ref{fp01}), we can choose a constant $K\geq2$ sufficiently large such that
\be\la{ltp11}\ba
\int_{\{\theta\le K\}}\n dx
\ge M_0-\frac1K\int\n\theta dx\ge\frac{M_0}{2}.
\ea\ee
Set
\be\la{ltp12}\ba
z_\alpha \triangleq \left(\theta^{\frac{1-\alpha}{2}}-K^{\frac{1-\alpha}{2}}\right)_+,\quad
b_\alpha(s) \triangleq \frac{(s^{1-\alpha}-K^{1-\alpha})_+}{s},\quad
F_\alpha(s) \triangleq \int_0^s b_\alpha(y)dy.
\ea\ee
Multiplying $(\ref{fns})_3$ by $b_\alpha(\theta)$, integrating by parts
over $\T^2$, and using $(\ref{fns})_1$, we obtain
\be\la{ltp13}\ba
\int_{ \{\theta>K\} } \frac{Q}{\theta^\alpha} dx
+ \frac{4\alpha}{(1-\alpha)^2} \|\na z_\alpha\|_2^2
& = \frac{d}{dt} \int \n F_\alpha(\theta) dx
+ K^{1-\alpha} \int_{ \{\theta>K\} } \left(\frac Q\theta+|\na\log\theta|^2\right) dx \\
& \quad + R \int_{ \{\theta>K\} }\n(\theta^{1-\alpha}-K^{1-\alpha})\div u dx,
\ea\ee
where we have used $b_\alpha(K)=0$ and
$b_\alpha'(s)=-\alpha s^{-1-\alpha}+K^{1-\alpha}s^{-2}$ for $s>K$.

It follows from (\ref{ltp12}) and Young's inequality that
\be\la{ltp14}\ba
R \left| \int_{\{\theta>K\}} \n (\theta^{1-\alpha}-K^{1-\alpha}) \div u dx \right|
& \le 2R \int_{\{\theta>K\}} \n \theta^{\frac{1-\alpha}{2}} z_\alpha |\div u| dx\\
& \le \frac12 \int_{\{\theta>K\}} \frac Q{\theta^\alpha} dx
+ \frac C \nu \int_{\{\theta>K\}} \n \theta z_\alpha^2 dx.
\ea\ee
On the one hand, using (\ref{pr01}), (\ref{wdn2}), and H\"older's inequality, we obtain
\be\la{ltp15}\ba
\|\rho \theta\|_{L^\frac n{n-1}}
\le \|\rho \theta\|_{L^1}^{\frac{n-1}{n}} \|\rho \theta\|_{L^\infty}^{\frac{1}{n}}
\le C.
\ea\ee
On the other hand, since $z_\alpha = 0$ on $\{ \theta \le K\}$, by Lemma \ref{wpl}, we have
\be\la{ltp16}\ba
\| z_\alpha \|_{L^{2n}}^2 \le C n \| z_\alpha \|_{H^1}^2
\le C n \|\na z_\alpha\|_2^2.
\ea\ee
The combination of (\ref{ltp15}) and (\ref{ltp16}) leads to
\be\la{ltp17}\ba
\int_{\{\theta>K\}} \n \theta z_\alpha^2 dx
\le C \|\rho \theta\|_{L^\frac n{n-1}} \|z_\alpha\|_{L^{2n}}^2
\le C n \|\na z_\alpha\|_2^2.
\ea\ee
From (\ref{ltp13}), (\ref{ltp14}), and (\ref{ltp17}), we deduce that
\be\la{ltp18}\ba
\frac{1}{2} \int_{ \{\theta>K\} }\frac{Q}{\theta^\alpha} dx
+ \frac{4\alpha}{(1-\alpha)^2}\|\na z_\alpha\|_2^2
& \le \frac{\Lambda_1 n}{\nu} \|\nabla z_\alpha\|_{L^2}^2
+ \frac{d}{dt}\int\n F_\alpha(\theta) dx \\
& \quad + K^{1-\alpha} \int \left(\frac Q\theta+|\na\log\theta|^2\right) dx.
\ea\ee
Since $\frac1n \le \alpha \le \frac13$, when $\nu \ge \Lambda_1 n^2$, we have
\be\la{ltp19}\ba
\frac{4 \alpha}{(1-\alpha)^2} - \frac{\Lambda_1 n}{\nu} \ge 4 \alpha - \frac{1}{n} \ge 3 \alpha.
\ea\ee
Thus,
\be\la{ltp110}\ba
\frac{1}{2} \int_{ \{\theta>K\} }\frac{Q}{\theta^\alpha} dx
+ 3 \alpha \|\na z_\alpha\|_2^2
\le \frac{d}{dt}\int\n F_\alpha(\theta) dx
+ K^{1-\alpha}\int_{ \{\theta>K\} } \left( \frac Q \theta + |\na\log\theta|^2 \right) dx.
\ea\ee
Integrating (\ref{ltp110}) over $(\tau_\nu,T)$ and using (\ref{fp01}) and $0\le F_\alpha(\theta)\le\theta$, we arrive at
\be\la{ltp120}\ba
\int_{\tau_\nu}^T\left(\int_{\{\theta>K\}}\frac Q{\theta^\alpha}dx
+\alpha\|\na z_\alpha\|_2^2\right)dt\le C.
\ea\ee
Taking $\alpha=\frac1n$ in (\ref{ltp120}) and using (\ref{wdn2}), we obtain
\be\la{ltp121}\ba
\int_{\tau_\nu}^T\int Qdxdt
\le\int_{\tau_\nu}^T\left(K\int_{\{\theta\le K\}}\frac Q\theta dx
+e^{\frac13}\int_{\mathcal H}\frac Q{\theta^{\frac1n}}dx\right)dt\le C,
\ea\ee
which together with (\ref{fp13}) yields
\be\la{ltp122}\ba
\int_{\tau_\nu}^T \left( \|\nabla u\|_{L^2}^2 + \nu \|\div u\|_{L^2}^2 \right) dt \le C.
\ea\ee
Furthermore, using (\ref{wdn2}), (\ref{ltp12}), (\ref{ltp17}), and H\"older's inequality, we derive
\be\la{ltp123}\ba
\| \sqrt{\n} \theta \|_{L^2}^2
\le e^{\frac{1}{3}} \int \n |\theta|^{2-\frac{1}{n}} dx
\le C + C \int \n \theta z_{1/n}^2 dx
\le C + C n \|\na z_{1/n}\|_2^2.
\ea\ee
Combining (\ref{pr01}), (\ref{ltp120}), and (\ref{ltp123}) leads to
\be\la{ltp124}\ba
\int_{\tau_\nu}^T \| P \|_{L^2}^2 dt \le C \int_{\tau_\nu}^T \| \sqrt{\n} \theta \|_{L^2}^2 dt
\le C \left( T + n^2 \right).
\ea\ee
By (\ref{ltp122}), (\ref{ltp124}), and H\"older's inequality, we have
\be\la{ltp125}\ba
\int_{\tau_\nu}^T \int P |\div u| dx dt
\le \left( \int_{\tau_\nu}^T \| P \|_{L^2}^2 dt \right)^{\frac12}
\left( \int_{\tau_\nu}^T \|\div u\|_{L^2}^2 dt \right)^{\frac12}
\le C \nu^{-\frac{1}{2}} \left( T + n^2 \right)^{\frac{1}{2}}.
\ea\ee
For any $I \subset [\tau_\nu,T]$ with $|I| \le 1$, we use (\ref{ltp123}) and (\ref{ltp120}) to obtain
\be\la{ltp126}\ba
\int_{I} n^{-2} \| \sqrt{\n} \theta \|_{L^2}^2 dt
\le C \int_{I} \left( 1 + n^{-1} \|\na z_{1/n}\|_2^2 \right) dt \le C.
\ea\ee
In addition, using (\ref{fp01}), (\ref{ltp16}), and H\"older's inequality, we arrive at
\be\la{ltp217}\ba
\|\sqrt\n\theta\|_2 \le C + C \left( \int \n \theta dx \right)^{\frac13} \|z_{1/3}\|_{12}^2
\le C (1+\|\na z_{1/3}\|_2^2).
\ea\ee
By (\ref{ltp217}) and (\ref{ltp120}) with $\alpha=\frac{1}{3}$, we derive for any $I \subset [\tau_\nu,T]$ with $|I| \le 1$,
\be\la{ltp218}\ba
\int_{I} \| \sqrt{\n} \theta \|_{L^2} dt \le C,
\ea\ee
which together with (\ref{ltp126}) yields (\ref{ltp01b}).

Finally, it follows from (\ref{ltp15}), (\ref{gn11}), and (\ref{fp01a}) that for any $t \in [\tau_\nu,T]$,
\be\la{ltp219}\ba
\| \sqrt{\n} \theta \|_{L^2}^2 \le \| \n \theta \|_{L^{\frac{n}{n-1}}} \| \theta \|_{L^n}
\le C \sqrt{n} \left( 1 + \| \na \theta \|_{L^2} \right).
\ea\ee
This gives (\ref{ltp01c}) and completes the proof of Lemma \ref{ltpl1}.
\end{proof}

In what follows, we set
\be\la{ltjh1}\ba
T_\nu \triangleq \min\{\tau_\nu+1,T\}, \quad S_1(t) \triangleq A_1^2 + \| \sqrt{\n} \theta \|_{L^2}^2, \quad S_2(t) \triangleq A_1^2 + \nu^{-1} \| \sqrt{\n} \theta \|_{L^2}^2,
\ea\ee
and
\be\la{ltjh2}\ba
Y(t) \triangleq A_1^2 + \| \sqrt{\n} \dot{u} \|_{L^2}^2 + \| \na \theta \|_{L^2}^2, \quad g(t) \triangleq A_1^2 + \frac{n}{\nu} \left( 1+\| \sqrt{\n} \theta \|_{L^2}^2 \right).
\ea\ee

\begin{lemma}\la{ltpl2}
There exists positive constants $C$ and $\Lambda_2 \ge \Lambda_1$ depending only on
$\mu$, $E_0$, $M_0$, $\| \n_0 \|_{L^\infty}$, $\| u_0 \|_{L^2}$, and $\| \sqrt{\n_0} \theta_0 \|_{L^2}$ such that if $\nu \ge \Lambda_2 n^3$, then for any $I \subset [\tau_\nu,T]$ with $|I| \le 1$,
\be\ba\la{ltp02a}
\int_{I} \left( g(t) + \sqrt{S_1(t)} \right) dt \le C,
\ea\ee
and
\be\ba\la{ltp02b}
\| \na u \|_{L^4}^4 + \nu^{2} \| \div u \|_{L^4}^4 + \| P \div u \|_{L^2}^{2} + \nu^{-2} \| P \|_{L^4}^4
\le C g(t) Y(t),
\ea\ee
\be\ba\la{ltp02c}
\int \theta^2 \left( |\na u|^2 + \nu |\div u|^2 + \nu^{-1} |P|^2 \right) dx
\le C g(t) Y(t) \log Y(t).
\ea\ee
Moreover, for any $0<\ep \le 1$, there exists a positive constant $C(\ep)$ depending only on
$\ep$, $\mu$, $E_0$, $M_0$, $\| \n_0 \|_{L^\infty}$, $\| u_0 \|_{L^2}$, and $\| \sqrt{\n_0} \theta_0 \|_{L^2}$ such that for any $t \in [\tau_\nu,T]$,
\be\ba\la{ltp02d}
\int \theta \left( |\na u|^2 + \nu |\div u|^2 + \nu^{-1} |P|^2 \right) dx
\le \ep \left( \| \sqrt{\n} \dot{u} \|_{L^2}^2 + \| \na \theta \|_{L^2}^2 \right)
+ C(\ep) S_2^2(t) \log S_2(t).
\ea\ee
\end{lemma}
\begin{proof}
First, (\ref{gw}) and (\ref{a1a2}) imply that
\be\la{ltp21}\ba
A_1^2 \le e + C \nu \| \div u \|_{L^2}^2 + C \| \o \|_{L^2}^2 + \nu^{-1} \| \sqrt{\n} \theta \|_{L^2}^2.
\ea\ee
Using (\ref{ltp01}), (\ref{ltp01b}), (\ref{ltjh1}), (\ref{ltjh2}), and (\ref{ltp21}), we obtain for any $I \subset [\tau_\nu,T]$ with $|I| \le 1$,
\be\la{ltp22}\ba
\int_{I} \left( g(t) + \sqrt{S_1(t)} \right) dt
& \le C + C \int_{I} \left( \| \na u \|_{L^2}^2 + \nu \| \div u \|_{L^2}^2 + \frac{n}{\nu} \| \sqrt{\n} \theta \|_{L^2}^2 + \| \sqrt{\n} \theta \|_{L^2} \right) dt \\
& \le C + \frac{\Lambda_2 n^3}{\nu},
\ea\ee
where $\Lambda_2 \ge \Lambda_1$.
Thus, when $\nu \ge \Lambda_2 n^3$, we have
\be\la{ltp22a}\ba
\int_{I} \left( g(t) + \sqrt{S_1(t)} \right) dt \le C.
\ea\ee
It follows from (\ref{gn11}), (\ref{pr01}), (\ref{fp01a}), (\ref{fp23}), (\ref{wdn2}), and H\"older's inequality that
\be\la{ltp23}\ba
& \| \na u \|_{L^4}^2 + \nu \| \div u \|_{L^4}^2 + \| P \div u \|_{L^2} + \nu^{-1} \| P \|_{L^4}^2 \\
& \le C \nu \| \div u \|_{L^4}^2 + C \| \o \|_{L^4}^2
+ C \nu^{-1} \| \n \theta \|_{L^{\frac{2n}{n-1}}} \| \n \theta \|_{L^{2n}} \\
& \le C \nu^{-1} \| G \|_{L^4}^2 + C \| \o \|_{L^2} \| \na \o \|_{L^2}
+ C \nu^{-1} \| \rho \theta \|_{L^2}^{\frac{n-1}{n}} \| \rho \theta \|_{L^\infty}^{\frac{1}{n}} \| \theta \|_{L^{2n}} \\
& \le C \nu^{-1} \| G \|_{L^2} \| \na G \|_{L^2} + C A_1 \| \sqrt{\n} \dot{u} \|_{L^2}
+ C \nu^{-1} n^{\frac{1}{2}} \left( 1 + \| \sqrt{\n} \theta \|_{L^2} \right) \left( 1 + \| \na \theta \|_{L^2} \right) \\
& \le C A_1 \| \sqrt{\n} \dot{u} \|_{L^2}
+ C \nu^{-1} n^{\frac{1}{2}} \left( 1 + \| \sqrt{\n} \theta \|_{L^2} \right) \left( 1 + \| \na \theta \|_{L^2} \right).
\ea\ee
Thus, we deduce from (\ref{ltjh2}) and (\ref{ltp23}) that
\be\la{ltp24}\ba
& \| \na u \|_{L^4}^4 + \nu^{2} \| \div u \|_{L^4}^4 + \| P \div u \|_{L^2}^{2} + \nu^{-2} \| P \|_{L^4}^4 \\
& \le C A_1^2 \| \sqrt{\n} \dot{u} \|_{L^2}^2
+ C \nu^{-2} n \left( 1 + \| \sqrt{\n} \theta \|_{L^2}^2 \right) \left( 1 + \| \na \theta \|_{L^2}^2 \right)
\le C g(t) Y(t),
\ea\ee
which yields (\ref{ltp02b}).

Moreover, by (\ref{pr01}) and (\ref{a1a2}), we have
\be\la{ltp25}\ba
\| \na u \|_{L^2}^2 + \nu \| \div u \|_{L^2}^2 + \nu^{-1} \| P \|_{L^2}^2
& \le C \nu \| \div u \|_{L^2}^2 + C \| \o \|_{L^2}^2 + \nu^{-1} \| P \|_{L^2}^2 \\
& \le \frac{C}{\nu} \| G \|_{L^2}^2 + C \nu^{-1} \| P \|_{L^2}^2 + C A_1^2 \\
& \le C A_1^2 + C \nu^{-1} \| \sqrt{\n} \theta \|_{L^2}^2.
\ea\ee
Using (\ref{ltp23}), (\ref{ltp25}), and H\"older's inequality, we obtain for any $2 \le s < \infty$,
\be\la{ltp26}\ba
& \| \na u \|_{L^{\frac{2s}{s-1}}}^2 + \nu \| \div u \|_{L^{\frac{2s}{s-1}}}^2 + \nu^{-1} \| P \|_{L^{\frac{2s}{s-1}}}^2 \\
& \le \left( \| \na u \|_{L^2}^2 + \nu \| \div u \|_{L^2}^2 + \nu^{-1} \| P \|_{L^2}^2 \right)^{\frac{s-2}{s}}
\left( \| \na u \|_{L^4}^2 + \nu \| \div u \|_{L^4}^2 + \nu^{-1} \| P \|_{L^4}^2 \right)^{\frac{2}{s}} \\
& \le C \left( A_1^2 + \nu^{-1} \| \sqrt{\n} \theta \|_{L^2}^2 \right) Y^{\frac{2}{s}}(t).
\ea\ee
In view of (\ref{fp01a}), (\ref{ltp26}), and H\"older's inequality, we derive for any $2 \le s < \infty$,
\be\ba\la{ltp27}
& \int \theta^2 \left( |\na u|^2 + \nu |\div u|^2 + \nu^{-1} |P|^2 \right) dx \\
& \le C \| \theta \|_{L^{2s}}^2 \left( \| \na u \|_{L^{\frac{2s}{s-1}}}^2 + \nu \| \div u \|_{L^{\frac{2s}{s-1}}}^2 + \nu^{-1} \| P \|_{L^{\frac{2s}{s-1}}}^2 \right) \\
& \le C s \left( 1 + \| \na \theta \|_{L^2}^2 \right)
\left( A_1^2 + \nu^{-1} \| \sqrt{\n} \theta \|_{L^2}^2 \right) Y^{\frac{2}{s}}(t)
\ea\ee
Choosing $s=2\log(e+Y(t)) \ge 2$ in (\ref{ltp27}) and using (\ref{ltjh2}), we arrive at
\be\ba\la{ltp28}
\int \theta^2 \left( |\na u|^2 + \nu |\div u|^2 + \nu^{-1} |P|^2 \right) dx
& \le C \left( 1 + \| \na \theta \|_{L^2}^2 \right)
\left( A_1^2 + \nu^{-1} \| \sqrt{\n} \theta \|_{L^2}^2 \right) \log Y(t) \\
& \le C g(t) Y(t) \log Y(t),
\ea\ee
which gives (\ref{ltp02c}).

Finally, noting that for $s>0$ and $r \in \mathbb{R}$,
\be\la{ltp29}\ba
s r \le e^r + s \log s - s, \quad s > 0, \ r \in \mathbb{R},
\ea\ee
we deduce from (\ref{ltp25}), (\ref{ltp28}), and Young's inequality that for any $0 < \ep \le 1$,
\be\ba\la{ltp210}
& \int \theta \left( |\na u|^2 + \nu |\div u|^2 + \nu^{-1} |P|^2 \right) dx \\
& \le \left( \int \theta^2 \left( |\na u|^2 + \nu |\div u|^2 + \nu^{-1} |P|^2 \right) dx \right)^{\frac{1}{2}}
\left( \int \left( |\na u|^2 + \nu |\div u|^2 + \nu^{-1} |P|^2 \right) dx \right)^{\frac{1}{2}} \\
& \le C \sqrt{\log Y(t)} \left( 1 + \| \na \theta \|_{L^2} \right)
\left( A_1^2 + \nu^{-1} \| \sqrt{\n} \theta \|_{L^2}^2 \right) \\
& \le \frac{\ep}{2} \| \na \theta \|_{L^2}^2
+ C(\ep) S_2^2(t) \log Y(t) \\
& \le \frac{\ep}{2} \| \na \theta \|_{L^2}^2 + \frac{\ep}{2} Y(t)
+ C(\ep) S_2^2(t) \log S_2(t) \\
& \le \ep \left( \| \sqrt{\n} \dot{u} \|_{L^2}^2 + \| \na \theta \|_{L^2}^2 \right)
+ C(\ep) S_2^2(t) \log S_2(t),
\ea\ee
This gives (\ref{ltp02d}) and completes the proof of Lemma \ref{ltpl2}.
\end{proof}

\begin{lemma}\label{ltpl3}
Under the assumption of Lemma \ref{ltpl2}, there exist positive constants $C$ and $N_1>1$ depending only on
$\mu$, $E_0$, $M_0$, $\| \n_0 \|_{L^\infty}$, $\| u_0 \|_{H^1}$, and $\| \sqrt{\n_0} \theta_0 \|_{L^2}$
such that
\be\la{ltp03a}\ba
\sup_{ \tau_\nu \le t \le T_\nu } \left( A_1^2 + \| \sqrt{\n} \theta \|_{L^2}^2 \right)
+ \int_{\tau_\nu}^{T_\nu} \left( \| \sqrt{\n} \dot{u} \|_{L^2}^2 + \| \na \theta \|_{L^2}^2 \right) dt
\le C \nu^{N_1},
\ea\ee
and
\be\la{ltp03b}\ba
\sup_{ \tau_\nu \le t \le T_\nu } \left( A_1^2 + \frac{1}{\nu} \| \sqrt{\n} \theta \|_{L^2}^2 \right)
+ \int_{\tau_\nu}^{T_\nu} \left( \| \sqrt{\n} \dot{u} \|_{L^2}^2 + \frac{1}{\nu} \| \na \theta \|_{L^2}^2 \right) dt \le C \nu.
\ea\ee
Moreover, for any $\delta>0$, there exist a positive constant $C_\de$ depending only on
$\de$, $\mu$, $E_0$, $M_0$, $\| \n_0 \|_{L^\infty}$, $\| u_0 \|_{H^1}$, and $\| \sqrt{\n_0} \theta_0 \|_{L^2}$
such that
\be\la{ltp03c}\ba
\sup_{\tau_\nu+\delta\le t\le T} \left( A_1^2 + \| \sqrt{\n} \theta \|_{L^2}^2 \right)
+ \sup_{\substack{I\subset[\tau_\nu+\delta,T]\\|I|\le1}} \int_{I} \left( \| \sqrt{\n} \dot{u} \|_{L^2}^2 + \| \na \theta \|_{L^2}^2 \right) dt
\le C_{\delta}.
\ea\ee
\end{lemma}

\begin{proof}
First, using (\ref{fp02}), (\ref{ltp01c}), (\ref{ltjh2}), (\ref{ltp25}), and Young's inequality, we derive
\be\la{ltp31}\ba
\frac{d}{dt} A_1^2 + \| \sqrt{\n} \dot{u} \|_{L^2}^2
& \le \frac{C}{\nu^2} \| \na \theta \|_{L^2}^2 + C A_1^2 \| \na u \|_{L^2}^2 + C \| \na u \|_{L^2}^4 \\
& \le \frac{C}{\nu^2} \| \na \theta \|_{L^2}^2 + C A_1^2 g(t) + \frac{C n}{\nu^2} \left( 1+ \| \na \theta \|_{L^2}^2 \right) \\
& \le \frac{\tilde{C}_1}{\nu} \| \na \theta \|_{L^2}^2 + C A_1^2(t) g(t),
\ea\ee
which yields
\be\la{ltp32}\ba
\frac{d}{dt} A_1^2 + \| \sqrt{\n} \dot{u} \|_{L^2}^2
\le \frac{\tilde{C}_1}{\nu} \| \na \theta \|_{L^2}^2 + C A_1^2(t) g(t).
\ea\ee
Moreover, (\ref{fp002}) and (\ref{ltp02d}) imply that
\be\la{ltp33}\ba
\frac{d}{dt} \| \sqrt{\n} \theta \|_{L^2}^2 + 2 \| \na \theta \|_{L^2}^2
& \le C \int \theta \left( |\na u|^2 + \nu |\div u|^2 + \nu^{-1} |P|^2 \right) dx \\
& \le \frac{1}{4} \left( \| \sqrt{\n} \dot{u} \|_{L^2}^2 + \| \na \theta \|_{L^2}^2 \right)
+ C S_2^2(t) \log(e+S_2(t)),
\ea\ee
which gives
\be\la{ltp34}\ba
\frac{d}{dt} \| \sqrt{\n} \theta \|_{L^2}^2 + \| \na \theta \|_{L^2}^2
\le \frac{1}{4} \| \sqrt{\n} \dot{u} \|_{L^2}^2 + C S_2^2(t) \log(e+S_2(t)).
\ea\ee
Adding (\ref{ltp32}) and (\ref{ltp34}) and using (\ref{ltjh1}) and (\ref{ltjh2}), we obtain for $\nu \ge 2 \tilde{C}_1$,
\be\la{ltp35}\ba
\frac{d}{dt} S_1(t) + \frac{1}{2} \left( \| \sqrt{\n} \dot{u} \|_{L^2}^2 + \| \na \theta \|_{L^2}^2 \right)
& \le C A_1^2(t) g(t) + C S_2^2(t) \log(e+S_2(t)) \\
& \le C g(t) S_1(t) \log S_1(t).
\ea\ee
Dividing (\ref{ltp35}) by $S_1(t)$ gives
\be\la{ltp36}\ba
\frac{d}{dt} \log S_1(t) \le C g(t) \log S_1(t).
\ea\ee
Applying Gr\"onwall's inequality to (\ref{ltp36}) over $[\tau_\nu,T_\nu]$ and using (\ref{ltp02a}), we obtain
\be\la{ltp37}\ba
\sup_{ \tau_\nu \le t \le T_\nu } \log S_1(t) \le C \log S_1(\tau_\nu) \le C \log (e+\nu),
\ea\ee
which along with (\ref{ltp35}) yields
\be\la{ltp38}\ba
\frac{d}{dt} S_1(t) + \frac{1}{2} \left( \| \sqrt{\n} \dot{u} \|_{L^2}^2 + \| \na \theta \|_{L^2}^2 \right)
\le C \log (e+\nu) g(t) S_1(t).
\ea\ee
Integrating (\ref{ltp38}) over $[\tau_\nu,T_\nu]$ and using (\ref{ltp02a}) and (\ref{ltp37}), we arrive at
\be\la{ltp39}\ba
\sup_{ \tau_\nu \le t \le T_\nu } \left( A_1^2 + \| \sqrt{\n} \theta \|_{L^2}^2 \right)
+ \int_{\tau_\nu}^{T_\nu} \left( \| \sqrt{\n} \dot{u} \|_{L^2}^2 + \| \na \theta \|_{L^2}^2 \right) dt \le C \nu^{N_1},
\ea\ee
which implies (\ref{ltp03a}).
Here $N_1 > 1$ is a constant depending only on
$\mu$, $E_0$, $M_0$, $\| \n_0 \|_{L^\infty}$, $\| u_0 \|_{H^1}$, and $\| \sqrt{\n_0} \theta_0 \|_{L^2}$.

On the other hand, from (\ref{ltp02a}), we conclude that for any $I \subset [\tau_\nu,T]$ with $|I| \le 1$,
\be\ba\la{ltp310}
\int_{I} \sqrt{S_1(t)} dt \le C.
\ea\ee
Fix $t \in [\tau_\nu+\de,T]$ and put $h = \min\{1,\frac{\de}{2}\}$.
By (\ref{ltp310}), there exists $s \in [t-h,t]$ such that
\be\la{ltp311}\ba
S_1(s) \le h^{-2} \left( \int_{t-h}^t \sqrt{S_1(r)} dr \right)^2 \le C_\de,
\ea\ee
which along with (\ref{ltp02a}) and (\ref{ltp36}) yields
\be\la{ltp311a}\ba
\log S_1(t) \le C \log S_1(s) \le C_\de.
\ea\ee
Thus, integrating (\ref{ltp35}) on each interval $I \subset [\tau_\nu+\de,T]$ with $|I| \le 1$, we obtain
\be\la{ltp312}\ba
\sup_{\tau_\nu+\delta\le t\le T} \left( A_1^2 + \| \sqrt{\n} \theta \|_{L^2}^2 \right)
+ \sup_{\substack{I\subset[\tau_\nu+\delta,T]\\|I|\le1}} \int_{I} \left( \| \sqrt{\n} \dot{u} \|_{L^2}^2 + \| \na \theta \|_{L^2}^2 \right) dt
\le C_{\delta},
\ea\ee
which gives (\ref{ltp03c}).

It remains to prove (\ref{ltp03b}).
Multiplying (\ref{ltp34}) by $\frac{2 \tilde{C}_1}{\nu}$ and using (\ref{ltjh1}) and (\ref{ltp37}), we obtain for any $t \in [\tau_\nu,T_\nu]$,
\be\la{ltp313}\ba
\frac{d}{dt} \left( \frac{2 \tilde{C}_1}{\nu} \| \sqrt{\n} \theta \|_{L^2}^2 \right) + \frac{2 \tilde{C}_1}{\nu} \| \na \theta \|_{L^2}^2
& \le \frac{\tilde{C}_1}{2\nu} \| \sqrt{\n} \dot{u} \|_{L^2}^2 + \frac{C}{\nu} \log(e+\nu) S_2^2(t) \\
& \le \frac{\tilde{C}_1}{2\nu} \| \sqrt{\n} \dot{u} \|_{L^2}^2 + C S_2^2(t).
\ea\ee
Adding (\ref{ltp313}) to (\ref{ltp32}) and using (\ref{ltjh1}) and (\ref{ltjh2}), we arrive at
\be\la{ltp314}\ba
& \frac{d}{dt} \left( A_1^2 + \frac{2 \tilde{C}_1}{\nu} \| \sqrt{\n} \theta \|_{L^2}^2 \right)
+ \frac{1}{2} \| \sqrt{\n} \dot{u} \|_{L^2}^2 + \frac{\tilde{C}_1}{\nu} \| \na \theta \|_{L^2}^2 \\
& \le C A_1^2 g(t) + C S_2^2(t)
\le C g(t) \left( A_1^2 + \frac{2 \tilde{C}_1}{\nu} \| \sqrt{\n} \theta \|_{L^2}^2 \right),
\ea\ee
provided that $\nu \ge 2 \tilde{C}_1$.

Applying Gr\"onwall's inequality to (\ref{ltp314}) and using (\ref{ltp02a}) and (\ref{tp01}), we derive
\be\la{ltp315}\ba
\sup_{ \tau_\nu \le t \le T_\nu } \left( A_1^2 + \frac{1}{\nu} \| \sqrt{\n} \theta \|_{L^2}^2 \right)
+ \int_{\tau_\nu}^{T_\nu} \left( \| \sqrt{\n} \dot{u} \|_{L^2}^2 + \frac{1}{\nu} \| \na \theta \|_{L^2}^2 \right) dt \le C \nu,
\ea\ee
which yields (\ref{ltp03b}) and finishes the proof of Lemma \ref{ltpl3}.
\end{proof}

\begin{lemma}\label{ltpl4}
Under the assumption of Lemma \ref{ltpl2}, there exist constants $C>0$ and $N_2>1$ depending only on
$\mu$, $E_0$, $M_0$, $\| \n_0 \|_{L^\infty}$, $\| u_0 \|_{H^1}$, and $\| \sqrt{\n_0} \theta_0 \|_{L^2}$
such that
\be\la{ltp04a}\ba
\sup_{\tau_\nu \le t \le T_\nu } \left( \| \sqrt{\n} \dot{u} \|_{L^2}^2 + \| \na \theta \|_{L^2}^2 \right)
+ \int_{\tau_\nu}^{T_\nu} \left( \| \na \dot{u} \|_{L^2}^2 + \nu \| \dot{\div u} \|_{L^2}^2 + \| \sqrt{\n} \dot{\theta} \|_{L^2}^2 \right) dt
\le C \nu^{N_2}.
\ea\ee
Moreover, for any $\delta>0$, there exist a positive constant $C_\de$ depending only on
$\de$, $\mu$, $E_0$, $M_0$, $\| \n_0 \|_{L^\infty}$, $\| u_0 \|_{H^1}$, and $\| \sqrt{\n_0} \theta_0 \|_{L^2}$
such that
\be\la{ltp04b}\ba
\sup_{\tau_\nu+\delta\le t\le T} \left( \| \sqrt{\n} \dot{u} \|_{L^2}^2 + \| \na \theta \|_{L^2}^2 \right)
+ \sup_{\substack{I\subset[\tau_\nu+\delta,T]\\|I|\le1}} \int_{I} \left( \| \na \dot{u} \|_{L^2}^2 + \nu \| \dot{\div u} \|_{L^2}^2 + \| \sqrt{\n} \dot{\theta} \|_{L^2}^2 \right) dt
\le C_{\delta}.
\ea\ee
\end{lemma}

\begin{proof}
First, it follows from (\ref{fp03}), (\ref{ltjh2}), (\ref{ltp02b}), and (\ref{ltp25}) that
\be\la{ltp41}\ba
& \frac{d}{dt} \left( \| \sqrt{\n} \dot{u} \|_{L^2}^2 + 2 \int G \p_i u \cdot \na u^i dx \right)
+ \de_0 \left( \| \na \dot{u} \|_{L^2}^2 + \nu \| \dot{\div u} \|^2_{L^2} \right) \\
& \le \frac{C}{\nu} \| \sqrt{\n} \dot{\theta} \|_{L^2}^2
+ C \| \sqrt{\n} \dot{u} \|_{L^2}^2 \| \na u \|_{L^2}^2
+ C \left( \| \na u \|_{L^4}^4 + \nu \| \div u \|_{L^4}^4 + \| P \div u \|_{L^2}^2 + \| \na u \|_{L^2}^2 \right) \\
& \le \tilde{c} \| \sqrt{\n} \dot{\theta} \|_{L^2}^2
+ C g(t) Y(t).
\ea\ee
Furthermore, by (\ref{fp04}), (\ref{ltjh2}), (\ref{ltp02b}), (\ref{ltp02c}), and (\ref{ltp25}), we have
\be\la{ltp42}\ba
& \frac{d}{dt} \int \left( \frac{1}{2} |\na \theta|^2 - \theta Q \right) dx
+ \frac{1}{2} \| \sqrt{\n} \dot{\theta} \|_{L^2}^2 dx \\
& \le \ep \left( \| \na \dot{u} \|_{L^2}^2 + \nu \|\dot{\div u}\|_{L^2}^2 \right)
+ C(\ep) \int \theta^2 \left( |\na u|^2 + \lam (\div u)^2 \right) dx \\
& \quad + C(\ep) \left( \| \na u \|_{L^2}^2 \| \na \theta \|_{L^2}^2 + \| \na u \|_{L^4}^4 + \nu^2 \| \div u \|_{L^4}^4 + \| P \div u \|_{L^2}^2 \right) \\
& \le \ep \left( \| \na \dot{u} \|_{L^2}^2 + \nu \|\dot{\div u}\|_{L^2}^2 \right)
+ C(\ep) g(t) Y(t) \log Y(t).
\ea\ee
Multiplying (\ref{ltp41}) by $\frac{1}{4 \tilde{c}}$, adding the resulting equation to (\ref{ltp42}), and choosing $\ep = \min\{1,\frac{\de_0}{8\tilde{c}}\}$, we arrive at
\be\la{ltp43}\ba
& \frac{d}{dt} \left( \frac{1}{4 \tilde{c}} \| \sqrt{\n} \dot{u} \|_{L^2}^2 + \frac{1}{2 \tilde{c}} \int G \p_i u \cdot \na u^i dx
+ \frac{1}{2} \| \na \theta \|_{L^2}^2 - \int \theta Q dx \right) \\
& \quad + \frac{\de_0}{8 \tilde{c}} \left( \| \na \dot{u} \|_{L^2}^2 + \nu \| \dot{\div u} \|^2_{L^2} \right) + \frac{1}{4} \| \sqrt{\n} \dot{\theta} \|_{L^2}^2 \\
& \le C g(t) Y(t) \log Y(t).
\ea\ee
Using (\ref{pr01}), (\ref{fp23}) (\ref{fp311}), (\ref{ltp02d}), (\ref{ltp23}), (\ref{ltp25}), and Young's inequality, we derive
\be\la{ltp44}\ba
\frac{1}{2 \tilde{c}} \left| \int G \p_i u \cdot \na u^i dx \right|
& = \frac{1}{2 \tilde{c}} \left| \int \left( G (\div u)^2 + 2G\na u^1 \cdot \na^\bot u^2 \right) dx \right| \\
& \le C \| G \|_{L^2} \| \div u \|_{L^4}^2 + C \| G\|_{\mathcal{BMO}} \|\na u^1 \cdot \na^{\bot} u^2\|_{\mathcal{H}^1} \\
& \le C A_1 \nu \| \div u \|_{L^4}^2
+ C \| \na G \|_{L^2} \| \na u \|^2_{L^2} \\
& \le C A_1 \left( A_1 \| \sqrt{\n} \dot{u} \|_{L^2}
+ \nu^{-1} n^{\frac{1}{2}} \left( 1 + \| \sqrt{\n} \theta \|_{L^2} \right) \left( 1 + \| \na \theta \|_{L^2} \right) \right) \\
& \quad + C \| \sqrt{\n} \dot{u} \|_{L^2} \left( A_1^2 + \nu^{-1} \| \sqrt{\n} \theta \|_{L^2}^2 \right) \\
& \le \frac{1}{16 \tilde{c}} \| \sqrt{\n} \dot{u} \|_{L^2}^2 + \frac{1}{8} \| \na \theta \|_{L^2}^2 + C A_1^4 + C \nu^{-2} \| \sqrt{\n} \theta \|_{L^2}^4,
\ea\ee
and
\be\la{ltp45}\ba
\left| \int \theta Q dx \right|
& \le C \left| \int \theta \left( |\na u|^2 + \lam (\div u)^2 \right) dx \right| \\
& \le \frac{1}{16 \tilde{c}} \| \sqrt{\n} \dot{u} \|_{L^2}^2 + \frac{1}{8} \| \na \theta \|_{L^2}^2
+ C S_2^2(t) \log(e+S_2(t)).
\ea\ee
Thus,
\be\la{ltp46}\ba
\frac{1}{2 \tilde{c}} \left| \int G \p_i u \cdot \na u^i dx \right|
+ \left| \int \theta Q dx \right|
\le \frac{1}{8 \tilde{c}} \| \sqrt{\n} \dot{u} \|_{L^2}^2 + \frac{1}{4} \| \na \theta \|_{L^2}^2
+ \tilde{C}_2 S_2^2(t) \log(e+S_2(t)).
\ea\ee
In addition, from (\ref{ltjh1}) and (\ref{ltp32}), we deduce that
\be\la{ltp47}\ba
\frac{d}{dt} A_1^2 \le C \| \na \theta \|_{L^2}^2 + C A_1^2(t) g(t)
\le C \| \na \theta \|_{L^2}^2 + C g(t) S_2(t).
\ea\ee
Multiplying (\ref{ltp34}) by $\nu^{-1}$ and using (\ref{ltjh1}) and (\ref{ltp03b}), we arrive at
\be\la{ltp48}\ba
\frac{d}{dt} \left( \frac{1}{\nu} \| \sqrt{\n} \theta \|_{L^2}^2 \right)
& \le C \| \sqrt{\n} \dot{u} \|_{L^2}^2 + \frac{C}{\nu} S_2^2(t) \log(e+S_2(t)) \\
& \le C \| \sqrt{\n} \dot{u} \|_{L^2}^2 + C S_2(t) \log(e+S_2(t)).
\ea\ee
Adding (\ref{ltp47}) to (\ref{ltp48}) leads to
\be\la{ltp49}\ba
\frac{d}{dt} S_2(t) \le C \left( \| \na \theta \|_{L^2}^2 + \| \sqrt{\n} \dot{u} \|_{L^2}^2 \right) + C g(t) S_2(t) + C S_2(t) \log(e+S_2(t)),
\ea\ee
which yields
\be\la{ltp410}\ba
\frac{d}{dt} \left( S_2^2(t) \log(e+S_2(t)) \right)
& \le C S_2(t) \left( \| \na \theta \|_{L^2}^2 + \| \sqrt{\n} \dot{u} \|_{L^2}^2 \right) \log(e+S_2(t)) \\
& \quad + C g(t) S_2^2(t) \log(e+S_2(t)) + C S_2^2(t) \log^2(e+S_2(t)).
\ea\ee
Define
\be\la{ltp411}\ba
Z(t) \triangleq e + \frac{1}{4 \tilde{c}} \| \sqrt{\n} \dot{u} \|_{L^2}^2 + \frac{1}{2 \tilde{c}} \int G \p_i u \cdot \na u^i dx
+ \frac{1}{2} \| \na \theta \|_{L^2}^2 - \int \theta Q dx + 2 \tilde{C}_2 S_2^2(t) \log(e+S_2(t)).
\ea\ee
By (\ref{ltp46}) and (\ref{ltp411}), we have
\be\la{ltp412}\ba
Z(t) \ge e + \frac{1}{8 \tilde{c}} \| \sqrt{\n} \dot{u} \|_{L^2}^2
+ \frac{1}{4} \| \na \theta \|_{L^2}^2 + \tilde{C}_2 S_2^2(t) \log(e+S_2(t)),
\ea\ee
and
\be\la{ltp413}\ba
Z(t) \le e + \frac{1}{2 \tilde{c}} \| \sqrt{\n} \dot{u} \|_{L^2}^2
+ \| \na \theta \|_{L^2}^2 + 3 \tilde{C}_2 S_2^2(t) \log(e+S_2(t)).
\ea\ee
Multiplying (\ref{ltp410}) by $2 \tilde{C}_2$, adding the resulting equation to (\ref{ltp43}), and using (\ref{ltp412}) and (\ref{ltjh2}), we derive
\be\la{ltp414}\ba
& \frac{d}{dt} Z(t) + \frac{\de_0}{8 \tilde{c}} \left( \| \na \dot{u} \|_{L^2}^2 + \nu \| \dot{\div u} \|^2_{L^2} \right) + \frac{1}{4} \| \sqrt{\n} \dot{\theta} \|_{L^2}^2 \\
& \le C g(t) Z(t) \log Z(t) + C S_2(t) Z(t) \log(e+S_2(t)) \\
& \quad + C g(t) S_2^2(t) \log(e+S_2(t)) + C S_2^2(t) \log^2(e+S_2(t)) \\
& \le C g(t) Z(t) \log Z(t).
\ea\ee
Dividing (\ref{ltp414}) by $Z(t)$ gives
\be\la{ltp415}\ba
\frac{d}{dt} \log Z(t) \le C g(t) \log Z(t).
\ea\ee
Applying Gr\"onwall's inequality to (\ref{ltp415}) and using (\ref{tp01}), (\ref{tp02}), and (\ref{ltp02a}), we arrive at
\be\la{ltp416}\ba
\sup_{ \tau_\nu \le t \le T_\nu} \log Z(t) \le C \log Z(\tau_\nu) \le C \log(e+\nu)
\ea\ee
Putting (\ref{ltp416}) into (\ref{ltp414}), we obtain for any $t \in [\tau_\nu,T_\nu]$,
\be\la{ltp417}\ba
\frac{d}{dt} Z(t) + \frac{\de_0}{8 \tilde{c}} \left( \| \na \dot{u} \|_{L^2}^2 + \nu \| \dot{\div u} \|^2_{L^2} \right) + \frac{1}{4} \| \sqrt{\n} \dot{\theta} \|_{L^2}^2
\le C \log(e+\nu) g(t) Z(t),
\ea\ee
which together with Gr\"onwall's inequality and (\ref{ltp02a}) shows that
\be\la{ltp418}\ba
\sup_{\tau_\nu \le t \le T_\nu } \left( \| \sqrt{\n} \dot{u} \|_{L^2}^2 + \| \na \theta \|_{L^2}^2 \right)
+ \int_{\tau_\nu}^{T_\nu} \left( \| \na \dot{u} \|_{L^2}^2 + \nu \| \dot{\div u} \|_{L^2}^2 + \| \sqrt{\n} \dot{\theta} \|_{L^2}^2 \right) dt
\le C \nu^{N_2}.
\ea\ee
Moreover, it follows from (\ref{ltp03c}) that for any $\de>0$,
\be\ba\la{ltp419}
\sup_{\substack{I\subset[\tau_\nu+\delta,T]\\|I|\le1}} \int_{I} \left( \| \sqrt{\n} \dot{u} \|_{L^2}^2 + \| \na \theta \|_{L^2}^2 \right) dt
\le C_{\delta}
\ea\ee
For $t \in [\tau_\nu+\de,T]$ set $h = \min\{1,\frac{\de}{2}\}$.
From (\ref{ltp419}), we deduce that there exists $s \in [t-h,t]$ such that
\be\la{ltp420}\ba
\| \sqrt{\n(s)} \dot{u}(s) \|_{L^2}^2 + \| \na \theta(s) \|_{L^2}^2 \le C_\de h^{-1},
\ea\ee
which together with (\ref{ltp03c}) and (\ref{ltp413}) yields
\be\la{ltp420a}\ba
Z(s) \le C_\de.
\ea\ee
By (\ref{ltp02a}), (\ref{ltp415}), and (\ref{ltp420a}), we have
\be\la{ltp420b}\ba
\log Z(t) \le C Z(s) \le C_\de.
\ea\ee
Integrating (\ref{ltp414}) and using (\ref{ltp412}) and (\ref{ltp420b}), we arrive at
\be\la{ltp421}\ba
\sup_{\tau_\nu+\delta\le t\le T} \left( \| \sqrt{\n} \dot{u} \|_{L^2}^2 + \| \na \theta \|_{L^2}^2 \right)
+ \sup_{\substack{I\subset[\tau_\nu+\delta,T]\\|I|\le1}} \int_{I} \left( \| \na \dot{u} \|_{L^2}^2 + \nu \| \dot{\div u} \|_{L^2}^2 + \| \sqrt{\n} \dot{\theta} \|_{L^2}^2 \right) dt
\le C_{\delta},
\ea\ee
which yields (\ref{ltp04b}) and completes the proof of Lemma \ref{ltpl4}.
\end{proof}

\begin{lemma}\label{ltpl5}
There exist constants $\nu_{14}>0$ and $N>1$ depending only on
$\mu$, $E_0$, $M_0$, $\| \n_0 \|_{L^\infty}$, $\| u_0 \|_{H^1}$, and $\| \sqrt{\n_0} \theta_0 \|_{L^2}$
such that
\be\la{ltp05a}\ba
\sup_{\tau_\nu\le t \le T} \| \theta \|_{L^\infty} \le \frac{1}{2} \nu^{N},
\ea\ee
provided that $\nu \ge \nu_{14}$.

Moreover, for any $\delta>0$, there exist a positive constant $C_\de$ depending only on
$\de$, $\mu$, $E_0$, $M_0$, $\| \n_0 \|_{L^\infty}$, $\| u_0 \|_{H^1}$, and $\| \sqrt{\n_0} \theta_0 \|_{L^2}$
such that
\be\la{ltp05b}\ba
& \sup_{\tau_\nu+\delta\le t\le T} \left( \| \theta \|_{H^2}^2 + \| \sqrt{\n} \dot{\theta} \|_{L^2}^2 \right)
\le C_{\delta}.
\ea\ee
\end{lemma}
\begin{proof}
First, recall from (\ref{fp05}) and (\ref{fp51}), we have
\be\la{ltp51}\ba
\frac{d}{dt} \| \sqrt{\n} \dot{\theta} \|_{L^2}^2 + \| \na \dot{\theta} \|_{L^2}^2
& \le C \| \sqrt{\n} \dot{\theta} \|_{L^2}^2
+ C \| \na u \|_{L^4}^2 \left( \| \na u \|_{L^4}^4 + \nu^2 \| \div u \|_{L^4}^4 + \| P \div u \|_{L^2}^2 \right) \\
& \quad + C \left( \| \na \dot{u} \|_{L^2}^2 + \nu \| \dot{\div u} \|_{L^2}^2 + \| \sqrt{\n} \dot{\theta} \|_{L^2}^2 \right) \left( \| \na u \|_{L^4}^2 + \nu \| \div u \|_{L^4}^2 + \nu^{-1} \| P \|_{L^4}^2 \right),
\ea\ee
and
\be\la{ltp52}\ba
\|\nabla^2\theta\|_{L^2}^2 \le C \left( \| \sqrt{\n} \dot{\theta}\|_{L^2}^2 + \| \na u \|_{L^4}^4 + \nu^2 \| \div u \|_{L^4}^4 + \| P \div u \|_{L^2}^2 \right).
\ea\ee
By (\ref{ltp23}), we arrive at
\be\la{ltp53}\ba
& \| \na u \|_{L^4}^4 + \nu^{2} \| \div u \|_{L^4}^4 + \| P \div u \|_{L^2}^{2} + \nu^{-2} \| P \|_{L^4}^4 \\
& \le C A_1^2 \| \sqrt{\n} \dot{u} \|_{L^2}^2
+ C \nu^{-2} n \left( 1 + \| \sqrt{\n} \theta \|_{L^2}^2 \right) \left( 1 + \| \na \theta \|_{L^2}^2 \right) \\
& \le C \left( 1 + A_1^2 + \| \sqrt{\n} \theta \|_{L^2}^2 \right) \left( 1 + \| \sqrt{\n} \dot{u} \|_{L^2}^2 + \| \na \theta \|_{L^2}^2 \right).
\ea\ee
For any $I \subset [\tau_\nu,T]$ with $|I| \le 1$, integrating (\ref{ltp51}) and using (\ref{tp04}), (\ref{ltp53}), (\ref{ltp03a}), (\ref{ltp04a}), and (\ref{ltp04b}), we derive
\be\la{ltp54}\ba
\sup_{I} \| \sqrt{\n} \dot{\theta} \|_{L^2}^2
& \le C \left( \nu \tau_\nu^{-2} + \nu^{\frac{3}{2}(N_1+N_2)} \right)
+ C \nu^{\frac{1}{2}(N_1+N_2)} \sup_{I} \int_{I} \left( \| \na \dot{u} \|_{L^2}^2 + \nu \| \dot{\div u} \|_{L^2}^2 + \| \sqrt{\n} \dot{\theta} \|_{L^2}^2 \right) dt \\
& \le C \nu^{17+\frac{3}{2}(N_1+N_2)}.
\ea\ee
Combining (\ref{fp01a}), (\ref{ltp03a}), (\ref{ltp04a}), (\ref{ltp52}), (\ref{ltp53}), (\ref{ltp54}), and the Sobolev inequality leads to
\be\la{ltp56}\ba
\sup_{\tau_\nu \le t \le T} \| \theta \|_{L^\infty}
\le C \sup_{\tau_\nu \le t \le T} \| \theta \|_{H^2}
\le C + C \nu^{N_1} + C \sup_{\tau_\nu \le t \le T} \| \na^2 \theta \|_{L^2}
\le \hat{C} \nu^{17+\frac{3}{2}(N_1+N_2)}.
\ea\ee

Set
\be\la{ltp56a}\ba
N \triangleq 18 + \frac{3}{2}(N_1+N_2).
\ea\ee
Then there exists a positive constant $\tilde{\nu}$ depending only on $N_1$, $N_2$, and $\Lambda$ such that when $\nu \ge \tilde{\nu}$,
\be\la{ltp56b}\ba
\nu \ge 27 \Lambda_2 \log^3(e+\nu^N) = \Lambda_2 n^3.
\ea\ee
Define
\be\la{ltp56c}\ba
\nu_{13} \triangleq \max\{\nu_{12},2\hat{C},\tilde{\nu} \},
\ea\ee
where $\nu_{12}$ is given in (\ref{tp213a}).

Consequently, when $\nu \ge \nu_{14}$, we deduce from (\ref{ltp54}), (\ref{ltp56a}), and (\ref{ltp56c}) that
\be\la{}\ba
\sup_{\tau_\nu\le t \le T} \| \theta \|_{L^\infty} \le \frac{1}{2} \nu^{N},
\ea\ee
which gives (\ref{ltp05a}).

On the other hand, we deduce from (\ref{ltp51}), (\ref{ltp53}), (\ref{ltp03c}), and (\ref{ltp04b}) that for any $t \in [\tau_\nu+\de,T]$,
\be\la{ltp57}\ba
\frac{d}{dt} \| \sqrt{\n} \dot{\theta} \|_{L^2}^2 + \| \na \dot{\theta} \|_{L^2}^2
& \le C_\de \left( 1 + \| \na \dot{u} \|_{L^2}^2 + \nu \| \dot{\div u} \|_{L^2}^2 + \| \sqrt{\n} \dot{\theta} \|_{L^2}^2 \right).
\ea\ee
For any $I \subset [\tau_\nu+\de,T]$ with $|I| \le 1$, we integrate (\ref{ltp57}) and use (\ref{ltp04b}) to obtain
\be\la{ltp58}\ba
& \sup_{\tau_\nu+\delta\le t\le T} \| \sqrt{\n} \dot{\theta} \|_{L^2}^2 \le C_{\delta}.
\ea\ee
In view of (\ref{fp01a}), (\ref{ltp03c}), (\ref{ltp04b}), (\ref{ltp52}), (\ref{ltp53}), and (\ref{ltp58}), it holds that
\be\la{ltp59}\ba
\sup_{\tau_\nu+\delta\le t\le T} \| \theta \|_{H^2}^2
\le C + \sup_{\tau_\nu+\delta\le t\le T} \left( \| \na \theta \|_{L^2}^2 + \| \na^2 \theta \|_{L^2}^2 \right)
\le C_{\delta}.
\ea\ee
This, along with (\ref{ltp58}), yields (\ref{ltp05b}), thereby completing the proof of Lemma \ref{ltpl5}.
\end{proof}

\begin{lemma}\label{ltpl6}
There exists a positive constant $\hat{M}$ depending only on
$\mu$, $E_0$, $M_0$, $\| \n_0 \|_{L^\infty}$, $\| u_0 \|_{H^1}$, and $\| \sqrt{\n_0} \theta_0 \|_{L^2}$
such that if $T \ge \tau_\nu+1$, then
\be\la{ltp06a}\ba
\int_{\tau_\nu+1}^T \| \theta - \theta_{M_0} \|_{L^\infty}^4 dt \le \hat{M},
\ea\ee
where
\begin{equation}\nonumber
\theta_{M_0} \triangleq \frac{1}{M_0} \int \rho \theta dx.
\end{equation}
Moreover, there exists a positive constant $C$ depending only on
$\mu$, $E_0$, $M_0$, $\| \n_0 \|_{L^\infty}$, $\| u_0 \|_{H^1}$, and $\| \sqrt{\n_0} \theta_0 \|_{L^2}$
such that
\be\la{ltp06c}\ba
\int_{\tau_\nu+1}^T \| \sqrt{\n} \dot{u} \|_{L^2}^2 dt \le C.
\ea\ee
Set
\be\nonumber\ba
T_w \triangleq 2 + 16 \hat{M} \exp \left(4+\frac{4 E_0}{M_0}\right).
\ea\ee
If $T \ge T_w$, then there exists a positive constant $\theta_*$ depending only on
$\mu$, $E_0$, $M_0$, $\| \n_0 \|_{L^\infty}$, $\| u_0 \|_{H^1}$, and $\| \sqrt{\n_0} \theta_0 \|_{L^2}$
such that for any $t \in [T_w,T]$,
\be\la{ltp06d}\ba
\theta(x,t) \ge \theta_*.
\ea\ee
\end{lemma}
\begin{proof}
First, it follows from (\ref{fp01}), (\ref{ltp05b}), and the Sobolev inequality that
\be\la{ltp61}\ba
\int_{\tau_\nu+1}^T \| \na \theta \|_{L^2}^2 dt \le \sup_{\tau_\nu+1 \le t \le T} \| \theta \|_{L^\infty}^2 \int_{\tau_\nu+1}^T \| \na \log \theta \|_{L^2}^2 dt \le C.
\ea\ee
Using (\ref{pr01}), (\ref{fp11a}), and H\"older's inequality, we arrive at
\be\la{ltp62}\ba
|\theta_{M_0} - \ol{\theta}|
= \left| \frac{1}{M_0} \int \n (\theta-\ol{\theta}) dx \right|
\le \frac{1}{M_0} \int \n |\theta-\ol{\theta}| dx
\le \| \theta-\ol{\theta} \|_{L^\infty}.
\ea\ee
By (\ref{ltp62}) and the Gagliardo-Nirenberg inequality, we have
\be\la{ltp63}\ba
\| \theta - \theta_{M_0} \|_{L^\infty}
\le \| \theta - \ol{\theta} \|_{L^\infty} + |\theta_{M_0} - \ol{\theta}|
\le 2 \| \theta - \ol{\theta} \|_{L^\infty}
\le C \| \na \theta \|_{L^2}^{\frac{1}{2}} \| \na^2 \theta \|_{L^2}^{\frac{1}{2}},
\ea\ee
which along with (\ref{ltp61}) and (\ref{ltp05b}) yields
\be\la{ltp64}\ba
\int_{\tau_\nu+1}^T \| \theta - \theta_{M_0} \|_{L^\infty}^4 dt
\le C \int_{\tau_\nu+1}^T \| \na \theta \|_{L^2}^{2} \| \na^2 \theta \|_{L^2}^{2} dt
\le C \int_{\tau_\nu+1}^T \| \na \theta \|_{L^2}^{2} dt \le \hat{M}.
\ea\ee
It follows from (\ref{pr01}), (\ref{fp02}), (\ref{ltp25}), (\ref{ltp03c}), (\ref{ltp04b}), and Young's inequality that for any $t \in [\tau_\nu+1,T]$,
\be\la{ltp652}\ba
\frac{d}{dt} A_1^2 + \| \sqrt{\n} \dot{u} \|_{L^2}^2
& \le \frac{C}{\nu^2} \| \na \theta \|_{L^2}^2 + C A_1^2 \| \na u \|_{L^2}^2 + C \| \na u \|_{L^2}^4 \\
& \le C \| \na \theta \|_{L^2}^2 + C \| \na u \|_{L^2}^2.
\ea\ee
Integrating (\ref{ltp652}) over $(\tau_\nu+1,T)$ and using (\ref{ltp01}) and (\ref{ltp61}), we obtain
\be\la{ltp653}\ba
\int_{\tau_\nu+1}^{T} \| \sqrt{\n} \dot{u} \|_{L^2}^2 dt \le C.
\ea\ee

It remains to prove (\ref{ltp06d}).
Define
\be\la{ltp66}\ba
h \triangleq 16 \hat{M} \exp \left(4+\frac{4 E_0}{M_0}\right).
\ea\ee
For any $t \in [T_w,T]$, we have $[t-h,t] \subset [\tau_\nu+1,T]$.
It follows from (\ref{ltp64}) that
\be\la{ltp67}\ba
\int_{t-h}^{t} \| \theta - \theta_{M_0} \|_{L^\infty}^4 ds
\le \hat{M}
\ea\ee
The mean value theorem of integrals shows that there exists $t_* \in [t-h,t]$ such that
\be\la{ltp68}\ba
\| \theta(t_*) - \theta_{M_0}(t_*) \|_{L^\infty}^4 \le \frac{\hat{M}}{h}
= \frac{1}{16} \exp \left(-4-\frac{4 E_0}{M_0}\right),
\ea\ee
which together with (\ref{fp001}) gives
\be\la{ltp69}\ba
\theta(t_*) \ge \theta_{M_0}(t_*) - \left( \frac{\hat{M}}{h} \right)^{\frac{1}{4}}
\ge \frac{1}{2} \exp \left(-1-\frac{E_0}{M_0}\right) \triangleq E_1.
\ea\ee

Noting that
\be\la{ltp610}\ba
2\mu |D(u)|^2 + \lam (\div u)^2 \ge (\mu+\lam)(\div u)^2,
\ea\ee
we deduce from (\ref{pr01}) that
\be\la{ltp611}\ba
\n (\theta_t + u \cdot \na \theta) - \Delta \theta
& = 2\mu |D(u)|^2 + \lambda(\div u)^2 - P \div u \\
& \ge - \frac{R^2}{4(\mu+\lambda)} \n^2 \theta^2
\ge - \frac{R^2(1+\|\n_0\|_{L^\infty})}{2\mu} \n \theta^2.
\ea\ee
Define
\be\la{ltp612}\ba
a_1 \triangleq \frac{R^2(1+\|\n_0\|_{L^\infty})}{2\mu}, \quad y(t) \triangleq \frac{E_1}{1 + a_1 E_1 (t-t_*)}.
\ea\ee
Then
\be\la{ltp613}\ba
y_t + a_1 y^2 = 0, \quad \na y = 0.
\ea\ee
Consequently,
\be\la{ltp614}\ba
\n (y_t + u \cdot \na y) - \Delta y + a_1 \n y^2 = 0.
\ea\ee
Set
\be\la{ltp615}\ba
z(x,t) \triangleq y(t) - \theta(x,t).
\ea\ee
It follows from (\ref{ltp611}), (\ref{ltp612}), (\ref{ltp614}), and (\ref{ltp615}) that
\be\la{ltp616}\ba
\n (z_t + u \cdot \na z) - \Delta z + a_1 \n(\theta+y) z \le 0.
\ea\ee
Let $z_{+} \triangleq \max\{z,0\}$.
Multiplying (\ref{ltp616}) by $z_+$, integrating by parts over $\T^2$, and using $(\ref{fns})_1$, we derive
\be\la{ltp617}\ba
\frac{1}{2} \frac{d}{dt} \int \n |z_+|^2 dx + \int |\na z_+|^2 dx + a_1 \int \n(\theta+y) |z_+|^2 dx \le 0.
\ea\ee
Integrating (\ref{ltp617}) over $(t_*,t)$ and using (\ref{ltp69}), (\ref{ltp612}), and (\ref{ltp615}), we arrive at
\be\la{ltp618}\ba
\int \n |z_+|^2 dx + \int_{t_*}^t \int |\na z_+|^2 dx ds \le \int \n (t_*) |z_+(t_*)|^2 dx = 0,
\ea\ee
which together with (\ref{fp11a}), (\ref{ltp612}), and (\ref{ltp615}) yields for any $t \in [T_w,T]$,
\be\la{ltp619}\ba
\theta(x,t) \ge y(t) = \frac{E_1}{1 + a_1 E_1 (t-t_*)} \ge \frac{E_1}{1 + a_1 E_1 h} \triangleq \theta_*>0.
\ea\ee
This gives (\ref{ltp06d}) and completes the proof of Lemma \ref{ltpl6}.
\end{proof}

\begin{lemma}\label{ltpl7}
There exist positive constants $\nu_{1}$ and $C$ depending only on
$\mu$, $E_0$, $M_0$, $\| \n_0 \|_{L^\infty}$, $\| u_0 \|_{H^1}$, and $\| \sqrt{\n_0} \theta_0 \|_{L^2}$
such that
\be\la{ltp07}\ba
\sup_{\tau_\nu \le t \le T} \| \n \|_{L^\infty} \le \frac{3}{2} \left( 1 + \| \n_0 \|_{L^\infty} \right),
\ea\ee
provided that $\nu \ge \nu_1$.
\end{lemma}
\begin{proof}
First, it follows from $(\ref{fns})_1$, (\ref{gw}), (\ref{pr01}), and (\ref{fp01}) that along each particle path
\be\la{ltp71}\ba
\nu \left( \n_t + u \cdot \na \n \right) + \overline P(\rho-M_0)
& = -R \theta_{M_0}(\rho-M_0)^2-\rho G + R \rho^2(\theta_{M_0}-\theta) \\
& \leq C \left( \| G \|_{L^\infty} + \|(\theta_{M_0}-\theta)_+\|_{L^\infty} \right).
\ea\ee
Set
\be\la{ltp72}\ba
y \triangleq (\rho - \|\n_0\|_{L^\infty})_+.
\ea\ee
Since $M_0 \le \|\n_0\|_{L^\infty}$ and $0 < c \leq \overline{P} = RM_0\theta_{M_0} \leq C$ by \eqref{fp01} and \eqref{fp001}, we deduce that $y$ satisfies
\be\la{ltp73}\ba
y'(t) + \frac{c}{\nu} y(t) \leq \frac{C}{\nu} \left( \| G \|_{L^\infty} + \|(\theta_{M_0}-\theta)_+\|_{L^\infty} \right)
\quad \text{a.e. on } (0,T).
\ea\ee
For any $0 \le s \le t \le T$, multiplying (\ref{ltp71}) by $e^{\frac{ct}{\nu}}$ and integrating from $s$ to $t$, we arrive at
\be\la{ltp74}\ba
y(t) \leq e^{ -\frac{c}{\nu}(t-s) } y(s)
+ \frac C\nu \int_s^t e^{ -\frac{c}{\nu}(t-r) } \left( \| G \|_{L^\infty} + \|(\theta_{M_0}-\theta)_+\|_{L^\infty} \right) dr.
\ea\ee
Using (\ref{tp001}), (\ref{ltp03b}), (\ref{ltp03c}), and (\ref{ltp06c}), we obtain for any $I \subset [0,T]$ with $|I| \le \nu$,
\be\la{ltp75}\ba
\sup_{0 \le t \le T} \| G \|_{L^2} + \int_I \| \sqrt{\n} \dot{u} \|_{L^2}^2 dt \le C \nu,
\ea\ee
and
\be\la{ltp76}\ba
\int_I \| \sqrt{\n} \dot{u} \|_{L^2} dt
\leq T_\nu^{\frac{1}{2}} \left( \int_0^{T_\nu} \| \sqrt{\n} \dot{u} \|_{L^2} dt \right)^{\frac{1}{2}}
+ |I|^{\frac{1}{2}} \left(\int_{T_\nu}^T \| \sqrt{\n} \dot{u} \|_{L^2} dt \right)^{\frac{1}{2}}
\leq C \nu^{\frac{1}{2}}.
\ea\ee
Moreover, \eqref{tp02}, \eqref{ltp04a}, and \eqref{ltp04b} imply that for any $I \subset [0,T]$ with $|I| \le \nu$,
\be\la{ltp77}\ba
\int_I\sigma\|\nabla\dot u\|_2^2\,dt
\leq C(\nu^{N_2}+1+|I|)
\leq C\nu^{N_2},
\ea\ee
where $\sigma(t)=\min\{1,t\}$.

Set
\be\la{ltp78}\ba
a=\frac{1}{4N_2+6},\quad
p=\frac{2(1-a)}{1-2a}\in(2,4).
\ea\ee
The Gagliardo--Nirenberg inequality and H\"older's iequality yield
\be\la{ltp79}\ba
\| G \|_{L^\infty}
\le C \| G \|_{L^2}^{a} \|\nabla G\|_{L^p}^{1-a}
& \leq C \| G \|_{L^2}^a \|\nabla G\|_{L^2}^{1-3a} \|\nabla G\|_{L^4}^{2a} \\
& \le C \nu^a \| \sqrt{\n} \dot{u} \|_{L^2}^{1-3a}
\left( \| \sqrt{\n} \dot{u} \|_{L^2} + \| \na \dot{u} \|_{L^2} \right)^{2a},
\ea\ee
which together with (\ref{ltp75}) and (\ref{ltp76}) gives
\be\la{ltp710}\ba
\int_{I} \| G \|_{L^\infty} dt
& \leq C \nu^a
\left( \int_I \| \sqrt{\n} \dot{u} \|_{L^2} dt \right)^{1-3a}
\left( \int_I \left( \| \sqrt{\n} \dot{u} \|_{L^2}^2 + \sigma \| \na \dot{u} \|_{L^2}^2 \right) dt \right)^a
\left(\int_I\sigma^{-\frac{1}{2}}\,dt\right)^{2a} \\
& \leq C \nu^{\frac{1}{2} + \left( N_2+\frac{3}{2} \right)a}
= C \nu^{3/4}.
\ea\ee
In addition, by (\ref{fp01}), (\ref{ltp06a}), and H\"older's inequality, we have
\be\la{ltp711}\ba
\int_{I} \|(\theta_{M_0}-\theta)_+\|_{L^\infty} dt
& \le |I|^{\frac{3}{4}} \left( \int_{I} \|(\theta_{M_0}-\theta)_+\|_{L^\infty}^4 dt \right)^{\frac{1}{4}} \\
& \le C \nu^{\frac{3}{4}} \left( 1 + \int_{T_\nu}^T \| \theta - \theta_{M_0} \|_{L^\infty}^4 dt \right)^{\frac{1}{4}}
\le C \nu^{\frac{3}{4}}.
\ea\ee
Define
\be\la{ltp712}\ba
R_T \triangleq \sup_{0 \le t \le T} (\|\rho\|_{L^\infty} - \|\n_0\|_{L^\infty})_+.
\ea\ee
Choosing $s=(t-\nu)_+$ in (\ref{ltp74}) and using (\ref{ltp710}) and (\ref{ltp711}), we derive
\be\la{ltp713}\ba
y(t) \le e^{-c} R_T
+ \frac{C}{\nu} \int_{(t-\nu)_+}^t \left( \| G \|_{L^\infty} + \|(\theta_{M_0}-\theta)_+\|_{L^\infty} \right) dr
\leq e^{-c} R_T + C \nu^{-\frac{1}{4}},
\ea\ee
which implies
\be\la{ltp714}\ba
(1-e^{-c}) R_T \le C \nu^{-\frac{1}{4}}.
\ea\ee
The definition of $R_T$ yields
\be\la{ltp715}\ba
\sup_{0 \le t \le T} \| \n \|_{L^\infty} \le \| \n_0 \|_{L^\infty} + \mathbf{M}_1 \nu^{-\frac{1}{4}},
\ea\ee
where $\mathbf{M_1}$ is a positive constant depending only on
$\mu$, $E_0$, $M_0$, $\| \n_0 \|_{L^\infty}$, $\| u_0 \|_{H^1}$, and $\| \sqrt{\n_0} \theta_0 \|_{L^2}$,
but is independent of $T$ and $\nu$.

Finally, define
\be\ba\la{ltp716}
\nu_{1} \triangleq \max\left\{ \nu_{13}, \left( 8 \mathbf{M_1} \| \n_0 \|_{L^\infty} \right)^2 \right\},
\ea\ee
where $\nu_{13}$ is given in (\ref{ltp56c}).

Then (\ref{ltp07}) holds whenever $\nu \geq \nu_{13}$.
This completes the proof of Lemma \ref{ltpl7}.
\end{proof}

Next, we derive the exponential decay estimate.

\begin{lemma}\label{ltpl8}
Let $N$ be given by \eqref{ltp56a} and assume \eqref{pr01}.
For any $2\leq p<\infty$, there exist positive constants $C_p$
and $c_p$ depending only on $p$ and the quantities listed in
Proposition~\ref{prop1} such that if $\nu\geq\nu_1$ and
$T\geq t_0\triangleq\max\{2,T_w\}$, then
\begin{equation}\label{ltp08}
\|\rho-\rho_\infty\|_{L^p}+\|u-u_\infty\|_{W^{1,p}}
+\|\theta-\theta_\infty\|_{W^{1,p}}
\leq C_p e^{-c_p\frac{t}{\nu}},\quad t_0\leq t\leq T,
\end{equation}
where
\begin{equation*}
\rho_\infty=M_0,\qquad
u_\infty=\frac1{M_0}\int\rho_0u_0\,dx,\qquad
\theta_\infty=\frac1{M_0}\int\rho_0
\left(\theta_0+\frac12|u_0-u_\infty|^2\right)dx.
\end{equation*}
\end{lemma}

\begin{proof}
First, it follows from \eqref{fp01}, \eqref{fp001}, and
\eqref{fp14} that
\begin{equation}\label{ltp81}
0<c\leq\theta_{M_0}
=\theta_\infty-\frac1{2M_0}\|\sqrt\rho u\|_{L^2}^2
\leq\theta_\infty\leq C.
\end{equation}
Moreover, by Proposition~\ref{prop1}, \eqref{ltp03c},
\eqref{ltp04b}, and \eqref{ltp05b}, for any $t\in[t_0,T]$,
we have
\begin{equation}\label{ltp82}
0\leq\rho\leq C,\qquad 0<c\leq\theta\leq C,\qquad
A_1+\|\sqrt\rho\dot u\|_{L^2}+\|\theta\|_{H^2}\leq C.
\end{equation}
Define
\be\nonumber\ba
E(t) \triangleq\int\left\{
\frac12\rho|u|^2+\rho(\theta-\log\theta-1)
+R(\rho\log\rho-\rho+1)\right\}dx,
\ea\ee
and
\be\nonumber\ba
E_\infty \triangleq
M_0(\theta_\infty-\log\theta_\infty-1)
+R(M_0\log M_0-M_0+1).
\ea\ee
Noting that
\begin{equation*}
\int\rho\,dx=M_0,\qquad
\int\left(\frac12\rho|u|^2+\rho\theta\right)dx
=M_0\theta_\infty,
\end{equation*}
we deduce from \eqref{ltp81} and \eqref{ltp82} that
\begin{equation}\label{ltp83}
\begin{aligned}
\mathcal E(t)
\triangleq E(t)-E_\infty
&=-\int\rho\log\frac{\theta}{\theta_\infty}dx
+R\int\rho\log\frac{\rho}{M_0}dx\\
&=\int\left\{
\frac{\rho|u|^2}{2\theta_\infty}
+\rho\left(\frac{\theta}{\theta_\infty}
-\log\frac{\theta}{\theta_\infty}-1\right)
+R\left(\rho\log\frac{\rho}{M_0}-\rho+M_0\right)
\right\}dx\\
&\approx \|\rho-M_0\|_{L^2}^2+\|\sqrt\rho u\|_{L^2}^2
+\|\sqrt\rho(\theta-\theta_\infty)\|_{L^2}^2.
\end{aligned}
\end{equation}
Since
\be\nonumber\ba
\int\rho u\,dx=\int\rho(\theta-\theta_{M_0})dx=0,
\ea\ee
we use Poincar\'e's inequality to obtain
\begin{equation*}
\|u\|_{H^1}\leq C\|\nabla u\|_{L^2},\qquad
\|\theta-\theta_{M_0}\|_{L^2}
\leq C\|\nabla\theta\|_{L^2}.
\end{equation*}
This, together with \eqref{ltp81} and \eqref{ltp83}, yields
\begin{equation}\label{ltp84}
\mathcal E(t)\leq C\left(
\|\rho-M_0\|_{L^2}^2
+\|\nabla u\|_{L^2}^2+\|\nabla\theta\|_{L^2}^2\right).
\end{equation}

On the other hand, by \eqref{fp13}, \eqref{fp118},
and \eqref{ltp82}, we have
\begin{equation}\label{ltp85}
\begin{aligned}
-\frac{d}{dt}\mathcal E(t)
&=\int\left(\frac Q\theta
+|\nabla\log\theta|^2\right)dx\\
&\geq c\left(
\|\nabla u\|_{L^2}^2+\nu\|\div u\|_{L^2}^2
+\|\nabla\theta\|_{L^2}^2\right).
\end{aligned}
\end{equation}
Multiplying \eqref{ltp652} by $\varepsilon>0$ sufficiently
small and adding the resulting inequality to \eqref{ltp85},
we derive
\begin{equation}\label{ltp86}
\frac{d}{dt}\mathcal L(t)
+c\left(\|\nabla u\|_{L^2}^2+\nu\|\div u\|_{L^2}^2
+\|\nabla\theta\|_{L^2}^2
+\|\sqrt\rho\dot u\|_{L^2}^2\right)\leq0,
\end{equation}
where
\begin{equation*}
\mathcal L(t)\triangleq\mathcal E(t)+\varepsilon(A_1^2-e).
\end{equation*}

Since $\overline G=\overline\omega=0$, it follows from
\eqref{fp23}, \eqref{ltp82}, and Poincar\'e's inequality that
\begin{equation}\label{ltp87}
\|G\|_{H^1}+\|\omega\|_{H^1}
\leq C\|\rho\dot u\|_{L^2}
\leq C\|\sqrt\rho\dot u\|_{L^2}.
\end{equation}
Noting that $\overline P=RM_0\theta_{M_0}$,
we have by \eqref{gw}
\begin{equation*}
R\theta_{M_0}(\rho-M_0)
=\nu\div u-G-R\rho(\theta-\theta_{M_0}),
\end{equation*}
which, together with \eqref{ltp81}, \eqref{ltp82},
and \eqref{ltp87}, implies
\begin{equation}\label{ltp88}
\begin{aligned}
\|\rho-M_0\|_{L^2}^2
&\leq C\left(\nu^2\|\div u\|_{L^2}^2+\|G\|_{L^2}^2
+\|\theta-\theta_{M_0}\|_{L^2}^2\right)\\
&\leq C\left(\nu^2\|\div u\|_{L^2}^2
+\|\sqrt\rho\dot u\|_{L^2}^2
+\|\nabla\theta\|_{L^2}^2\right).
\end{aligned}
\end{equation}
Thus, from \eqref{a1a2}, \eqref{ltp84}, \eqref{ltp87},
and \eqref{ltp88}, we conclude that
\begin{equation*}
\frac1\nu\mathcal L(t)
\leq C\left(\|\nabla u\|_{L^2}^2+\nu\|\div u\|_{L^2}^2
+\|\nabla\theta\|_{L^2}^2
+\|\sqrt\rho\dot u\|_{L^2}^2\right),
\end{equation*}
which, along with \eqref{ltp86}, yields
\begin{equation*}
\frac{d}{dt}\mathcal L(t)+\frac c\nu\mathcal L(t)\leq0.
\end{equation*}
Consequently, by \eqref{ltp82}, \eqref{ltp83},
and Gr\"onwall's inequality,
\begin{equation}\label{ltp89}
\mathcal E(t)+\frac1\nu\|G\|_{L^2}^2
+\mu\|\omega\|_{L^2}^2
\leq Ce^{-c\frac{t}{\nu}},\quad t_0\leq t\leq T.
\end{equation}

Finally, setting $P_\infty=RM_0\theta_\infty$ and noting that
\begin{equation*}
\begin{aligned}
P-P_\infty
&=R\rho(\theta-\theta_\infty)
+R\theta_\infty(\rho-M_0),\\
M_0(\theta-\theta_\infty)
&=\rho(\theta-\theta_\infty)
-(\rho-M_0)(\theta-\theta_\infty),
\end{aligned}
\end{equation*}
we deduce from \eqref{ltp82}, \eqref{ltp83},
and \eqref{ltp89} that
\begin{equation*}
\begin{aligned}
\|P-\overline P\|_{L^2}^2
+\|\theta-\theta_\infty\|_{L^2}^2
\leq C\left(\|\rho-M_0\|_{L^2}^2
+\|\sqrt\rho(\theta-\theta_\infty)\|_{L^2}^2\right)
\leq Ce^{-c\frac{t}{\nu}}.
\end{aligned}
\end{equation*}
Hence, using \eqref{gw} and \eqref{ltp89}, we arrive at
\begin{equation}\label{ltp810}
\begin{aligned}
\|u\|_{H^1}^2+\nu\|\div u\|_{L^2}^2
&\leq C\left(\|\omega\|_{L^2}^2
+\nu\|\div u\|_{L^2}^2\right)\\
&\leq C\left(\|\omega\|_{L^2}^2
+\frac1\nu\|G\|_{L^2}^2
+\frac1\nu\|P-\overline P\|_{L^2}^2\right)\\
&\leq Ce^{-c\frac{t}{\nu}}.
\end{aligned}
\end{equation}
Moreover, by \eqref{ltp82}, we have
\begin{equation}\label{ltp811}
\begin{aligned}
\|\nabla\theta\|_{L^2}^2
=-\int(\theta-\theta_\infty)\Delta\theta\,dx
\leq\|\theta-\theta_\infty\|_{L^2}\|\Delta\theta\|_{L^2}
\leq Ce^{-c\frac{t}{2\nu}}.
\end{aligned}
\end{equation}
This proves \eqref{ltp08} for $p=2$.

For any $2<p<\infty$, it follows from \eqref{gw},
\eqref{ltp82}, \eqref{ltp87}, and the Sobolev inequality that
\begin{equation*}
\begin{aligned}
\|\nabla u\|_{L^{2p}}
&\leq C_p\left(\|\omega\|_{L^{2p}}
+\|\div u\|_{L^{2p}}\right)\\
&\leq C_p\left(\|\omega\|_{H^1}
+\nu^{-1}\|G\|_{H^1}+\nu^{-1}\|P\|_{L^{2p}}\right)
\leq C_p.
\end{aligned}
\end{equation*}
This, together with \eqref{ltp82},
\eqref{ltp89}--\eqref{ltp811}, and H\"older's inequality,
yields \eqref{ltp08} for $2<p<\infty$.
This completes the proof of Lemma~\ref{ltpl8}.
\end{proof}

\subsection{Higher order estimates}

\begin{lemma}\la{hpl1}
There exists a positive constant $C$ depending only on
$T$, $\mu$, $\lambda$, $q$, $E_0$, $M_0$, $\| \n_0 \|_{W^{1,q}}$, $\| u_0 \|_{H^1}$, and $\| \sqrt{\n_0} \theta_0 \|_{L^2}$ such that
\be\ba\la{hp01}
& \sup_{0 \le t \le T} \left( \| \n \|_{W^{1,q}} + \| \n_t \|_{L^2} + \| u \|_{H^1} + t \| \na^2 u \|_{L^2}^2 + t \| \sqrt{\n} u_t \|_{L^2}^2 \right) \\
& + \int_0^T \left( \| \na^2 u \|_{L^2}^2 + \| \na^2 u \|_{L^q}^{\frac{q+1}{q}} + t \| \nabla^2 u \|_{L^q}^2 + \| \n_t \|_{L^q}^{\frac{q+1}{q}} + \| \sqrt{\n} u_t \|^2_{L^2} + t \|u_t\|_{H^1}^2  \right) dt
\le C,
\ea\ee
and
\be\la{hp001}\ba
& \sup_{0 \le t \le T} \left( \| \sqrt{\n} \theta \|_{L^2}^2 + t \| \na \theta \|_{L^2}^2 + t^2 \| \na^2 \theta \|_{L^2}^2 + t^2 \| \sqrt{\n} \theta_t \|_{L^2}^2 \right) \\
& + \int_0^T \left( \| \na \theta \|_{L^2}^2 + t \| \sqrt{\n} \theta_t \|_{L^2}^2 + t \| \na^2 \theta \|_{L^2}^2 + t^2 \|\nabla \theta_t\|_{L^2}^2 + t^2 \| \na^3 \theta \|_{L^2}^2 \right) dt \le C.
\ea\ee
\end{lemma}
\begin{proof}
First, it follows from (\ref{fp01}), (\ref{tp01}), (\ref{tp11}), (\ref{tp02}), (\ref{ltp03a}), (\ref{ltp03c}), (\ref{ltp04a}), and (\ref{ltp04b}), that
\be\la{hp11}\ba
& \sup_{0 \le t \le T} \left( \| u \|_{H^1}^2 + \| \sqrt{\n} \theta \|_{L^2}^2 + t \| \sqrt{\n} \dot{u} \|_{L^2}^2 + t \| \na \theta \|_{L^2}^2 \right) \\
& + \int_0^T \left( \| \sqrt{\n} \dot{u} \|_{L^2}^2 + \| \na \theta \|_{L^2}^2 + t \| \na \dot{u} \|_{L^2}^2 + t \| \sqrt{\n} \dot{\theta} \|_{L^2}^2 + t \| \na^2 \theta \|_{L^2}^2 \right) dt \le C.
\ea\ee
By (\ref{gn11}), (\ref{gw}), (\ref{pr01}), (\ref{fp23}), and H\"older's inequality, we have
\be\la{hp12}\ba
\| \na u \|_{L^4}^4 + \| P \div u \|_{L^2}^2 + \| P \|_{L^4}^4
& \le C \| \div u \|_{L^4}^4 + C \| \o \|_{L^4}^4 + \| P \|_{L^4}^4 \\
& \le C \| G \|_{L^4}^4 + C \| \o \|_{L^2}^2 \| \na \o \|_{L^2}^2 + C \| \theta \|_{L^4}^4 \\
& \le C \| G \|_{L^2}^2 \| \na G \|_{L^2}^2 + C \| \sqrt{\n} \dot{u} \|_{L^2}^2 + C + C \| \na \theta \|_{L^2}^4 \\
& \le C \| \sqrt{\n} \dot{u} \|_{L^2}^2 + C + C \| \na \theta \|_{L^2}^4.
\ea\ee
Multiplying (\ref{fp05}) by $t^2$ and using (\ref{hp12}), we derive
\be\la{hp14}\ba
& \frac{d}{dt} \left( t^2 \| \sqrt{\n} \dot{\theta} \|_{L^2}^2 \right) + t^2 \| \na \dot{\theta} \|_{L^2}^2 \\
& \le C t \| \sqrt{\n} \dot{\theta} \|_{L^2}^2
+ C t^2 \left( 1 + \| \sqrt{\n} \dot{u} \|_{L^2}^2 + \| \na \theta \|_{L^2}^2 \right) \left( \| \na \dot{u} \|_{L^2}^2 + \| \na u \|_{L^4}^4 + \| \sqrt{\n} \dot{\theta} \|_{L^2}^2 \right) \\
& \quad + C t^2 \left( 1 + \| \sqrt{\n} \dot{u} \|_{L^2}^3 + \| \na \theta \|_{L^2}^6 \right) \\
& \le C t \left( \| \na \dot{u} \|_{L^2}^2 + \| \sqrt{\n} \dot{\theta} \|_{L^2}^2 \right)
+ C \left( 1 + \| \na \theta \|_{L^2}^2 \right).
\ea\ee
Integrating (\ref{hp14}) over $(0,T)$ and applying (\ref{hp11}) yield
\be\la{hp15}\ba
\sup_{0 \le t \le T} t^2 \| \sqrt{\n} \dot{\theta} \|_{L^2}^2 + \int_0^T t^2 \| \na \dot{\theta} \|_{L^2}^2 dt \le C.
\ea\ee
In addition, using (\ref{fp51}), (\ref{hp12}), (\ref{hp11}), and (\ref{hp15}), we arrive at
\be\la{hp16}\ba
t^2 \|\nabla^2\theta\|_{L^2}^2
\le C t^2 \left( \| \sqrt{\n} \dot{\theta}\|_{L^2}^2 + \| \na u \|_{L^4}^4 + \nu^2 \| \div u \|_{L^4}^4 + \| P \div u \|_{L^2}^2 \right) \le C,
\ea\ee
which gives
\be\la{hp17}\ba
\sup_{0 \le t \le T} t^2 \| \na^2 \theta \|_{L^2}^2 \le C.
\ea\ee
In view of (\ref{hp11}) and Poincar\'e's inequality, we obtain
\be\la{hp18}\ba
\int \n |\theta_t|^2 dx
& \le C \int \n |\dot{\theta}|^2 dx + C \int \n |u|^2 |\na \theta|^2 dx \\
& \le C \int \n |\dot{\theta}|^2 dx + C \| u \|_{L^4}^2 \| \na \theta \|_{L^4}^2 \\
& \le C \int \n |\dot{\theta}|^2 dx + C \| \na^2 \theta \|_{L^2}^2,
\ea\ee
which together with (\ref{hp11}), (\ref{hp15}), and (\ref{hp17}) yields
\be\la{hp19}\ba
\sup_{0 \le t \le T} t^2 \| \sqrt{\n} \theta_t \|_{L^2}^2
+ \int_0^T t \| \sqrt{\n} \theta_t \|_{L^2}^2 dt \le C.
\ea\ee
It follows from H\"older's inequality and Poincar\'e's inequality that
\be\ba\la{hp110}
& \| \rho \dot u\|_{L^q} + \| \na \theta \|_{L^q} \\
& \le C \left( \| \rho \dot u \|_{L^2} + \| \na \theta \|_{L^2} \right)^{\frac{2(q-1)}{q^2-2}}
\left( \| \dot u \|_{L^{q^2}} + \| \na \theta \|_{L^{q^2}} \right)^{\frac{q(q-2)}{q^2-2}} \\
& \le C \left( \| \sqrt{\n} \dot{u} \|_{L^2} + \| \na \theta \|_{L^2} \right) + C \left( \| \sqrt{\rho} \dot u \|_{L^2} + \| \na \theta \|_{L^2} \right)^{\frac{2(q-1)}{q^2-2}}
\left( \| \na \dot u \|_{L^2} + \| \na^2 \theta \|_{L^2} \right)^{\frac{q(q-2)}{q^2-2}}.
\ea\ee
Define
\be\la{hp111}\ba
f(t) \triangleq 1 + \| \n \dot{u} \|_{L^q} + \| \na \theta \|_{L^q}.
\ea\ee
From (\ref{hp110}), (\ref{hp11}), and H\"older's inequality, we conclude that
\be\la{hp112}\ba
\int \left( f^{1+\frac{1}{q}}(t) + t f^2(t) \right) dt
& \le C + C \int_0^T \left( \| \sqrt{\n} \dot{u} \|_{L^2}^2 + \| \na \theta \|_{L^2}^2 + t \| \na \dot{u} \|_{L^2}^2 + t \| \na^2 \theta \|_{L^2}^2 \right) dt \\
& \quad + C \int_0^T t^{- \frac{q^3-q^2-2q}{q^3-q^2-2q+2}} dt \\
& \le C.
\ea\ee
Differentiating $(\ref{fns})_1$ with respect to $x$ and multiplying the resulting equation by $q |\nabla\n|^{q-2} \na \n $, we derive
\be\la{hp113}\ba
& (|\nabla\n|^q)_t + \text{div}(|\nabla\n|^qu)+ (q-1)|\nabla\n|^q\text{div}u  \\
&+ q|\nabla\n|^{q-2} \p_i\n \p_i u^j \p_j\n +
q\n|\nabla\n|^{q-2}\p_i\n  \p_i \text{div}u = 0.
\ea\ee
Integrating (\ref{hp113}) over $\T^2$ yields
\be\la{hp114}\ba
\frac{d}{dt} \| \na \n \|_{L^q}
\le C \| \na u \|_{L^\infty} \| \na \n \|_{L^q} + C\| \na \div u \|_{L^q}.
\ea\ee
By (\ref{gw}), (\ref{fp01a}), (\ref{fp23}), and H\"older's inequality, we have
\be\la{hp115}\ba
\|\na^2 u\|_{L^q} & \le C (\|\na \div u\|_{L^q}+\|\na \o\|_{L^q}) \\
& \le C \| \na G \|_{L^q} + C \| \na P \|_{L^q} + C \| \n \dot{u} \|_{L^q} \\
& \le C \| \n \dot{u} \|_{L^q} + C \| \na \theta \|_{L^q} + C \| \na \n \|_{L^q} \| \theta \|_{L^\infty} \\
& \le C \left( 1 + \| \na \n \|_{L^q} \right) \left( 1 + \| \n \dot{u} \|_{L^q} + \| \na \theta \|_{L^q} \right).
\ea\ee
Applying Lemma \ref{bkm} to $u f^{-1}$ and using (\ref{hp11}), (\ref{hp111}), and (\ref{hp115}), we derive
\be\la{hp116}\ba
\|\na u\|_{L^\infty}
& \le C \left( \| \div u \|_{L^\infty} + \| \o \|_{L^\infty} \right) \log(e+\|\na^2 u\|_{L^q} f^{-1}) + C\| \na u \|_{L^2} + C f(t) \\
& \le C f(t) \log \left( e + \| \na \n \|_{L^q} \right),
\ea\ee
where we have used the following estimate
\be\la{hp117}\ba
\| \div u \|_{L^\infty} + \| \o \|_{L^\infty}
& \le C \| G \|_{L^\infty} + C \| P \|_{L^\infty} + C \| \o \|_{W^{1,q}} \\
& \le C \left( \| G \|_{W^{1,q}} + \| \o \|_{W^{1,q}} \right) + C \| \theta \|_{L^\infty} \\
& \le C \| \n \dot{u} \|_{L^q} + C + C \| \na \theta \|_{L^q},
\ea\ee
which follows from (\ref{pr01}), (\ref{fp23}), and the Sobolev inequality.

Putting (\ref{hp115}) and (\ref{hp116}) into (\ref{hp114}) gives
\be\la{hp118}\ba
\frac{d}{dt} \| \na \n \|_{L^q}
\le C f(t) (e+\| \na \n \|_{L^q}) \log(e+\|\na \rho\|_{L^q}).
\ea\ee
Dividing (\ref{hp118}) by $e + \| \na \n \|_{L^q}$ and applying Gr\"onwall's inequality and (\ref{hp112}), we arrive at
\be\la{hp119}\ba
\sup_{0 \le t \le T} \| \na \n \|_{L^q} \le C.
\ea\ee
Using (\ref{gw}), (\ref{pr01}), (\ref{fp01a}), (\ref{fp23}), and (\ref{hp119}), we derive
\be\la{hp120}\ba
\|\na^2 u\|_{L^2} & \le C (\|\na \div u\|_{L^2} + \|\na \o\|_{L^2}) \\
& \le C \| \na G \|_{L^2} + C \| \na P \|_{L^2} + C \| \n \dot{u} \|_{L^2} \\
& \le C \| \n \dot{u} \|_{L^2} + C \| \na \theta \|_{L^2} + C \| \na \n \|_{L^q} \| \theta \|_{L^{\frac{2q}{q-2}}} \\
& \le C \left( 1 + \| \sqrt{\n} \dot{u} \|_{L^2} + \| \na \theta \|_{L^2} \right).
\ea\ee
The combination of (\ref{hp11}), (\ref{hp115}), and (\ref{hp119}) leads to
\be\la{hp121}\ba
\sup_{0 \le t \le T} t \| \na^2 u \|_{L^2}^2 + \int_0^T \left( \| \na^2 u \|_{L^2}^2 + \| \na^2 u \|_{L^q}^{\frac{q+1}{q}} + t \| \nabla^2 u \|_{L^q}^2 \right) dt \le C.
\ea\ee
From $(\ref{fns})_3$, (\ref{fp01a}), (\ref{hp119}), and Poincar\'e's inequality, we deduce that
\be\la{hp121a}\ba
\| \na^3 \theta \|_{L^2}^2
& \le C \| \na \Delta \theta \|_{L^2}^2 \\
& \le C \left( \| |\na \n| \dot{\theta} \|_{L^2}^2 + \| \na \dot{\theta} \|_{L^2}^2
+ \| |\na u| |\na^2 u| \|_{L^2}^2 \right) \\
& \quad + C \left( \| \theta |\na \n| |\na u| \|_{L^2}^2 + \| |\na \theta| |\na u| \|_{L^2}^2 + \| \theta |\na^2 u| \|_{L^2}^2 \right) \\
& \le C \left( \| \na \n \|_{L^q}^2 \| \dot{\theta} \|_{L^{\frac{2q}{q-2}}}^2 + \| \na \dot{\theta} \|_{L^2}^2
+ \| \na u \|_{L^{\frac{2q}{q-2}}}^2 \| \na^2 u \|_{L^q}^2 \right) \\
& \quad + C \left( \| \na \n \|_{L^q}^2 \| \theta \|_{L^{\frac{4q}{q-2}}}^2 \| \na u \|_{L^{\frac{4q}{q-2}}}^2 + \| \na \theta \|_{L^2}^2 \| \na u \|_{L^\infty}^2 + \| \theta \|_{L^{\frac{2q}{q-2}}}^2 \| \na^2 u \|_{L^q}^2 \right) \\
& \le C \left( \| \sqrt{\n} \dot{\theta} \|_{L^2}^2 + \| \na \dot{\theta} \|_{L^2}^2
+ \| \na^2 u \|_{L^2}^2 \| \na^2 u \|_{L^q}^2 + \| \na^2 u \|_{L^q}^2 + \| \na \theta \|_{L^2}^2 \| \na^2 u \|_{L^q}^2 \right),
\ea\ee
which along with (\ref{hp121}) yields
\be\la{hp121b}\ba
\int_0^T t^2 \| \na^3 \theta \|_{L^2}^2 dt \le C.
\ea\ee

Moreover, (\ref{gw}), (\ref{pr01}), (\ref{hp11}), (\ref{hp119}), and Poincar\'e's inequality imply that
\be\la{hp122}\ba
\| \n_t \|_{L^2} \le C \| u \|_{L^{\frac{2q}{q-2}}} \| \nabla \n \|_{L^q} + C \| \n \|_{L^\infty} \| \nabla u \|_{L^2} \le C,
\ea\ee
and
\be\la{hp123}\ba
\| \n_t \|_{L^q} \le C \| u \|_{L^\infty} \|\nabla \n \|_{L^q} + C \| \n \|_{L^\infty} \| \nabla u \|_{L^q} \le C + C \| \nabla^2 u \|_{L^q}.
\ea\ee
In view of (\ref{hp122}), (\ref{hp123}), and (\ref{hp121}), it holds that
\be\la{hp124}\ba
\sup_{0 \le t \le T} \| \n_t \|_{L^2} + \int_0^T \| \n_t \|_{L^q}^{\frac{q+1}{q}} dt \le C.
\ea\ee
Finally, it follows from (\ref{hp11}), (\ref{hp12}), H\"older's inequality, and Poincar\'e's inequality that
\be\la{hp125}\ba
\int\rho|u_t|^2 dx 
& \le C \int \rho |\dot u|^2 dx + C \int \n |u|^2 |\na u|^2 dx \\
& \le C \int \rho |\dot u|^2 dx + C \| u \|_{L^4}^2 \| \na u\|_{L^4}^2 \\ 
& \le C \int \rho |\dot u|^2 dx + C\|\na^2 u\|_{L^2}^2,
\ea\ee
\be\la{hp126}\ba 
\|\nabla u_t\|_{L^2}^2 
& \le C \| \nabla \dot u \|_{L^2}^2 + C \| \nabla(u\cdot\nabla u)\|_{L^2}^2  \\ 
& \le C \|\nabla \dot u\|_{L^2}^2 + C \|u\|_{ L^{\frac{2q}{q-2}} }^2 \| \nabla^2 u \|_{L^q}^2 + C \| \nabla u \|_{L^4}^4 \\ 
& \le C \|\nabla \dot u\|_{L^2}^2 + C \|\nabla^2u \|_{L^q}^2
+ C \| \sqrt{\n} \dot{u} \|_{L^2}^2 + C + C \| \na \theta \|_{L^2}^4,
\ea\ee
and
\be\la{hp127}\ba
\|\nabla \theta_t\|_{L^2}^2
& \le C \| \nabla \dot \theta \|_{L^2}^2 + C \| \nabla(u \cdot \nabla \theta) \|_{L^2}^2  \\ 
& \le C \|\nabla \dot \theta\|_{L^2}^2 + C \| u \|_{L^{\infty}}^2 \| \nabla^2 \theta \|_{L^2}^2 + C \| \nabla u \|_{L^4}^2 \| \nabla \theta \|_{L^4}^2 \\
& \le C \|\nabla \dot \theta\|_{L^2}^2
+ C \left( 1 + \| \na^2 u \|_{L^2}^2 \right) \| \nabla^2 \theta \|_{L^2}^2.
\ea\ee
Thus, by (\ref{hp11}), (\ref{hp15}), (\ref{hp121}), (\ref{hp125}), (\ref{hp126}), and (\ref{hp127}), we have
\be\la{hp128}\ba
\sup_{0\le t\le T} t \| \sqrt{\n} u_t \|_{L^2}^2
+ \int_0^T \left( \| \sqrt{\n} u_t \|^2_{L^2} + t \|u_t\|_{H^1}^2 + t^2 \|\nabla \theta_t\|_{L^2}^2 \right) dt \le C.
\ea\ee
Combining (\ref{hp11}), (\ref{hp17}), (\ref{hp19}), (\ref{hp119}), (\ref{hp121}), (\ref{hp121b}), (\ref{hp124}), and (\ref{hp128}), we obtain (\ref{hp01}) and (\ref{hp001}), which completes the proof of Lemma \ref{hpl1}.
\end{proof}

\section{A priori estimates in bounded domains}

In this section, we assume that $\OM$ is a bounded simply connected domain and that the initial data $(\n_0,u_0,\theta_0)$ satisfy (\ref{th21}) and (\ref{lct1}).
Let $T>0$ be fixed, and let $(\n,u,\theta)$ be a strong solution to (\ref{fns})--(\ref{cztj}), (\ref{yjybjtj}) on $\OM \times (0,T]$, provided by Lemma \ref{lct}.

We set
\be\ba\la{bda1}
\tilde{A}_1^2(t) \triangleq e + \frac{1}{\nu} \| G \|_{L^2}^2 + \mu \| \o \|_{L^2}^2 + \mu \int_{\p \OM} A |u|^2 ds.
\ea\ee

\begin{proposition}\label{prob1}
Let $(\rho,u,\theta)$ be a strong solution on $\OM \times [0,T]$.
There exist constants $N>1$ and $\nu_2>0$ depending only on
$\OM$, $A$, $\mu$, $E_0$, $M_0$, $\| \n_0 \|_{L^\infty}$, $\| u_0 \|_{H^1}$, and $\| \sqrt{\n_0} \theta_0 \|_{L^2}$
such that if $(\n,u,\theta)$ satisfies, for $\tau_\nu = \nu^{-8}$,
\be\label{prb01}\ba
\sup_{0\leq t\leq T} \|\rho(t)\|_\infty \leq 2 \left(1 + \| \n_0 \|_{L^\infty} \right), \quad \sup_{\tau_\nu \leq t \leq T} \|\theta(t)\|_\infty\leq \nu^{N},
\ea\ee
then
\be\label{prb02}\ba
\sup_{0\leq t\leq T} \|\rho(t)\|_\infty \leq \frac32 \left(1 + \| \n_0 \|_{L^\infty} \right), \quad \sup_{\tau_\nu\leq t\leq T} \|\theta(t)\|_\infty\leq \frac12 \nu^{N},
\ea\ee
provided that $\nu \ge \nu_2$.

Under the same assumptions, for any $\delta>0$ there exists a positive constant $C_\delta$ such that, whenever $\tau_\nu+\delta\le T$,
\be\label{prb03}\ba
 \sup_{\tau_\nu+\delta\le t\le T}\|\theta(t)\|_\infty
 \le C_\delta.
\ea\ee
There also exist positive constants $T_{w}$ and $\theta_*$ such that, whenever
$T\ge T_{w}$,
\be\label{prb04}\ba
\theta(t,x)\ge \theta_*
\quad \textnormal{ for all } (t,x) \in[T_{w},T] \times \OM.
\ea\ee
\end{proposition}

\begin{lemma}\la{fbl1}
There exists a positive constant $C$ depending only on
$\OM$, $\mu$, $E_0$, $M_0$, $\| \n_0 \|_{L^\infty}$, $\| u_0 \|_{L^2}$, and $\| \sqrt{\n_0} \theta_0 \|_{L^2}$ such that
\be\ba\la{fb01}
\sup_{0 \leq t \leq T} \int \left( \n + \rho |u|^2 + \n \theta \right) dx
+ \int_0^T \int \left( \frac{Q}{\theta} + |\na \log \theta|^2 \right) dx dt \le C,
\ea\ee
and
\be\la{fb01a}\ba
\| \theta \|_{H^1} \le C \left( 1 + \| \na \theta \|_{L^2} \right).
\ea\ee
Moreover, for any $t \in [0,T]$, it holds that
\begin{equation}\label{fb001}
\int \rho \theta dx \ge M_0 \exp \left(-1-\frac{E_0}{M_0}\right)>0.
\end{equation}
\end{lemma}
\begin{proof}
First, integrating $(\ref{fns})_1$ over $\Omega$ and using $u\cdot n=0$ on $\partial\Omega$, we arrive at
\be\la{fb11}\ba
\int \n dx = \int \n_0 dx = M_0.
\ea\ee
Since
\be\la{fb12}\ba
\mu\Delta u+(\mu+\lam)\na\div u
=\div\left(2\mu D(u)+\lam(\div u) \mathbb{I}_2 \right),
\ea\ee
where $\mathbb{I}_2$ denotes the $2 \times 2$ identity matrix.

Multiplying $(\ref{fns})_2$ by $u$, integrating by parts over $\OM$, and using $(\ref{fns})_1$, (\ref{yjybjtj}), and (\ref{fb12}), we derive
\be\la{fb13}\ba
\frac{d}{dt} \int \frac{1}{2} \n |u|^2 dx
+ \int \left( 2 \mu |D(u)|^2 + \lam(\div u)^2 \right) dx
= \int P \div u dx + 2 \mu \int_{\p\OM} (D(u)n) \cdot u ds.
\ea\ee
To compute the boundary integral, we observe that
\be\la{fb14}\ba
\left( \na u-(\na u)^T \right) n = (\curl u) \tau,
\ea\ee
which, upon taking the inner product with $\tau$, gives
\be\la{fb15}\ba
\curl u=(\p_n u)\cdot\tau-(\p_\tau u)\cdot n.
\ea\ee
On the other hand, differentiating $u\cdot n=0$ along $\tau$
yields
\be\la{fb16}\ba
(\p_\tau u)\cdot n=-u\cdot\p_\tau n=-\chi(u\cdot\tau).
\ea\ee
Thus, by (\ref{yjybjtj}), (\ref{fb15}), and (\ref{fb16}), we have
\be\la{fb17}\ba
2(D(u)n) \cdot \tau
= (\p_n u) \cdot \tau + (\p_\tau u) \cdot n
= \curl u + 2 (\p_\tau u) \cdot n
= -(A+2\chi) (u\cdot\tau) \quad \text{ on } \p \OM.
\ea\ee
Since $u=(u\cdot\tau)\tau$ on $\p\OM$, it follows that
\be\la{fb18}\ba
2\mu\int_{\p\OM}(D(u)n)\cdot u ds
=-\mu\int_{\p\OM}(A+2\chi)|u\cdot\tau|^2 ds
=-\mu\int_{\p\OM}(A+2\chi)|u|^2 ds.
\ea\ee
Putting (\ref{fb18}) into (\ref{fb13}), we arrive at
\be\la{fb19}\ba
\frac{d}{dt} \int \frac{1}{2} \n |u|^2 dx + \int Q dx
+ \int_{\p\OM} (A+2\chi) |u|^2 ds
= \int P\div u dx.
\ea\ee
On the other hand, integrating $(\ref{fns})_3$ over $\OM$ and using the boundary conditions (\ref{yjybjtj}), we get
\be\la{fb110}\ba
\frac{d}{dt}\int\n\theta dx = \int Q dx - \int P\div u dx.
\ea\ee
Adding the above two equalities gives
\be\la{fb111}\ba
\frac{d}{dt} \int \left(\frac{1}{2}\n|u|^2+\n\theta\right) dx
+ \int_{\p\OM} (A+2\chi) |u|^2 ds = 0.
\ea\ee
Integrating (\ref{fb111}) over $(0,T)$ yields
\be\la{fb112}\ba
\sup_{0 \le t \le T} \int \left( \frac{1}{2} \rho |u|^2 + \n \theta \right) dx
\le \int \left( \frac{1}{2} \rho_0 |u_0|^2 + \n_0 \theta_0 \right) dx.
\ea\ee

The boundary conditions (\ref{yjybjtj}) together with the same calculation as in (\ref{fp121}) yields
\be\la{fb113}\ba
&\int\left( \frac12\rho|u|^2+\rho(\theta-\log\theta-1)+R(\rho\log\rho-\rho+1) \right) dx \\
&\quad+\int_0^t\int\left(\frac Q\theta+|\na\log\theta|^2\right)dxdr
+\mu\int_0^t\int_{\p\OM}(A+2\chi)|u|^2\,dsdr=E_0.
\ea\ee

Using (\ref{fb11}), (\ref{fb112}), (\ref{yjybjtj}), and $A+2\chi \geq 0$, we argue as in the proof of Lemma~\ref{fpl1} to obtain \eqref{fb01}, \eqref{fb01a}, and \eqref{fb001}.
This completes the proof of Lemma \ref{fbl1}.
\end{proof}

\begin{lemma}\la{fbl2}
There exists a positive constant $C$ depending only on
$\mu$, $E_0$, $M_0$, $\| \n_0 \|_{L^\infty}$, $\| u_0 \|_{L^2}$, and $\| \sqrt{\n_0} \theta_0 \|_{L^2}$ such that
\be\la{fb02}\ba
\frac{d}{dt} \tilde{A}_1^2 + \| \sqrt{\n} \dot{u} \|_{L^2}^2
& \le \frac{C}{\nu^2} \| \na \theta \|_{L^2}^2 + C \tilde{A}_1^2 \| \na u \|_{L^2}^2 + C \| \na u \|_{L^2}^4,
\ea\ee
and
\be\la{fb002}\ba
\frac{d}{dt} \| \sqrt{\n} \theta \|_{L^2}^2 + 2 \| \na \theta \|_{L^2}^2
\le C \int \theta \left( |\na u|^2 + \nu |\div u|^2 + \nu^{-1} |P|^2 \right) dx.
\ea\ee
\end{lemma}
\begin{proof}
First, using the effective viscous flux $G$ defined in (\ref{gw}), we rewrite $(\ref{fns})_2$ as
\be\la{fb21}\ba
\n\dot{u}= \na G + \mu \na^\bot \o,
\ea\ee
which together with the boundary conditions (\ref{yjybjtj}) implies that $G$ and $\o$ satisfy the elliptic equations:
\be\la{fb22}\ba
\begin{cases}
\Delta G=\div \left(\rho \dot{u} \right) & \text{ in }\, \,  \OM, \\
\frac {\p G}{\p n}=\left(\rho \dot{u}-\mu \na^{\bot} \o \right) \cdot n & \text{ on }\, \,  \p \OM,
\end{cases} \quad
\begin{cases}
\mu\Delta\o =\na ^\bot \cdot \left(\rho \dot{u} \right) & \text{ in } \OM, \\
\o=-Au \cdot n^{\bot}& \text{ on } \p\OM.
\end{cases}
\ea\ee
The standard elliptic estimates (see \cite[Lemma 4.27]{NS}) show that for any $1<p<\infty$ and any integer $k \ge 1$, there exists a positive constant $C$ depending only on $k$, $p$, $\mu$, $A$, and $\OM$ such that
\be\la{fb23}
\|\na^k G\|_{L^p}+\|\na^k \o\|_{L^p} \leq C \| \na ^{k-1}(\n \dot{u}) \|_{L^p} + C \| \na^{k} u \|_{L^p}.
\ee
In particular, Poincar\'e's inequality together with (\ref{fb23}) gives
\be\la{fb24}\ba
\| G \|_{H^1}+\| \o \|_{H^1} 
\le C\left(\| \n \dot u\|_{L^2} + \| \na u\|_{L^2} \right).
\ea\ee
Multiplying (\ref{fb21}) by $2 \dot{u}$, integrating by parts over $\OM$, and using (\ref{yjybjtj}), (\ref{fp25}), (\ref{fp26}), (\ref{fp27}), and (\ref{fp27a1}), we derive
\be\la{fb25}\ba
\frac{d}{dt} \tilde{A}_1^2 + 2 \| \sqrt{\n} \dot{u} \|_{L^2}^2
& = - \int \left( \mu \o^2 + \frac{1+2R}{\nu} G^2 \right) \div u dx
- \left( 4+\frac{8R\mu}{\nu} \right) \int G\nabla u^1 \cdot\nabla^{\perp}u^2 dx \\
& \quad + \frac{2 \ol{P}(1+R)}{\nu} \int G \div u dx
+ \frac{2R}{\nu} \int \na \theta \cdot \na G dx
-\frac{2R\mu}{\nu}\int G\o^2 dx.
\ea\ee
Using (\ref{fb24}), (\ref{yjybjtj}), and Lemma \ref{bdjac} and adapting the arguments in (\ref{fp28}), (\ref{fp210}), and (\ref{fp211}), we obtain
\be\la{fb26}\ba
\frac{d}{dt} \tilde{A}_1^2 + 2 \| \sqrt{\n} \dot{u} \|_{L^2}^2
& \le \| \sqrt{\n} \dot{u} \|_{L^2}^2 + \frac{C}{\nu^2} \| \na \theta \|_{L^2}^2 + C \tilde{A}_1^2 \| \na u \|_{L^2}^2 + C \| \na u \|_{L^2}^4,
\ea\ee
which yields (\ref{fb02}).

In addition, multiplying $(\ref{fns})_3$ by $2 \theta$, integrating by parts over $\T^2$, and using (\ref{yjybjtj}), we arrive at
\be\la{fb27}\ba
\frac{d}{dt} \| \sqrt{\n} \theta \|_{L^2}^2 + 2 \| \na \theta \|_{L^2}^2
& = 2 \int \theta \left( Q - P \div u \right) dx \\
& \le C \int \theta \left( |\na u|^2 + \nu |\div u|^2 + P |\div u| \right) dx \\
& \le C \int \theta \left( |\na u|^2 + \nu |\div u|^2 + \nu^{-1} |P|^2 \right) dx,
\ea\ee
which gives (\ref{fb002}) and completes the proof of Lemma \ref{fbl2}.
\end{proof}

\begin{lemma}\la{fbl3}
There exist positive constants $\de_1$ and $C$ depending only on
$\mu$, $E_0$, $M_0$, $\| \n_0 \|_{L^\infty}$, $\| u_0 \|_{L^2}$, and $\| \sqrt{\n_0} \theta_0 \|_{L^2}$ such that
\be\la{fb03}\ba
& \frac{d}{dt} \left( \| \sqrt{\n} \dot{u} \|_{L^2}^2 + 2 \int G \p_i u \cdot \na u^i dx + 2 \int_{\p \OM} \chi G|u|^2 ds \right)
+ \de_1 \left( \| \na \dot{u} \|_{L^2}^2 + \nu \| \dot{\div u} \|^2_{L^2} \right) \\
& \le \frac{C}{\nu} \| \sqrt{\n} \dot{\theta} \|_{L^2}^2
+ C \| \sqrt{\n} \dot{u} \|_{L^2}^2 \| \na u \|_{L^2}^2
+ C \left( \| \na u \|_{L^4}^4 + \nu \| \div u \|_{L^4}^4 + \| P \div u \|_{L^2}^2 + \| \na u \|_{L^2}^2 \right).
\ea\ee
\end{lemma}
\begin{proof}
First, applying the operator $ \dot u^j[\pa/\pa t+\div(u\cdot)]$ to $ (\ref{fb21})^j$, summing with respect to $j$, integrating by parts over $\OM$, and using (\ref{yjybjtj}), we derive
\be\la{fb31}\ba
\frac{d}{dt}\left(\frac{1}{2}\int\rho|\dot{u}|^2dx \right)
& = \int \bigg( {\dot{u}}\cdot \nabla G_t +{\dot{u}}^j \div(u \partial_j G) \bigg) dx \\
& \quad + \mu \int \bigg( {\dot{u}}\cdot \nabla ^\bot \omega _t 
+{\dot{u}}^j\partial _k(u^k (\nabla ^\bot \omega )_j ) \bigg) dx \\
& \triangleq I_1+I_2.
\ea\ee
Integrating by parts as in (\ref{fp32}) and using (\ref{fp33}), we derive
\be\la{fb32}\ba
I_1 & = - \int \div \dot{u} \left( \dot{G}-u \cdot \na G \right) dx
- \int u \cdot \na \dot{u}^j \p_j G dx \\
& = - \int \div \dot{u} \dot{G} dx
+ \int G \left( \na u^1 \cdot \na^\bot \dot{u}^2 + \na \dot{u}^1 \cdot \na^\bot u^2 \right) dx \\
& \quad + \int_{\p \OM} \left(G_t\dot u\cdot n - G (u\cdot\na\dot u) \cdot n \right) ds.
\ea\ee
We next estimate the boundary integral.
Since $u\cdot n=0$ and $\p_\tau n=\chi\tau$ on $\p\OM$, we have
\be\la{fb33}\ba
D_t n=(u\cdot\tau)\p_\tau n=\chi u, \quad
\dot u\cdot n=-u\cdot D_t n=-\chi|u|^2.
\ea\ee
Applying $D_t$ to the latter identity and noting that $D_t\chi=u\cdot\na\chi$, we obtain
\be\la{fb34}\ba
(D_t\dot u)\cdot n
&=D_t(\dot u\cdot n)-\dot u\cdot D_t n\\
&=-D_t(\chi|u|^2)-\chi u\cdot\dot u\\
&=-(u\cdot\na\chi)|u|^2
-2\chi u\cdot\dot u-\chi u\cdot\dot u\\
&=-(u\cdot\na\chi)|u|^2-3\chi u\cdot\dot u.
\ea\ee
It follows from the trace theorem and (\ref{fb24}) that
\be\la{fb35}\ba
&\int_{\p\OM}\left(G_t\dot u\cdot n
-G(u\cdot\na\dot u)\cdot n\right)ds\\
&=\frac{d}{dt}\int_{\p\OM}G\dot u\cdot n ds
-\int_{\p\OM}G(D_t\dot u)\cdot n ds\\
&=-\frac{d}{dt}\int_{\p\OM}\chi G|u|^2 ds
+\int_{\p\OM}G\left((u\cdot\na\chi)|u|^2
+3\chi u\cdot\dot u\right)ds\\
&\leq-\frac{d}{dt}\int_{\p\OM}\chi G|u|^2 ds
+C\|G\|_{H^1}\|u\|_{H^1}
\left(\|u\|_{H^1}^2+\|\dot u\|_{H^1}\right)\\
&\leq-\frac{d}{dt}\int_{\p\OM}\chi G|u|^2 ds
+C\left(\| \sqrt{\n} \dot{u} \|_{L^2} + \|\na u\|_{L^2}\right)\|\na u\|_{L^2}
\left(\|\na u\|_{L^2}^2+\|\dot u\|_{H^1}\right).
\ea\ee
We next estimate the first two integrals in $I_1$.
Since $u\cdot n=0$ on $\p\OM$, the integration by parts
in (\ref{fp310}) produces no boundary term.
Thus, by (\ref{fp35}) and (\ref{fp310}), we have
\be\la{fb36}\ba
- \int \div \dot{u} \dot{G} dx
& = - \nu \| \dot{\div u} \|^2_{L^2}
+ \int \dot{\div u} \left( \dot{P} - \ol{P_t} \right) dx
- \frac{d}{dt} \int G \p_i u \cdot \na u^i dx \\
& \quad + 2 \int G \left( \na u^1 \cdot \na^\bot \dot{u}^2 + \na \dot{u}^1 \cdot \na^\bot u^2 \right) dx \\
& \quad + \int G \left( 2 \div u \dot{\div u} + (\div u)^3 \right) dx.
\ea\ee
To estimate the third integral on the right-hand side, we note that
\be\la{fb37}\ba
\left(\dot u+\chi|u|^2n\right)\cdot n=0
\quad\text{on }\p\OM.
\ea\ee
Applying (\ref{bdjac01}) to $u$ and
$\dot u+\chi|u|^2n$, and using H\"older's inequality
and (\ref{fb24}), we obtain
\be\la{fb38}\ba
& \left| \int G \left( \na u^1\cdot\na^\bot\dot u^2
+ \na \dot u^1 \cdot \na^\bot u^2 \right) dx \right| \\
& \leq \left| \int G \left( \na u^1 \cdot \na^\bot (\dot u^2 + \chi |u|^2 n_2)
+ \na ( \dot u^1 + \chi|u|^2 n_1 ) \cdot \na^\bot u^2 \right) dx \right| \\
& \quad + \left| \int G \left( \na u^1 \cdot \na^\bot (\chi|u|^2 n_2)
+ \na (\chi|u|^2 n_1) \cdot \na^\bot u^2 \right) dx \right| \\
& \leq C \|G\|_{H^1} \|\na u\|_{L^2} \| \dot u + \chi |u|^2 n \|_{H^1}
+ C \| G \|_{L^4} \|\na u\|_{L^2} \| \na (\chi |u|^2 n) \|_{L^4} \\
& \leq C \left( \| \sqrt{\n} \dot{u} \|_{L^2} + \|\na u\|_{L^2} \right) \|\na u\|_{L^2}
\left( \|\dot u\|_{H^1} + \|\na u\|_{L^4}^2 \right).
\ea\ee
Proceeding as in the derivation of (\ref{fp38}) and (\ref{fp39}), we can obtain
\be\la{fb39}\ba
\| \dot{P} - \ol{P_t} \|_{L^2}^2
\le C \| \sqrt{\n} \dot{\theta} \|_{L^2}^2 + C \| P \div u \|_{L^2}^2,
\ea\ee
and
\be\la{fb310}\ba
\| G \div u \|_{L^2}^2
\le C \nu^2 \| \div u \|_{L^4}^4 + C \| P \div u \|_{L^2}^2 + C \| \div u \|_{L^2}^2.
\ea\ee
Combining (\ref{prb01}), (\ref{fb23}), (\ref{fb32}), (\ref{fb35}), (\ref{fb36}), (\ref{fb38}), (\ref{fb39}), (\ref{fb310}), and Young's inequality leads to
\be\la{fb311}\ba
I_1 & \le - \frac{\nu}{2} \| \dot{\div u} \|^2_{L^2}
+ \frac{C}{\nu} \left( \| \dot{P} - \ol{P_t} \|_{L^2}^2 + \| G \div u \|_{L^2}^2 \right)
- \frac{d}{dt} \left( \int G \p_i u \cdot \na u^i dx + \int_{\p \OM} \chi G|u|^2 ds \right) \\
& \quad + C \left( \| \sqrt{\n} \dot{u} \|_{L^2} + \|\na u\|_{L^2} \right) \|\na u\|_{L^2}
\left( \|\dot u\|_{H^1} + \|\na u\|_{L^4}^2 \right) \\
& \le - \frac{\nu}{2} \| \dot{\div u} \|^2_{L^2} + \ep \| \dot{u} \|_{H^1}^2
- \frac{d}{dt} \left( \int G \p_i u \cdot \na u^i dx + \int_{\p \OM} \chi G|u|^2 ds \right)
+ \frac{C}{\nu} \| \sqrt{\n} \dot{\theta} \|_{L^2}^2 \\
& \quad + C(\ep) \| \sqrt{\n} \dot{u} \|_{L^2}^2 \| \na u \|_{L^2}^2
+ C(\ep) \left( \| \na u \|_{L^4}^4 + \nu \| \div u \|_{L^4}^4 + \| P \div u \|_{L^2}^2 + \| \na u \|_{L^2}^2 \right).
\ea\ee

On the other hand, integrating by parts as in (\ref{fp314})
and using (\ref{fp25}), we derive
\be\la{fb312}\ba
I_2 & = - \mu \int \curl \dot u \omega_t dx
- \mu \int(u\cdot\na\dot u) \cdot \na^\bot\omega dx
+ \mu \int_{\p \OM} \omega_t \dot u \cdot \tau ds \\
& = - \mu \|\curl \dot u\|_2^2
+ \mu \int \omega \left(\p_1u\cdot\na\dot u^2 - \p_2u\cdot\na\dot u^1\right) dx \\
& \quad + \mu \int_{\p \OM} \left(\omega_t\dot u\cdot\tau -\omega(u\cdot\na\dot u)\cdot\tau\right) ds.
\ea\ee
Since $u=(u\cdot\tau)\tau$ and $\omega=-A(u\cdot\tau)$
on $\p\OM$, we have
\be\la{fb313}\ba
\omega_t\dot u\cdot\tau - \omega(u\cdot\na\dot u)\cdot\tau
&=-Au_t\cdot\dot u-\omega u\cdot\p_\tau\dot u \\
&=-A|\dot u|^2 -\omega(\p_\tau u)\cdot\dot u - \omega u\cdot\p_\tau\dot u \\
&=-A|\dot u|^2-\omega\p_\tau(u\cdot\dot u).
\ea\ee
It follows from (\ref{fb313}) and the Sobolev inequality that
\be\la{fb314}\ba
\mu \int_{\p \OM} \left(\omega_t\dot u\cdot\tau -\omega(u\cdot\na\dot u)\cdot\tau\right) ds
& = - \mu \int_{\p \OM} \left( A|\dot u|^2 + \omega\p_\tau(u\cdot\dot u) \right) ds \\
& \le - \int_{\p\OM} A(u\cdot\tau) \na^\bot(u\cdot\dot u)\cdot n ds \\
& = - \int \na \left(A(u\cdot\tau)\right) \cdot \na^\bot(u\cdot\dot u) dx \\
& \leq C \|\na u\|_{L^2} \left( \|\na u\|_{L^4} \|\dot u\|_{L^4}
+ \|u\|_{L^\infty} \|\na\dot u\|_{L^2} \right) \\
& \leq C \|\na u\|_{L^4}^2 \|\dot u\|_{H^1}.
\ea\ee
Substituting (\ref{fb314}) into (\ref{fb312}) and using H\"older's inequality, we arrive at
\be\la{fb315}\ba
I_2 \leq - \mu \| \curl \dot u \|_2^2 + C \|\na u\|_{L^4}^2 \|\dot u\|_{H^1}
\leq - \mu \| \curl \dot u \|_{L^2}^2
+ \ep \| \dot u \|_{H^1}^2 + C(\ep) \|\na u\|_{L^4}^4.
\ea\ee
Using (\ref{emdu}) and (\ref{fp34}), we get
\be\la{fb316}\ba
\| \na \dot{u} \|_{L^2}^2 \le C \| \div \dot{u} \|_{L^2}^2 + C \| \curl \dot{u} \|_{L^2}^2 + C \| \na u \|_{L^4}^4
\le C \| \dot{\div u} \|_{L^2}^2 + C \| \curl \dot{u} \|_{L^2}^2 + C \| \na u \|_{L^4}^4.
\ea\ee
Putting (\ref{fb311}) and (\ref{fb315}) into (\ref{fb31}) and using (\ref{fb316}), we derive
\be\la{fb317}\ba
& \frac{d}{dt} \left( \| \sqrt{\n} \dot{u} \|_{L^2}^2 + 2 \int G \p_i u \cdot \na u^i dx + 2 \int_{\p \OM} \chi G|u|^2 ds \right)
+ \frac{\nu}{2} \| \dot{\div u} \|^2_{L^2}
+ \mu \| \curl \dot{u} \|_{L^2}^2 \\
& \le 4 \ep \| \na \dot{u} \|_{L^2}^2
+ \frac{C}{\nu} \| \sqrt{\n} \dot{\theta} \|_{L^2}^2
+ C(\ep) \| \sqrt{\n} \dot{u} \|_{L^2}^2 \| \na u \|_{L^2}^2 \\
& \quad + C(\ep) \left( \| \na u \|_{L^4}^4 + \nu \| \div u \|_{L^4}^4 + \| P \div u \|_{L^2}^2 + \| \na u \|_{L^2}^2 \right) \\
& \le C \ep \left( \| \dot{\div u} \|_{L^2}^2 + \| \curl \dot{u} \|_{L^2}^2 \right)
+ \frac{C}{\nu} \| \sqrt{\n} \dot{\theta} \|_{L^2}^2
+ C(\ep) \| \sqrt{\n} \dot{u} \|_{L^2}^2 \| \na u \|_{L^2}^2 \\
& \quad + C(\ep) \left( \| \na u \|_{L^4}^4 + \nu \| \div u \|_{L^4}^4 + \| P \div u \|_{L^2}^2 + \| \na u \|_{L^2}^2 \right).
\ea\ee
Taking $\ep>0$ sufficiently small in (\ref{fb317}) ensures that there exists $\de_1>0$ such that (\ref{fb03}) holds.
This completes the proof of Lemma \ref{fbl3}.
\end{proof}

\begin{lemma}\la{fbl4}
For any $0 < \ep \le 1$, there exists a positive constant $C(\ep)$ depending only on
$\ep$, $\mu$, $E_0$, $M_0$, $\| \n_0 \|_{L^\infty}$, $\| u_0 \|_{L^2}$, and $\| \sqrt{\n_0} \theta_0 \|_{L^2}$ such that
\be\la{fb04}\ba
& \frac{d}{dt} \int \left( \frac{1}{2} |\na \theta|^2 - \theta Q \right) dx
+ \frac{1}{2} \int \n |\dot{\theta}|^2 dx \\
& \le \ep \left( \| \na \dot{u} \|_{L^2}^2 + \nu \|\dot{\div u}\|_{L^2}^2 \right)
+ C(\ep) \int \theta^2 \left( |\na u|^2 + \lam (\div u)^2 \right) dx \\
& \quad + C(\ep) \left( \| \na u \|_{L^2}^2 \| \na \theta \|_{L^2}^2 + \| \na u \|_{L^4}^4 + \nu^2 \| \div u \|_{L^4}^4 + \| P \div u \|_{L^2}^2 \right).
\ea\ee
There exists a positive constant $C$ depending only on
$\mu$, $E_0$, $M_0$, $\| \n_0 \|_{L^\infty}$, $\| u_0 \|_{L^2}$, and $\| \sqrt{\n_0} \theta_0 \|_{L^2}$ such that
\be\la{fb05}\ba
\frac{d}{dt} \| \sqrt{\n} \dot{\theta} \|_{L^2}^2 + \| \na \dot{\theta} \|_{L^2}^2
& \le C \| \sqrt{\n} \dot{\theta} \|_{L^2}^2
+ C \| \na u \|_{L^4}^2 \left( \| \na u \|_{L^4}^4 + \nu^2 \| \div u \|_{L^4}^4 + \| P \div u \|_{L^2}^2 \right) \\
& \quad + C \left( \| \na \dot{u} \|_{L^2}^2 + \nu \| \dot{\div u} \|_{L^2}^2 + \| \sqrt{\n} \dot{\theta} \|_{L^2}^2 \right) \left( \| \na u \|_{L^4}^2 + \nu \| \div u \|_{L^4}^2 + \nu^{-1} \| P \|_{L^4}^2 \right).
\ea\ee
\end{lemma}
\begin{proof}
First, using (\ref{yjybjtj}) and (\ref{prb01}), and adapting the arguments as in Lemma \ref{fpl4}, we can derive (\ref{fb04}).

On the other hand, applying $\p_t + \div(u \cdot)$ to $(\ref{fns})_3$ and using $(\ref{fns})_1$, we obtain
\be\la{fb41}\ba
& \n (\p_t \dot{\theta} + u \cdot \na \dot{\theta}) - \Delta \dot{\theta} \\
& = \p_i \left( \div u \p_i \theta - (\p_i u^j + \p_j u^i) \p_j \theta \right) \\
& \quad + 2\mu(\p_i u^j + \p_j u^i)(\p_i \dot{u}^j - \p_i u^k \p_k u^j) + 2 \lambda \div u \dot{\div u} \\
& \quad + \lambda (\div u)^3 + 2\mu |D(u)|^2 \div u
- P \dot{\div u} - R \n \dot{\theta} \div u.
\ea\ee

Multiplying (\ref{fb41}) by $\dot\theta$, integrating by parts over $\OM$, and using the boundary conditions (\ref{yjybjtj}), we obtain the following boundary integrals:
\be\la{fb42}\ba
&\int_{\p\OM}\dot\theta\,\p_n\dot\theta\,ds
+\int_{\p\OM}\dot\theta
\left(\div u\,\p_n\theta
-(\p_i u^j+\p_j u^i)\p_j\theta\,n_i\right)ds\\
&=\int_{\p\OM}\dot\theta
\left(\p_n\dot\theta-2(D(u)n)\cdot\na\theta\right)ds.
\ea\ee

We claim that
\be\la{fb43}\ba
\p_n\dot\theta=2(D(u)n)\cdot\na\theta
\quad\text{on }\p\OM.
\ea\ee
Indeed, since $\p_n\theta_t=\p_t(\p_n\theta)=0$, we have
\be\la{fb44}\ba
\p_n \dot \theta
= \p_n \left(\theta_t+u\cdot\na\theta\right)
= \p_n u\cdot\na\theta+u\cdot\p_n\na\theta.
\ea\ee
Noting that $u\cdot n=\p_n\theta=0$ on $\p\OM$, we obtain
\be\la{fb45}\ba
u=(u\cdot\tau)\tau, \quad \na\theta=(\p_\tau\theta)\tau,
\ea\ee
which implies that
\be\la{fb46}\ba
\p_n u\cdot\na\theta
= (\p_n u\cdot\tau)\p_\tau\theta, \quad
u\cdot\p_n\na\theta
= (u\cdot\tau)(\p_n\na\theta\cdot\tau).
\ea\ee
Moreover, by the symmetry of $\na^2\theta$ and the fact that
$\p_\tau n=\chi\tau$, we have
\be\la{fb47}\ba
\p_n\na\theta\cdot\tau
=\p_\tau\na\theta\cdot n
=\p_\tau(\na\theta\cdot n)-\na\theta\cdot\p_\tau n
=-\chi\p_\tau\theta.
\ea\ee
It follows from (\ref{fb44}), (\ref{fb45}), (\ref{fb46}), (\ref{fb44}), (\ref{fb16}), and (\ref{fb17}) that
\be\la{fb48}\ba
\p_n\dot\theta
& = (\p_n u\cdot\tau)\p_\tau\theta + (u \cdot \tau) \tau \cdot \p_n \na \theta
= (\p_n u\cdot\tau)\p_\tau\theta - \chi(u\cdot\tau)\p_\tau\theta \\
& =2(D(u)n)\cdot\tau \p_\tau\theta
=2(D(u)n)\cdot\na\theta,
\ea\ee
This proves (\ref{fb43}).
Thus, the boundary integrals cancel, and (\ref{fb05}) follows by the same arguments as in the proof of Lemma~\ref{fpl5}.
\end{proof}

Using the a priori estimates established in Lemmas \ref{fbl1}-\ref{fbl4} and following the arguments similar to those in Section 3, we can prove Proposition \ref{prob1}.
Moreover, following arguments similar to those in Lemmas \ref{ltpl8} and \ref{hpl1}, we can derive the exponential decay estimates (\ref{th22}) and higher-order derivative estimates (\ref{hp01}) and (\ref{hp001}).
The details are omitted.

\section{A priori estimates on $\rr$}

In this section, we establish essential a priori estimates in the whole space $\OM=\rr$.

We set
\be\la{qkjgw}\ba
\hat{G} \triangleq \nu \div u - (P-R),
\ea\ee
and
\be\la{qkjb1}\ba
B_1^2 \triangleq e + \frac{1}{\nu} \| \hat{G} \|_{L^2}^2 + \mu \| \o \|_{L^2}^2 + \frac{R(1+R)}{\nu} \| \sqrt{\n} u \|_{L^2}^2.
\ea\ee

\begin{proposition}\label{proc1}
Let $(\rho,u,\theta)$ be a strong solution on $\rr \times [0,T]$.
There exist constants $N>1$ and $\nu_3>0$ depending only on
$\mu$, $E_0$, $\| \n_0 \|_{L^\infty}$, $\| \n_0 - 1 \|_{L^2}$, $\| u_0 \|_{H^1}$, and $\| \sqrt{\n_0} (\theta_0-1) \|_{L^2}$
such that if $(\n,u,\theta)$ satisfies, for $\tau_\nu = \nu^{-8}$,
\be\label{prc01}\ba
\sup_{0\leq t\leq T} \|\rho(t)\|_\infty \leq 2 \left(1 + \| \n_0 \|_{L^\infty} \right), \quad \sup_{\tau_\nu \leq t \leq T} \|\theta(t)\|_\infty\leq \nu^{N},
\ea\ee
then
\be\label{prc02}\ba
\sup_{0\leq t\leq T} \|\rho(t)\|_\infty \leq \frac32 \left(1 + \| \n_0 \|_{L^\infty} \right), \quad \sup_{\tau_\nu\leq t\leq T} \|\theta(t)\|_\infty\leq \frac12 \nu^{N},
\ea\ee
provided that $\nu \ge \nu_3$.

Under the same assumptions, for any $\delta>0$ there exists a positive constant $C_\delta$ such that, whenever $\tau_\nu+\delta\le T$,
\be\label{prc03}\ba
 \sup_{\tau_\nu+\delta\le t\le T}\|\theta(t)\|_\infty
 \le C_\delta.
\ea\ee
There also exist positive constants $T_{w}$ and $\theta_*$ such that, whenever
$T\ge T_{w}$,
\be\label{prc04}\ba
\theta(t,x)\ge \theta_*
\quad \textnormal{ for all } (t,x) \in[T_{w},T] \times \OM.
\ea\ee
\end{proposition}

\begin{lemma}\la{fcl1}
There exists a positive constant $C$ depending only on
$\mu$, $E_0$, $\| \n_0 \|_{L^\infty}$, $\| \n_0 - 1 \|_{L^2}$, $\| u_0 \|_{L^2}$, and $\| \sqrt{\n_0} (\theta_0-1) \|_{L^2}$
such that
\be\ba\la{fc01}
\sup_{0 \leq t \leq T} \int \left( \rho |u|^2 + |\n-1|^2 \right) dx
+ \int_0^T \int \left( \frac{Q}{\theta} + |\na \log \theta|^2 \right) dx dt \le C,
\ea\ee
and for any $t \in [0,T]$,
\be\la{fc01a}\ba
\| \theta - 1 \|_{H^1} \le C \left( 1 + \| \na \theta \|_{L^2} \right).
\ea\ee
There exists a positive constant $C$ depending only on
$\mu$, $E_0$, $M_0$, $\| \n_0 \|_{L^\infty}$, $\| u_0 \|_{L^2}$, and $\| \sqrt{\n_0} \theta_0 \|_{L^2}$ such that for any $2 \le p < \infty$ and $t \in [0,T]$,
\be\la{fc01b}\ba
\| P - R \|_{L^2} \le C \left( 1 + \| \sqrt{\n} (\theta-1) \|_{L^2} \right), \quad
\| P - R \|_{L^p} \le C \sqrt{p} \left( 1 + \| \na \theta \|_{L^2} \right).
\ea\ee
Moreover, for any $v\in H^1(\rr)$ and $2\leq p<\infty$, it holds that
\begin{equation}\label{fc001}
\|v\|_{L^p} \leq C \left( \|\sqrt{\n} v\|_{L^2} + \|\na v\|_{L^2} \right).
\end{equation}
\end{lemma}
\begin{proof}
First, it follows from $(\ref{fns})_1$ that
\be\la{fc11}\ba
\p_t(\n\log\n-\n+1)
+\div\left((\n\log\n-\n+1)u\right)=-(\n-1)\div u,
\ea\ee
which yields
\be\la{fc12}\ba
\frac{d}{dt} \int (\n\log\n-\n+1) dx = - \int (\n-1) \div u dx.
\ea\ee
Multiplying $(\ref{fns})_2$ by $u$ and integrating by parts over $\rr$, we arrive at
\be\la{fc13}\ba
\frac{d}{dt} \int \frac12 \n |u|^2 dx + \int \left( \mu |\na u|^2 + (\mu+\lam) (\div u)^2 \right) dx = \int (P-R) \div u dx.
\ea\ee
On the other hand, multiplying $(\ref{fns})_3$ by
$1-\theta^{-1}$, integrating by parts over $\rr$, and using
$(\ref{fns})_1$, we obtain
\be\la{fc14}\ba
\frac{d}{dt} \int\n(\theta-\log\theta-1) dx
+\int\left(\frac{Q}{\theta}+|\na\log\theta|^2\right)dx
=\int Q dx - R \int \n (\theta-1) \div u dx.
\ea\ee
Noting that
\be\la{fc14a}\ba
P-R=R(\n-1)+R\n (\theta-1),
\ea\ee
and
\be\la{fc14b}\ba
\int \left( \mu |\na u|^2 + (\mu+\lam) (\div u)^2 \right) dx
= \int \left( 2\mu |D(u)|^2 + \lam (\div u)^2 \right) dx,
\ea\ee
we obtain from
(\ref{fc12}), (\ref{fc13}), and (\ref{fc14}) that
\be\la{fc15}\ba
&\frac{d}{dt}\int\left(
\frac12\n|u|^2+\n(\theta-\log\theta-1)
+R(\n\log\n-\n+1)\right)dx\\
&\quad+\int\left(\frac{Q}{\theta}
+|\na\log\theta|^2\right)dx=0.
\ea\ee
Integrating (\ref{fc15}) over $(0,t)$ gives
\be\la{fc16}\ba
& \int \left( \frac12 \rho|u|^2 + \rho (\theta-\log\theta-1) + R (\rho \log \rho - \rho + 1) \right) dx \\
& + \int_0^t \int \left( \frac{2 \mu |D(u)|^2 + \lam (\div u)^2}{\theta} + |\na \log \theta|^2 \right) dx ds = E_0.
\ea\ee
Direct calculations show that
\be\la{fc17}\ba
\rho\log \rho-\rho+1 & = (\rho-1)^2 \int_0^1 \frac{1-s}{s(\rho-1)+1} ds \\
& \ge \frac{(\rho-1)^2}{2 \| \n_0 \|_{L^\infty}} \int_0^1 (1-s) ds
= \frac{(\rho-1)^2}{4 \| \n_0 \|_{L^\infty}},
\ea\ee
and
\be\la{fc18}\ba
\theta-1-\log \theta & = (\theta-1)^2 \int_0^1 \frac{s}{s(\theta-1)+1} ds \\
& \ge \frac{1}{4} (\theta-1)^2 \chi_{(\theta \le 2)} + \frac{1}{4} (\theta-1) \chi_{(\theta>2)}.
\ea\ee
Combining (\ref{fc16}), (\ref{fc17}), and (\ref{fc18}) leads to
\be\la{fc19}\ba
& \sup_{0 \le t \le T} \int \left( \n |u|^2 + (\n-1)^2 + \n (\theta-1)^2 1_{(\theta \le 2)}
+ \n (\theta-1) 1_{(\theta>2)} \right) dx
\le C.
\ea\ee
This, combined with (\ref{fc16}), gives (\ref{fc01}).

Moreover, by (\ref{wp01}) and (\ref{fc19}), we have
\be\la{fc110}\ba
\| \theta - 1 \|_{L^2}^2
\le C \int \left( \n (\theta-1)^2 1_{(\theta \le 2)} + |\na \theta|^2 \right) dx \le C + C \| \na \theta \|_{L^2}^2,
\ea\ee
which yields (\ref{fc01a}).

From (\ref{fc14a}), (\ref{prc01}), (\ref{fc19}), (\ref{fc110}), and (\ref{gn11}), we deduce that (\ref{fc01b}) holds.
Using (\ref{wp01}) and (\ref{fc19}), we obtain (\ref{fc001}) and complete the proof of Lemma \ref{fcl1}.
\end{proof}

\begin{lemma}\la{fcl2}
There exists a positive constant $C$ depending only on
$\mu$, $E_0$, $\| \n_0 \|_{L^\infty}$, $\| \n_0 - 1 \|_{L^2}$, $\| u_0 \|_{L^2}$, and $\| \sqrt{\n_0} (\theta_0-1) \|_{L^2}$
such that
\be\la{fc02}\ba
\frac{d}{dt} B_1^2 + \| \sqrt{\n} \dot{u} \|_{L^2}^2
& \le \frac{C}{\nu^2} \| \na \theta \|_{L^2}^2 + C A_1^2 \| \na u \|_{L^2}^2 + C \| \na u \|_{L^2}^4,
\ea\ee
and
\be\la{fc002}\ba
\frac{d}{dt} \| \sqrt{\n} (\theta-1) \|_{L^2}^2 + 2 \| \na \theta \|_{L^2}^2
\le C \int |\theta-1| \left( |\na u|^2 + \nu |\div u|^2 + P |\div u| \right) dx.
\ea\ee
\end{lemma}
\begin{proof}
First, we use (\ref{qkjgw}) to rewrite $(\ref{fns})_2$ as
\be\la{fc21}\ba
\n\dot{u} = \na \hat{G} + \mu\na^{\bot}\o,
\ea\ee
which implies that $\hat{G}$ and $\o$ satisfy the following elliptic system
\be\la{fc22}\ba
\Delta \hat{G} = \div (\n \dot{u}), \quad \mu \Delta \o = \na^\bot \cdot (\n \dot{u}).
\ea\ee
Standard elliptic estimates show that for any $1<p<\infty$,
\be\la{fc23}\ba
\| \na \hat{G} \|_{L^p} + \| \na \o \|_{L^p} \le C(p,\mu) \| \n \dot{u} \|_{L^p}.
\ea\ee
Multiplying $(\ref{fns})_2$ by $2 \dot{u}$, integrating by parts over $\rr$, and using $(\ref{fns})_3$, we derive
\be\la{fc24}\ba
& \frac{d}{dt} \left( \mu \| \o \|^2_{L^2} + \frac{1}{\nu} \| \hat{G} \|^2_{L^2} \right)
+ 2 \| \sqrt{\n} \dot{u} \|_{L^2}^2 \\
& = - \int \left( \mu \o^2 + \frac{1+2R}{\nu} \hat{G}^2 \right) \div u dx
- \left( 4+\frac{8R\mu}{\nu} \right) \int \hat{G} \nabla u^1 \cdot\nabla^{\perp}u^2 dx \\
& \quad + \frac{2 R(1+R)}{\nu} \int \hat{G} \div u dx
+ \frac{2R}{\nu} \int \na \theta \cdot \na \hat{G} dx
- \frac{2R\mu}{\nu} \int \hat{G} \o^2 dx = \sum_{i=1}^5 J_i.
\ea\ee
Using (\ref{fc23}) and adapting the arguments as in Lemma \ref{fcl2}, we can obtain
\be\la{fc25}\ba
|J_1| + |J_2| + |J_4| + |J_5|
\le \| \sqrt{\n} \dot{u} \|_{L^2}^2 + \frac{C}{\nu^2} \| \na \theta \|_{L^2}^2 + C B_1^2 \| \na u \|_{L^2}^2 + C \| \na u \|_{L^2}^4.
\ea\ee
Moreover, by (\ref{qkjgw}), (\ref{fc13}), and integration by parts, we have
\be\la{fc26}\ba
\int \hat G \div u dx & = \nu \| \div u \|_{L^2}^2 - \int (P-R) \div u dx \\
& = \nu \| \div u \|_{L^2}^2 - \frac{d}{dt} \int \frac12 \n |u|^2 dx - \int \left( \mu |\na u|^2 + (\mu+\lam) (\div u)^2 \right) dx \\
& = - \frac{d}{dt} \int \frac12 \n |u|^2 dx - \mu \| \o \|_{L^2}^2.
\ea\ee
Combining (\ref{fc24}), (\ref{fc25}), and (\ref{fc26}) leads to
\be\la{fc27}\ba
\frac{d}{dt} B_1^2 + \| \sqrt{\n} \dot{u} \|_{L^2}^2
& \le \frac{C}{\nu^2} \| \na \theta \|_{L^2}^2 + C A_1^2 \| \na u \|_{L^2}^2 + C \| \na u \|_{L^2}^4,
\ea\ee
which yields (\ref{fc02}).

In addition, we rewrite $(\ref{fns})_3$ as
\be\la{fc28}\ba
\n ( (\theta-1)_t + u \cdot \na (\theta-1) ) - \Delta (\theta-1) = 2\mu |D(u)|^2 + \lambda(\div u)^2 - P \div u.
\ea\ee
Multiplying (\ref{fc28}) by $2(\theta-1)$ and integrating by parts over $\rr$, we arrive at
\be\la{fc29}\ba
\frac{d}{dt} \| \sqrt{\n} (\theta-1) \|_{L^2}^2 + 2 \| \na \theta \|_{L^2}^2
& = 2 \int (\theta-1) \left( Q - P \div u \right) dx \\
& \le C \int |\theta-1| \left( |\na u|^2 + \nu |\div u|^2 + P |\div u| \right) dx.
\ea\ee
This gives (\ref{fc002}) and completes the proof of Lemma \ref{fcl2}.
\end{proof}

Using (\ref{fc23}) and adapting the arguments as in Lemmas \ref{fpl3} and \ref{fpl4}, we can obtain the following estimates.

\begin{lemma}\la{fcl3}
There exist positive constants $\de_2$ and $C$ depending only on
$\mu$, $E_0$, $\| \n_0 \|_{L^\infty}$, $\| \n_0 - 1 \|_{L^2}$, $\| u_0 \|_{L^2}$, and $\| \sqrt{\n_0} (\theta_0-1) \|_{L^2}$
such that
\be\la{fc03}\ba
& \frac{d}{dt} \left( \| \sqrt{\n} \dot{u} \|_{L^2}^2 + 2 \int G \p_i u \cdot \na u^i dx \right)
+ \de_2 \left( \| \na \dot{u} \|_{L^2}^2 + \nu \| \dot{\div u} \|^2_{L^2} \right) \\
& \le \frac{C}{\nu} \| \sqrt{\n} \dot{\theta} \|_{L^2}^2
+ C \| \sqrt{\n} \dot{u} \|_{L^2}^2 \| \na u \|_{L^2}^2
+ C \left( \| \na u \|_{L^4}^4 + \nu \| \div u \|_{L^4}^4 + \| P \div u \|_{L^2}^2 + \| \na u \|_{L^2}^2 \right).
\ea\ee
For any $0 < \ep \le 1$, there exists a positive constant $C(\ep)$ depending only on
$\ep$, $\mu$, $E_0$, $M_0$, $\| \n_0 \|_{L^\infty}$, $\| u_0 \|_{L^2}$, and $\| \sqrt{\n_0} \theta_0 \|_{L^2}$ such that
\be\la{fc04}\ba
& \frac{d}{dt} \int \left( \frac{1}{2} |\na \theta|^2 - \theta Q \right) dx
+ \frac{1}{2} \int \n |\dot{\theta}|^2 dx \\
& \le \ep \left( \| \na \dot{u} \|_{L^2}^2 + \nu \|\dot{\div u}\|_{L^2}^2 \right)
+ C(\ep) \int \theta^2 \left( |\na u|^2 + \lam (\div u)^2 \right) dx \\
& \quad + C(\ep) \left( \| \na u \|_{L^2}^2 \| \na \theta \|_{L^2}^2 + \| \na u \|_{L^4}^4 + \nu^2 \| \div u \|_{L^4}^4 + \| P \div u \|_{L^2}^2 \right).
\ea\ee
\end{lemma}

\begin{lemma}\la{fcl4}
There exists a positive constant $C$ depending only on
$\mu$, $E_0$, $\| \n_0 \|_{L^\infty}$, $\| \n_0 - 1 \|_{L^2}$, $\| u_0 \|_{L^2}$, and $\| \sqrt{\n_0} (\theta_0-1) \|_{L^2}$
such that
\be\la{fc05}\ba
& \frac{d}{dt} \| \sqrt{\n} \dot{\theta} \|_{L^2}^2 + \| \na \dot{\theta} \|_{L^2}^2 \\
& \le C \| \sqrt{\n} \dot{\theta} \|_{L^2}^2
+ C \| \na u \|_{L^4}^2 \left( \| \na u \|_{L^4}^4 + \nu^2 \| \div u \|_{L^4}^4 + \| P \div u \|_{L^2}^2 \right) \\
& \quad + C \left( \| \na \dot{u} \|_{L^2}^2 + \nu \| \dot{\div u} \|_{L^2}^2 + \| \sqrt{\n} \dot{\theta} \|_{L^2}^2 \right)
\left( 1 + \| \na u \|_{L^4}^2 + \nu \| \div u \|_{L^4}^2 + \nu^{-1} \| P-R \|_{L^4}^2 \right).
\ea\ee
\end{lemma}
\begin{proof}
It follows from Young's inequality and H\"older's inequality that for any $\ep>0$,
\be\la{fc51}\ba
\left| \int P \dot{\div u} \dot \theta dx \right|
& \le \left| \int (P-R) \dot{\div u} \dot \theta dx \right|
+ R \left| \int \dot{\div u} \dot \theta dx \right| \\
& \le C \| P-R \|_{L^4} \| \dot{\div u} \|_{L^2} \| \dot \theta \|_{L^4}
+ C \| \dot{\div u} \|_{L^2} \| \dot \theta \|_{L^2} \\
& \le C \left( \| P-R \|_{L^4} \| \dot{\div u} \|_{L^2} + \| \dot{\div u} \|_{L^2} \right)
\left( \| \sqrt{\n} \dot \theta \|_{L^2} + \| \na \dot \theta \|_{L^2} \right) \\
& \le \ep \| \na \dot \theta \|_{L^2}^2 + C \| \sqrt{\n} \dot \theta \|_{L^2}^2
+ C(\ep) \left( \| P-R \|_{L^4}^2 \| \dot{\div u} \|_{L^2}^2 + \| \dot{\div u} \|_{L^2}^2 \right).
\ea\ee
Using (\ref{fc51}) and arguing the arguments in Lemma \ref{fpl5}, we can derive (\ref{fc05}).
\end{proof}

In view of Lemmas \ref{fcl1}--\ref{fcl4} and adapting the arguments similar to those in Section 3, we can obtain Proposition \ref{proc1}.

Finally, by virtue of (\ref{fc01a}) and arguing as in Subsection 3.4, we can establish the following higher-order estimates.

\begin{lemma}\la{hcl1}
There exists a positive constant $C$ depending only on
$T$, $\mu$, $\lambda$, $q$, $E_0$, $\| \n_0 \|_{L^\infty}$, $\| \n_0 - 1 \|_{L^2}$, $\| \na \n_0 \|_{L^{2} \cap L^{q}}$, $\| u_0 \|_{H^1}$, and $\| \sqrt{\n_0} (\theta_0-1) \|_{L^2}$
such that
\be\ba\la{hc01}
& \sup_{0 \le t \le T} \left( \| \na \n \|_{L^2 \cap L^{q}} + \| \n_t \|_{L^2} + \| u \|_{H^1} + t \| \na^2 u \|_{L^2}^2 + t \| \sqrt{\n} u_t \|_{L^2}^2 \right) \\
& + \int_0^T \left( \| \na^2 u \|_{L^2}^2 + \| \na^2 u \|_{L^q}^{\frac{q+1}{q}} + t \| \nabla^2 u \|_{L^q}^2 + \| \n_t \|_{L^q}^{\frac{q+1}{q}} + \| \sqrt{\n} u_t \|^2_{L^2} + t \|u_t\|_{H^1}^2  \right) dt
\le C,
\ea\ee
and
\be\la{hc001}\ba
& \sup_{0 \le t \le T} \left( t \| \na \theta \|_{L^2}^2 + t^2 \| \na^2 \theta \|_{L^2}^2 + t^2 \| \sqrt{\n} \theta_t \|_{L^2}^2 \right) \\
& + \int_0^T \left( \| \na \theta \|_{L^2}^2 + t \| \sqrt{\n} \theta_t \|_{L^2}^2 + t \| \na^2 \theta \|_{L^2}^2 + t^2 \|\nabla \theta_t\|_{L^2}^2 + t^2 \| \na^3 \theta \|_{L^2}^2 \right) dt \le C.
\ea\ee
\end{lemma}

\section{Proofs of Theorems \ref{th1}--\ref{th4}}

In this section, we prove our main results, Theorems \ref{th1}--\ref{th4}.

\subsection{Proofs of Theorems \ref{th1}--\ref{th3}}

We first prove the following proposition for the periodic problem with the initial density and temperature bounded away from zero.

\begin{proposition}\la{proczx}
Let the initial data satisfy \eqref{th11} and
\be\la{pczx01}
\inf_{x \in \T^2} \rho_0 > 0, \quad
\inf_{x \in \T^2} \theta_0 > 0.
\ee
Then, for $\nu\ge\nu_1$ as in Proposition~\ref{prop1}, the problem
\eqref{fns}, \eqref{cztj}, \eqref{zqbjtj} has a unique global strong
solution satisfying \eqref{th12}.
\end{proposition}

\begin{proof}
First, by Lemma \ref{lct}, there exists a unique strong solution $(\rho,u,\theta)$ on $\T^2\times[0,T_0]$ for some $T_0>0$.
Let $T^*$ be its maximal time of existence.

Since $\rho\in C([0,T_0];W^{1,q})$ and $q>2$, (\ref{pr01}) holds
for some $0<T<\min\{T_0,\tau_\nu\}$, the second bound being void
for $T<\tau_\nu$. Set
\be\la{pczx1}
 T_1=\sup\{T\in(0,T^*)\mid (\ref{pr01})\text{ holds on }[0,T]\}.
\ee
We claim that $T_1=T^*$. Otherwise, Proposition~\ref{prop1} gives
(\ref{pr02}) for every $T<T_1$. If $T_1=\tau_\nu$, letting
$T\uparrow\tau_\nu$ in (\ref{tp04}) and using (\ref{fp01a}) yield
\begin{equation*}
 \|\theta(\tau_\nu)\|_\infty
 \le C(1+\|\na^2\theta(\tau_\nu)\|_2)
 \le C(1+\nu^{1/2}\tau_\nu^{-1})\le\tfrac12\nu^N
\end{equation*}
by (\ref{ltp56a}), provided that $\nu_1$ is sufficiently large.
Hence, by the continuity of $\rho$ and $\theta$, (\ref{pr01}) holds
on $[0,T_1+\varepsilon]$ for some $\varepsilon>0$, contradicting
(\ref{pczx1}).

Finally, we claim that
\be\la{pczx2}\ba
T^*=\infty.
\ea\ee
Otherwise, $T^*<\infty$.
Then Proposition~\ref{prop1} implies that \eqref{pr02} holds for $T=T^*$.
From \eqref{hp01} and \eqref{hp001}, we conclude that
\be\nonumber\ba
(\n,u,\theta)(x,T^*) = \lim_{t \to T^*}(\n,u,\theta)(x,t)
\ea\ee
satisfies \eqref{th11}.
Hence, we may take $(\n,u,\theta)(x,T^*)$ as the initial data, and Lemma~\ref{lct} shows that there exists some $T^{**}>T^*$ such that
\eqref{pr01} holds for $T=T^{**}$.
This contradicts \eqref{pczx1}, thereby proving \eqref{pczx2}.
The uniqueness of $(\n,u,\theta)$ satisfying \eqref{th12} follows from arguments similar to those in \cite{ChoKim2006}.
This completes the proof of Proposition~\ref{proczx}.
\end{proof}

\noindent\textbf{Proof of Theorem \ref{th1}}.
Let $(\n_0,u_0,\theta_0)$  be the initial data in Theorem \ref{th1}, satisfying (\ref{th11}).
For any $\ep \in (0,1)$, we set
\be\la{czbj1}\ba
 \rho_0^\varepsilon=\frac{\rho_0+\varepsilon}{1+\varepsilon},
 \qquad u_0^\varepsilon=u_0,\qquad
 \theta_0^\varepsilon=
 \frac{\rho_0\theta_0+\varepsilon}{\rho_0+\varepsilon},
\ea\ee
which together with (\ref{th11}) implies
\be\la{czbj2}\ba
0 < \frac{\ep}{1+\ep} \le \n_0^\ep \le \| \n_0 \|_{L^\infty}+1,\quad
\theta_0^\ep \ge \frac{\ep}{\| \n_0 \|_{L^\infty}+\ep} > 0.
\ea\ee

For any nonnegative convex function $\Phi$ on $(0,\infty)$, we have
\be\nonumber\ba
 \rho_0^\varepsilon\Phi(\theta_0^\varepsilon)
 \le\frac{\rho_0\Phi(\theta_0)+\varepsilon\Phi(1)}
 {1+\varepsilon}.
\ea\ee
Taking $\Phi(z)=z^2$ and $z-\log z-1$, respectively, and using
the convexity of $z\log z-z+1$ and dominated convergence theorem, we obtain as $\ep \to 0$,
\be\la{czbj3}\ba
\| \rho_0^\varepsilon - \rho_0 \|_{W^{1,q}} + \| \sqrt{\rho_0^\varepsilon} \theta_0^\varepsilon - \sqrt{\rho_0} \theta_0 \|_{L^2} \to 0,\quad
M_0^\varepsilon \to M_0, \quad E_0^\varepsilon \to E_0.
\ea\ee
Thus $N$ and $\nu_1$ can be chosen independently of $\varepsilon$
sufficiently small. By Proposition~\ref{proczx}, for $\nu\ge\nu_1$
there exists a global strong solution
$(\rho^\varepsilon,u^\varepsilon,\theta^\varepsilon)$ satisfying
(\ref{hp01}) and (\ref{hp001}) uniformly in $\varepsilon$.
Passing to the limit as $\ep \rightarrow 0$ and applying standard compactness arguments (see \cite{HuangLi2018}), we conclude that the problem (\ref{fns})--(\ref{zqbjtj}) has a global strong solution $(\n,u,\theta)$ satisfying (\ref{th12}).
The uniqueness of the classical solution $(\n,u)$ satisfying (\ref{th12}) follows from arguments analogous to those in \cite{ChoKim2006}.

\noindent\textbf{Proofs of Theorems~\ref{th2} and~\ref{th3}.}
With the a priori estimates established in Sections~4 and~5
at hand, the global existence and uniqueness of strong solutions
in bounded domains and in $\mathbb R^2$ can be established
by arguments similar to those used in the proof of
Theorem~\ref{th1}. Thus, we omit the details.

It remains to establish the large-time behavior
\eqref{th33} of the global strong solution obtained in
Theorem~\ref{th3}.

First, by Proposition~\ref{proc1}, \eqref{fc01}, \eqref{fc23}, and the estimates in Section~5
corresponding to \eqref{ltp03c} and \eqref{ltp04b},
we have, for any $2\leq q<\infty$,
\begin{equation}\label{as:regular}
\begin{aligned}
&\sup_{t\geq2}\left(
\|\rho-1\|_{L^2\cap L^\infty}
+\|u\|_{W^{1,q}}
+\|\theta-1\|_{H^2}
+\|\hat G\|_{H^1}
\right)\\
&\quad+\sup_{t\geq2}\int_t^{t+1}
\left(\|\nabla\dot u\|_{L^2}^2
+\|\nabla\dot\theta\|_{L^2}^2\right)ds
\leq C(q).
\end{aligned}
\end{equation}
Moreover, it follows from \eqref{fc01} and \eqref{fc23} that
\begin{equation}\label{as:tail}
\int_2^\infty\left(
\|\nabla u\|_{L^2}^2
+\|\nabla\theta\|_{L^2}^2
+\|\nabla\hat G\|_{L^2}^2
\right)dt\leq C.
\end{equation}
Thus, by the Gagliardo--Nirenberg inequality, we obtain
\begin{equation}\label{as:l4}
\begin{aligned}
&\int_2^\infty\left(
\|\hat G\|_{L^4}^4+\|\theta-1\|_{L^4}^4
\right)dt\\
&\leq C\int_2^\infty\left(
\|\hat G\|_{L^2}^2\|\nabla\hat G\|_{L^2}^2
+\|\theta-1\|_{L^2}^2\|\nabla\theta\|_{L^2}^2
\right)dt
\leq C.
\end{aligned}
\end{equation}

Noting that
\begin{equation*}
R(\rho-1)=\nu\div u-\hat G-R\rho(\theta-1),
\end{equation*}
we deduce from \eqref{as:regular}, H\"older's inequality,
and Young's inequality that
\begin{equation*}
\begin{aligned}
R\|\rho-1\|_{L^4}^4
&=\int(\rho-1)^3
\left(\nu\div u-\hat G-R\rho(\theta-1)\right)dx\\
&\leq \nu\|\div u\|_{L^2}\|\rho-1\|_{L^6}^3
+C\left(\|\hat G\|_{L^4}+\|\theta-1\|_{L^4}\right)
\|\rho-1\|_{L^4}^3\\
&\leq\frac R2\|\rho-1\|_{L^4}^4
+C\left(\nu^2\|\div u\|_{L^2}^2
+\|\hat G\|_{L^4}^4+\|\theta-1\|_{L^4}^4\right),
\end{aligned}
\end{equation*}
where we have used
$\|\rho-1\|_{L^6}^3
\leq\|\rho-1\|_{L^\infty}\|\rho-1\|_{L^4}^2$.
This, together with \eqref{as:tail} and \eqref{as:l4},
yields
\begin{equation}\label{as:rho4}
\int_2^\infty\|\rho-1\|_{L^4}^4dt\leq C.
\end{equation}

Multiplying $(\ref{fns})_1$ by $4(\rho-1)^3$ and integrating
by parts over $\mathbb R^2$, we obtain
\begin{equation*}
\begin{aligned}
\left|\frac{d}{dt}\|\rho-1\|_{L^4}^4\right|
&=\left|\int(3\rho+1)(\rho-1)^3\div u\,dx\right|\\
&\leq C\|\rho-1\|_{L^4}^2\|\nabla u\|_{L^2}\\
&\leq C\left(\|\rho-1\|_{L^4}^4
+\|\nabla u\|_{L^2}^2\right).
\end{aligned}
\end{equation*}
Combining this with \eqref{as:tail} and \eqref{as:rho4},
we arrive at
\begin{equation*}
\int_2^\infty\left(
\|\rho-1\|_{L^4}^4
+\left|\frac{d}{dt}\|\rho-1\|_{L^4}^4\right|
\right)dt\leq C,
\end{equation*}
which implies
\begin{equation*}
\lim_{t\to\infty}\|\rho-1\|_{L^4}=0.
\end{equation*}
Consequently, by \eqref{as:regular} and H\"older's inequality,
for any $2<p<\infty$, we have
\begin{equation}\label{as:rho}
\lim_{t\to\infty}\|\rho-1\|_{L^p}=0.
\end{equation}

On the other hand, direct calculations show that,
for $f=u^1,u^2,\theta$,
\begin{equation*}
\begin{aligned}
\frac12\frac{d}{dt}\|\nabla f\|_{L^2}^2
&=\int\nabla f\cdot\nabla
(\dot f-u\cdot\nabla f)dx\\
&=\int\left(
\nabla f\cdot\nabla\dot f
-\partial_i f\partial_i u^j\partial_j f
+\frac12|\nabla f|^2\div u
\right)dx.
\end{aligned}
\end{equation*}
Thus, setting
\begin{equation*}
F(t)\triangleq\|\nabla u\|_{L^2}^2
+\|\nabla\theta\|_{L^2}^2,
\end{equation*}
we deduce from \eqref{as:regular} and H\"older's inequality
that
\begin{equation*}
\begin{aligned}
|F'(t)|
&\leq C F(t)^{1/2}
\left(\|\nabla\dot u\|_{L^2}
+\|\nabla\dot\theta\|_{L^2}
+\|\nabla u\|_{L^4}^2
+\|\nabla\theta\|_{L^4}^2\right)\\
&\leq C F(t)^{1/2}
\left(1+\|\nabla\dot u\|_{L^2}
+\|\nabla\dot\theta\|_{L^2}\right).
\end{aligned}
\end{equation*}
It follows from \eqref{as:regular}, \eqref{as:tail},
and H\"older's inequality that
\begin{equation*}
\begin{aligned}
F(t)
&\leq\int_t^{t+1}F(s)ds
+\int_t^{t+1}|F'(s)|ds\\
&\leq\int_t^{t+1}F(s)ds
+C\left(\int_t^{t+1}F(s)ds\right)^{1/2}
\to0 \quad \text{ as } t\to\infty.
\end{aligned}
\end{equation*}
Hence
\begin{equation}\label{as:grad}
\lim_{t\to\infty}
\left(\|\nabla u\|_{L^2}
+\|\nabla\theta\|_{L^2}\right)=0.
\end{equation}
Finally, by \eqref{as:regular}, \eqref{as:grad},
H\"older's inequality, and the Gagliardo--Nirenberg inequality,
we obtain, for any $2<p<\infty$ and $2\leq q<\infty$,
\begin{equation*}
\lim_{t\to\infty}\left(
\|u\|_{L^p}+\|\theta-1\|_{L^p}
+\|\nabla u\|_{L^q}
+\|\nabla\theta\|_{L^q}
\right)=0.
\end{equation*}
This, together with \eqref{as:rho}, yields
\eqref{th33} and completes the proof.

\subsection{Proof of Theorem \ref{th4}}

In this subsection, we establish the incompressible limit result stated in Theorem \ref{th4} for three cases: the periodic case, the bounded-domain case, and the whole-space case.

We first consider the case $\Omega=\mathbb T^2$.
For any $\nu\geq\nu_1$, let $(\rho^\nu,u^\nu,\theta^\nu)$ be the
global strong solution obtained in Theorem~\ref{th1}. For simplicity,
we denote
\begin{equation*}
 d^\nu=\div u^\nu,\quad
 \omega^\nu=\curl u^\nu,\quad
 P^\nu=R\rho^\nu\theta^\nu,\quad
 G^\nu=\nu d^\nu-(P^\nu-\overline{P^\nu}).
\end{equation*}
In the following, all the constants are independent of $\nu$.

First, it follows from (\ref{fp01}), (\ref{tp01}), (\ref{tp11}),
(\ref{ltp01}), (\ref{ltp01b}), and Proposition~\ref{prop1} that

\be\la{bkyjx1}\ba
\sup_{0 \le t < \infty} \left( \|\rho^\nu\|_{L^\infty} + \|\sqrt{\rho^\nu}u^\nu\|_{L^2} \right)
+ \int_0^\infty \left( \|\na u^\nu\|_{L^2}^2 + \nu\|d^\nu\|_{L^2}^2 \right) dt
\leq C,
\ea\ee
and
\be\la{bkyjx2}\ba
\sup_{0\leq t\leq T} \|\rho_t^\nu\|_{H^{-1}} + \int_0^T\left( \|u^\nu\|_{H^1}^2 + \|\sqrt{\rho^\nu}\theta^\nu\|_{L^2} \right) dt
\leq C(T),
\ea\ee
where we have used Lemma~\ref{wpl}, $(\ref{fns})_1$, and the fact that
\begin{equation*}
 \int_0^{\tau_\nu}\left(
 \|\na u^\nu\|_{L^2}^2
 +\nu\|d^\nu\|_{L^2}^2\right)dt
 \leq C\nu\tau_\nu\leq C.
\end{equation*}
Moreover, for any $0<\de<T<\infty$ and $\nu$ sufficiently large such
that $\tau_\nu\leq \frac{\de}{2}$, we deduce from (\ref{fp01a}), (\ref{fp23}),
(\ref{ltp03c}), (\ref{ltp04b}), (\ref{ltp05b}), and (\ref{ltp57})
that

\be\la{bkyjx3}\ba
\sup_{\de \le t < \infty} \left(
 \|u^\nu\|_{H^1}
 +\|\theta^\nu\|_{H^2}
 +\|\omega^\nu\|_{H^1}
 +\|\na G^\nu\|_{L^2}\right)\leq C(\de),
\ea\ee
and
\be\la{bkyjx4}\ba
\sup_{ \de \le t \le T}\left(
 \|\sqrt{\rho^\nu}\dot u^\nu\|_{L^2}^2
 +\|\sqrt{\rho^\nu}\dot\theta^\nu\|_{L^2}^2\right)
 +\int_{\de}^T\left(
 \|\na\dot u^\nu\|_{L^2}^2
 +\|\na\dot\theta^\nu\|_{L^2}^2\right)dt
 \leq C(\de,T).
\ea\ee
Since $\overline{G^\nu}=0$, it follows from Poincar\'e's inequality,
the Sobolev inequality, (\ref{bkyjx1}), and (\ref{bkyjx3}) that
\begin{equation*}
 \sup_{t\geq \de}\left(
 \|G^\nu\|_{H^1}
 +\|P^\nu\|_{L^\infty}\right)\leq C(\de).
\end{equation*}
Thus, recalling that $\nu d^\nu=G^\nu+P^\nu-\overline{P^\nu}$,
we obtain for any $2\leq p<\infty$,
\begin{equation}\label{bkyjx5}
 \sup_{t\geq \de}\nu\|d^\nu\|_{L^p}
 \leq\sup_{t\geq \de}\left(
 \|G^\nu\|_{L^p}
 +\|P^\nu-\overline{P^\nu}\|_{L^p}\right)
 \leq C(\de,p).
\end{equation}
Consequently, by (\ref{bkyjx1}) and (\ref{bkyjx5}), we have
\begin{equation}\label{bkyjx5a}
 \div u^\nu=O(\nu^{-1/2})
 \quad\text{in }L^2(0,\infty;L^2)
 \cap L^\infty(\de,\infty;L^2),
\end{equation}
and
\begin{equation}\label{bkyjx5b}
\int_{\de}^T\left(
 \|\lambda(d^\nu)^2\|_{L^2}
 +\|P^\nu d^\nu\|_{L^2}\right)dt
\leq\int_{\de}^T\left(
 \nu\|d^\nu\|_{L^4}^2
 +\|P^\nu\|_{L^\infty}\|d^\nu\|_{L^2}\right)dt
 \leq\frac{C(\de,T)}{\nu}.
\end{equation}

Furthermore, by (\ref{bkyjx3}), (\ref{bkyjx4}), and (\ref{bkyjx5}), we have for any $t \geq \de$,
\begin{equation*}
 \|\na u^\nu\|_{L^4}
 \leq C\left(
 \|d^\nu\|_{L^4}
 +\|\omega^\nu\|_{L^4}\right)
 \leq C(\de).
\end{equation*}
This, together with Lemma~\ref{wpl}, (\ref{bkyjx3}), (\ref{bkyjx4}), and
H\"older's inequality, yields
\be\la{bkyjx6}\ba
 \|u_t^\nu\|_{L^2}
 &\leq\|\dot u^\nu\|_{L^2}
 +\|u^\nu\|_{L^4}\|\na u^\nu\|_{L^4}\\
 &\leq C\left(
 \|\sqrt{\rho^\nu}\dot u^\nu\|_{L^2}
 +\|\na\dot u^\nu\|_{L^2}\right)+C(\de)\\
 &\leq C\|\na\dot u^\nu\|_{L^2}+C(\de),
\ea\ee
and
\be\la{bkyjx7}\ba
 \|\theta_t^\nu\|_{L^2}
 &\leq\|\dot\theta^\nu\|_{L^2}
 +\|u^\nu\|_{L^4}\|\na\theta^\nu\|_{L^4}\\
 &\leq C\left(
 \|\sqrt{\rho^\nu}\dot\theta^\nu\|_{L^2}
 +\|\na\dot\theta^\nu\|_{L^2}\right)+C(\de)\\
 &\leq C\|\na\dot\theta^\nu\|_{L^2}+C(\de).
\ea\ee
Combining (\ref{bkyjx6}), (\ref{bkyjx7}), (\ref{bkyjx3}), and (\ref{bkyjx4}) gives
\begin{equation}\label{bkyjx8}
 \int_{\de}^T\left(
 \|u_t^\nu\|_{L^2}^2
 +\|\theta_t^\nu\|_{L^2}^2
 +\|\omega_t^\nu\|_{H^{-1}}^2\right)dt
 \leq C(\de,T).
\end{equation}
Therefore, by (\ref{bkyjx1})--(\ref{bkyjx8}) and the
Aubin--Lions lemma, there exist a subsequence of
$(\rho^\nu,u^\nu,\theta^\nu)$, still denoted by
$(\rho^\nu,u^\nu,\theta^\nu)$, and some functions $(\rho,u,\theta,\pi)$
such that, for any $0<\de<T<\infty$,
\begin{equation}\label{bkyjx9}
\begin{cases}
 \rho^\nu\rightharpoonup \rho
 &\text{weakly* in }L^\infty(\T^2\times(0,\infty)),\\
 \rho^\nu\to \rho
 &\text{in }C([0,T];L^2_{\rm w}),\\
 u^\nu\rightharpoonup u
 &\text{weakly in }L^2(0,T;H^1),\\
 u^\nu\to u
 &\text{strongly in }C([\de,T];L^2),\\
 \omega^\nu\to\curl u
 &\text{strongly in }C([\de,T];L^2),\\
 \theta^\nu\to\theta
 &\text{strongly in }C([\de,T];H^1),\\
 G^\nu\rightharpoonup-\pi
 &\text{weakly in }L^2(\de,T;H^1),\\
 \div u^\nu\to0
 &\text{strongly in }L^2(0,T;L^2)
 \cap L^\infty(\de,T;L^2).
\end{cases}
\end{equation}
Here $L^2_{\rm w}$ denotes $L^2$ endowed with its weak topology.

In particular, $\div u=0$. Moreover, it follows from
(\ref{bkyjx9}) that as $\nu\to\infty$,
\begin{equation*}
\begin{aligned}
\sup_{\de \leq t \leq T}
 \|\na(u^\nu-u)\|_{L^2}^2
=\sup_{\de \leq t \leq T}\left(
 \|\div u^\nu\|_{L^2}^2
 +\|\omega^\nu-\curl u\|_{L^2}^2\right)
 \to0
\end{aligned}
\end{equation*}
Thus,
\begin{equation}\label{bkyjx10}
 u^\nu\to u \quad \text{strongly in }C([\de,T];H^1).
\end{equation}

Next, passing to the limit in $(\ref{fns})_1$ by
(\ref{bkyjx9}) and (\ref{bkyjx10}), we have
\begin{equation*}
\rho_t + \div(\rho u) = 0, \quad \rho (\cdot,0)=\rho_0.
\end{equation*}
Since $\div u=0$, the renormalization property of the transport
equation \cite{L1} implies that
\begin{equation*}
 \rho \in C([0,T];L^2),\qquad
 \|\rho(t)\|_{L^2}^2=\|\rho_0\|_{L^2}^2.
\end{equation*}
On the other hand, multiplying $(\ref{fns})_1$ by $2\rho^\nu$
and integrating over $\T^2$, we obtain
\begin{equation*}
 \frac{d}{dt}\|\rho^\nu\|_{L^2}^2
 =-\int(\rho^\nu)^2\div u^\nu dx,
\end{equation*}
which, together with (\ref{bkyjx1}) and H\"older's inequality,
yields
\begin{equation*}
\begin{aligned}
\sup_{0\leq t\leq T}
 \left|\|\rho^\nu(t)\|_{L^2}^2-\|\rho_0\|_{L^2}^2\right|
 &\leq\int_0^T\|\rho^\nu\|_{L^4}^2
 \|\div u^\nu\|_{L^2}dt\\
 &\leq C\sqrt T
 \left(\int_0^T\|\div u^\nu\|_{L^2}^2dt\right)^{1/2}
 \leq C(T)\nu^{-1/2}.
\end{aligned}
\end{equation*}
From (\ref{bkyjx9}), we deduce that
\begin{equation*}
 \sup_{0\leq t\leq T}
 \left| \int (\rho^\nu-\rho) \rho dx \right|\to0.
\end{equation*}
Consequently,
\begin{equation*}
\begin{aligned}
\sup_{0\leq t\leq T}\|\rho^\nu-\rho\|_{L^2}^2
\leq\sup_{0\leq t\leq T}
 \left|\|\rho^\nu\|_{L^2}^2-\|\rho\|_{L^2}^2\right|
 +2\sup_{0\leq t\leq T}
 \left|\int(\rho^\nu-\rho)\rho dx \right|
\to 0 \quad \text{ as } \nu\to\infty.
\end{aligned}
\end{equation*}
This, along with (\ref{bkyjx1}) and
H\"older's inequality, leads to
\begin{equation}\label{bkyjx11}
 \rho^\nu\to \rho \quad\text{strongly in }C([0,T];L^p),
 \qquad 1\leq p<\infty.
\end{equation}

Finally, rewriting $(\ref{fns})_2$ and $(\ref{fns})_3$ in the
following form,
\begin{equation}\label{bkyjx12}
\begin{cases}
 (\rho^\nu u^\nu)_t+
 \div(\rho^\nu u^\nu\otimes u^\nu)
 =\na G^\nu+\mu\na^\bot\omega^\nu,\\
 (\rho^\nu\theta^\nu)_t+
 \div(\rho^\nu\theta^\nu u^\nu)-\Delta\theta^\nu
 =2\mu|D(u^\nu)|^2+\lambda(d^\nu)^2-P^\nu d^\nu,
\end{cases}
\end{equation}
we deduce from (\ref{bkyjx9}), (\ref{bkyjx10}), and
(\ref{bkyjx11}) that, for any $0<\de<T<\infty$,
\begin{equation*}
\begin{cases}
 \rho^\nu u^\nu\to \rho u,\\
 \rho^\nu u^\nu\otimes u^\nu\to \rho u \otimes u,\\
 \rho^\nu\theta^\nu\to \rho \theta,\\
 \rho^\nu\theta^\nu u^\nu\to \rho \theta u,
\end{cases}
\quad\text{strongly in }C([\de,T];L^2).
\end{equation*}
Furthermore, by (\ref{bkyjx10}) and H\"older's inequality,
\begin{equation*}
\begin{aligned}
\sup_{\de \leq t \leq T}
 \left\||D(u^\nu)|^2-|D(u)|^2\right\|_{L^1}
\leq C\sup_{\de \leq t \leq T}
 \|\na u^\nu-\na u\|_{L^2}
 \left(\|\na u^\nu\|_{L^2}+\|\na u\|_{L^2}\right)
 \to0.
\end{aligned}
\end{equation*}
On the other hand, (\ref{bkyjx5b}) gives
\begin{equation*}
 \lambda(d^\nu)^2\to0,\qquad
 P^\nu d^\nu\to0
 \quad\text{strongly in }L^1(\de,T;L^2).
\end{equation*}
Therefore, letting $\nu\to\infty$ in (\ref{bkyjx12}), we arrive at
\begin{equation*}
\begin{cases}
 \rho_t+\div(\rho u)=0,\\
 (\rho u)_t+\div(\rho u \otimes u)
 -\mu\na^\bot\curl u+\na\pi=0,\\
 \div u=0,\\
\rho(\theta_t + u \cdot \na \theta) - \Delta \theta = 2\mu |D(u)|^2
\end{cases}
\end{equation*}
in the sense of distributions on $\T^2\times(0,\infty)$.
Noticing that
\begin{equation*}
 \Delta u=\na\div u+\na^\bot\curl u
 =\na^\bot\curl u,
\end{equation*}
and using the continuity equation, we conclude that
$(\rho,u,\theta,\pi)$ satisfies (\ref{isol2}).

Finally, by \cite{DM2}, the inhomogeneous incompressible Navier--Stokes equations
$(\ref{isol2})_1$--$(\ref{isol2})_2$ with initial data
$(\rho_0,u_0)$ admit a unique global solution
$(\rho,u,\nabla\pi)$ in the above regularity class.

Moreover, let $\theta_1$ and $\theta_2$ be two solutions
of $(\ref{isol2})_3$ with the same initial data.
Subtracting the corresponding equations, multiplying
the resulting equation by $\theta_1-\theta_2$, and using
$(\ref{isol2})_1$, we obtain
\begin{equation*}
\|\sqrt \rho (\theta_1-\theta_2)(t)\|_{L^2}^2
+2\int_0^t\|\nabla(\theta_1-\theta_2)\|_2^2ds=0,
\end{equation*}
which together with Lemma~\ref{wpl} implies that
$\theta_1=\theta_2$.

Thus, by the uniqueness of the limiting solution, we
conclude that the whole sequence
$(\rho^\nu,u^\nu,\theta^\nu)$ converges to the unique
global strong solution $(\rho,u,\theta)$ of \eqref{isol2}.
This completes the proof of Theorem \ref{th4} for the periodic domain case.

The corresponding results for bounded domains and $\rr$ follow
from similar arguments as above, together with the estimates in
Sections~4 and~5 and the arguments in \cite{LeXi2,LeXi3}.
This completes the proof of Theorem \ref{th4}.

\bigskip

\noindent\textbf{Data availability.} No data was used for the research described in the article.

\bigskip

\noindent\textbf{Conflict of interest.} The authors declare that they have no conflict of interest.

\section*{Statements of AI assistance}

The mathematical ideas and arguments presented in this paper were developed through discussions between the authors and ChatGPT (OpenAI), with the authors directing the research and critically evaluating the arguments.
ChatGPT also assisted with mathematical calculations, language editing, and literature searches.
The authors worked through the mathematical arguments in detail and prepared the final manuscript.
The authors take full responsibility for all mathematical arguments and the final content of this paper.

\end{document}